\documentclass[10pt,reqno,a4paper]{amsart}
\usepackage[T1]{fontenc}
\usepackage[utf8]{inputenc}
\usepackage{lmodern,amsmath,amssymb,mathtools,microtype}
\usepackage{tikz}
\usepackage[a4paper,left=21.5mm,right=21.5mm,top=21mm,bottom=22mm]{geometry}
\usepackage[colorlinks=true,linkcolor=blue,citecolor=blue,urlcolor=blue]{hyperref}
\mathtoolsset{showonlyrefs}
\newcommand{\Ai}{\mathrm{Ai}}
\newcommand{\be}{\begin{equation}} \newcommand{\ee}{\end{equation}}
\newcommand{\bea}{\begin{eqnarray}} \newcommand{\eea}{\end{eqnarray}}
 \newcommand\R{{\mathbb R}} 

\newcommand{\norm}[1]{\lVert #1\rVert}
\newcommand{\ind}{\mathbf{1}}
\newtheorem{thm}{Theorem}
\newtheorem{lemma}{Lemma}

\theoremstyle{definition}\newtheorem{example}{Example}
\theoremstyle{remark}\newtheorem{rmq}{Remark}
\newcommand{\dist}{\operatorname{dist}}
\newcommand{\Bi}{\operatorname{Bi}}
\DeclareMicrotypeSet[expansion]{bodytext}{encoding={T1},family={lmr},size={10}}
\UseMicrotypeSet[expansion]{bodytext}
\numberwithin{equation}{section}
\AddToHook{env/thebibliography/begin}{\small}
\hypersetup{pdftitle={Dispersion for the Schr\"odinger equation outside a strictly convex obstacle and a non-trapping counterexample to Strichartz},pdfauthor={Oana Ivanovici}}
\AtBeginDocument{%
  \setlength{\abovedisplayskip}{6pt plus 2pt minus 2pt}%
  \setlength{\belowdisplayskip}{6pt plus 2pt minus 2pt}%
  \setlength{\belowdisplayshortskip}{4pt plus 2pt minus 1pt}%
}
\begin{document}
\title[Schr\"odinger flow in exterior domains]{Dispersion for the Schr\"odinger equation\\
outside a strictly convex obstacle\\
and a non-trapping counterexample to Strichartz}
\author{Oana Ivanovici}
\address{Sorbonne Universit\'e, CNRS, Laboratoire Jacques-Louis Lions, LJLL, F-75005 Paris, France}
\email{danela-oana.ivanovici@cnrs.fr}
\thanks{The author was supported by ERC grant ANADEL 757 996.}

\begin{abstract}
We prove the dispersive estimate with decay~$|t|^{-3/2}$ for the Schr\"odinger equation outside a smooth strictly convex obstacle in~$\R^3$, with Dirichlet or Neumann boundary conditions. The estimate holds for the full propagator, uniformly in both points up to the boundary. We use the wave kernel to identify the frequencies which contribute at time~$t$ and retain the oscillation in the wave frequency up to the last integration. The proof follows closely the one for the wave equation~\cite{doi26wave}.

We also show that non-trapping alone does not imply the free Strichartz estimates for the classical Schr\"odinger equation. We construct a strictly star-shaped plane obstacle for which concentration along a short boundary arc forces a loss of at least~$1/24$ of a derivative in~$L^4$. In dimension~$d$ a single strictly gliding direction forces a loss of at least~$1/(3dq)$ derivatives for every admissible pair~$(q,r)$ with~$q<\infty$, for either boundary condition.
\end{abstract}
\maketitle



\section{Introduction}\label{sec:intro}

We consider a smooth compact obstacle~$\Theta\subset\R^d$, $d\ge2$, with connected exterior~$\Omega=\R^d\setminus\Theta$. We study the Schr\"odinger equation in~$\Omega$ with Dirichlet or Neumann boundary conditions,
\begin{equation}\label{SchE}
 (i\partial_t+\Delta)v=0\quad\text{in }\R\times\Omega\,,\qquad
 v(0)=u_0\,,\qquad
 \begin{cases}
  v|_{\partial\Omega}=0 & (B=D)\,,\\
  \partial_\nu v|_{\partial\Omega}=0 & (B=N)\,.
 \end{cases}
\end{equation}
Here~$\nu$ is the unit normal pointing from~$\Theta$ into~$\Omega$. The solution is~$v(t)=e^{it\Delta_B}u_0$, where~$-\Delta_B$ is the nonnegative self-adjoint Laplacian on~$L^2(\Omega,dQ)$ associated with the quadratic form~$\int_\Omega|\nabla v|^2\,dQ$. The form domain is~$H^1_0(\Omega)$ in the Dirichlet case and~$H^1(\Omega)$ in the Neumann case.

We first consider the evolution of a point source~$\delta_{Q_0}$ in free space. With the convention~$\widehat f(\xi)=\int_{\R^d}e^{-iQ\cdot\xi}f(Q)\,dQ$, Fourier inversion gives, for~$t\ne0$,
\begin{equation*}
 (e^{it\Delta}\delta_{Q_0})(Q)
 =\frac{1}{(2\pi)^d}\int_{\R^d}e^{i((Q-Q_0)\cdot\xi-t|\xi|^2)}\,d\xi
 =(4\pi it)^{-d/2}\exp\left(\frac{i|Q-Q_0|^2}{4t}\right)\,,
\end{equation*}
where the integral is understood in the oscillatory sense and the power is taken on the principal branch. The distance~$|Q-Q_0|$ enters only through the phase of the kernel. Hence
\begin{equation}\label{dispschrodrd}
 \norm{e^{it\Delta}}_{L^1(\R^d)\to L^\infty(\R^d)}\le (4\pi|t|)^{-d/2}\,.
\end{equation}
At fixed~$t\ne0$, the stationary point~$\xi=(Q-Q_0)/(2t)$ of the Fourier phase ranges over all of~$\R^d$ as~$Q$ varies. A bound uniform in~$Q$ and~$Q_0$ must therefore account for arbitrarily high frequencies.

We consider two questions. Outside a strictly convex obstacle, does the solution with initial datum~$\delta_{Q_0}$ decay at the rate~$|t|^{-d/2}$ of~\eqref{dispschrodrd}, uniformly in~$Q,Q_0$ up to the boundary? If all rays eventually escape, do the space-time estimates of Strichartz hold with the same exponents as in free space? We answer the first question in the affirmative in dimension three. For the second, a counterexample already occurs in the plane.

\subsection{Dispersion outside a strictly convex obstacle}
We begin with the unit ball in~$\R^3$ with Dirichlet boundary condition. For radial data, Li, Smith and Zhang~\cite{lismza12} proved the decay~$|t|^{-3/2}$. Indeed, multiplication by the radius reduces the equation to the one-dimensional Schr\"odinger equation on a half-line. The cancellation between the free kernel and its reflection at the endpoint gives the extra power of~$|t|^{-1}$ in the estimate. Li, Xu and Zhang~\cite{lixuzh14} obtained the free decay for radial data in dimensions five and seven as well.

For a point source outside the ball the solution is no longer radial. It is invariant under rotations about the axis through the centre and~$Q_0$. The associated wave equation explains the difficulty. Beyond the points of tangency, the cone of tangent rays from~$Q_0$ bounds the geometric shadow. As~$Q$ approaches this cone from outside the shadow, the reflected ray tends to a tangent ray. Inside the shadow the segment joining~$Q_0$ to~$Q$ meets the obstacle. We have to estimate the diffracted wave throughout this transition, even when both points approach the sphere. In Remark~\ref{rmq:poisson} we describe the effect of diffraction in higher dimensions.

For the exterior of a ball in~$\R^3$, the Dirichlet estimate for the Schr\"odinger equation was first announced in~\cite{IL17}, where an idea of proof was provided for the wave equation. The detailed proof for the ball, for arbitrary data, was later given in~\cite{DOI24}, for both wave and Schr\"odinger equations. Here we prove the Schr\"odinger estimate for either boundary condition outside any smooth strictly convex obstacle in dimension three. We take the second fundamental form to be~$\langle D_v\nu,v\rangle$ on tangent vectors~$v$. With our choice of~$\nu$, its positivity means that~$\partial\Omega$ is strictly geodesically concave as seen from~$\Omega$.

\begin{thm}\label{thmdisp3D}
We assume that~$\Theta\subset\mathbb R^3$ is a compact convex obstacle with smooth boundary and positive definite
second fundamental form. We take~$\Delta_B$ to be either the Dirichlet or the Neumann Laplacian on $\Omega=\mathbb R^3\setminus\Theta$. For every~$t\ne0$,
\begin{equation}\label{dispschrodomega3}
 \|e^{it\Delta_B}\|_{L^1(\Omega)\to L^\infty(\Omega)}\le C_\Theta |t|^{-3/2}.
\end{equation}
\end{thm}

The estimate holds for all times~$t\ne0$ without any frequency cutoff. For the defocusing quintic equation with Dirichlet boundary condition, Li, Smith and Zhang~\cite{lismza12} proved scattering for radial data of finite energy outside the ball. Killip, Vi\c{s}an and Zhang~\cite{kivizh12} treated arbitrary finite-energy data outside a smooth strictly convex obstacle in~$\R^3$ without assuming the pointwise bound~\eqref{dispschrodomega3}. For the focusing equation with nonlinearity~$|v|^2v$ below the ground state threshold, Xu, Zhao and Zheng~\cite{xuzz22} used the estimate announced in~\cite{IL17} to control the contribution of earlier times in Duhamel's formula.

\begin{rmq}
For the Dirichlet problem, we give the first complete proof
of~\eqref{dispschrodomega3} for a general smooth strictly convex
obstacle in~$\R^3$. For the Neumann
problem, to the best of our knowledge, the estimate is new even
outside a ball.
\end{rmq}

\begin{rmq}[Higher dimensions]\label{rmq:poisson}
For~$d\ge4$ the analogue of~\eqref{dispschrodrd} already fails for the Dirichlet problem outside the unit ball, as shown in~\cite{DOI24}. We place~$Q_\pm(s)$ at opposite ends of a diameter of the sphere of radius~$s>1$ concentric with the obstacle. All meridians give the same optical length~$2(\sqrt{s^2-1}+\arcsin(1/s))$. The diffracted waves from~$Q_+(s)$ therefore arrive in phase at~$Q_-(s)$, the Poisson-Arago spot. At spatial frequency~$1/h$, for suitable~$s\sim h^{-1/3}$ and~$t\sim h^{2/3}$, the kernel of~$\chi(-h^2\Delta_D)e^{it\Delta_D}$ there exceeds the free scale~$t^{-d/2}$ by a factor of order~$h^{-(d-3)/3}$, whose exponent vanishes in dimension three. Here~$\chi\in C^\infty_c((1/2,2))$, $0\le\chi\le1$, equals one near~$1$. In the frequency integral of~\cite[\S5]{DOI24} we replace the parameter by~$h^2$. The multiplier there is then~$\chi(h^2\tau^2)$ for the wave frequency~$\tau>0$. Conjugation of the real spectral density times~$e^{it\tau^2}$ gives our sign of the time phase and preserves the modulus.
By~\cite[Lemma~A.3]{ss} with~$N=0$ and~$p=1$ on~$h^{-1}\Omega$, scaling back gives~$\|\chi(-h^2\Delta_D)\|_{L^1\to L^1}\lesssim1$ uniformly in~$h$. A dispersive bound for the full group would therefore give the same bound for the localized kernel. The point source~$\delta_{Q_+(s)}$ is nonradial, so the radial estimates of~\cite{lixuzh14} for~$d=5,7$ do not apply.
\end{rmq}

\subsection{From wave propagation to dispersion}
In dimension three, by~\cite[Theorems~1.1 and~1.2]{doi26wave}, the wave group outside a smooth strictly convex obstacle satisfies, for either boundary condition,
\begin{equation*}
 \|\chi(h\sqrt{-\Delta_B})e^{iT\sqrt{-\Delta_B}}\|_{L^1(\Omega)\to L^\infty(\Omega)}
 \lesssim h^{-3}\min\{1,h/|T|\}\,,
 \qquad \chi\in C_c^\infty((0,\infty))\,,
\end{equation*}
for all sufficiently small~$h$ and all wave times~$T$, with the minimum equal to one at~$T=0$. The formula of Kannai relates the Schr\"odinger kernel at time~$t>0$ to an integral of the cosine kernel against~$e^{iT^2/(4t)}$. Taking absolute values in this integral loses the oscillation which accounts for the different rates of decay of the two flows. We first examine the contribution of a reflected ray of length~$T_c$ at wave frequency~$\tau>0$. In the even extension of the cosine integral to the whole line, the phase~$T^2/(4t)-T\tau$ is stationary at~$T=2t\tau$. For the term carrying the factor~$e^{iT_c\tau}$, the Gaussian integration in~$T$ leaves the phase
\begin{equation*}
 T_c\tau-t\tau^2
 =\frac{T_c^2}{4t}-t\left(\tau-\frac{T_c}{2t}\right)^2\,.
\end{equation*}
The optical length~$T_c$ plays the role of~$|Q-Q_0|$ in the free kernel. The stationary frequency satisfies~$\tau\sim1/h$ only if~$T_c\sim t/h$. When~$T_c\sim t/h$ and~$t\ge h^2$, the spatial integrations in the wave problem give the factor~$h/T_c$, and the quadratic oscillation on an interval of frequencies of length~$1/h$ gives the additional factor~$h/\sqrt t$. Together they give
\begin{equation*}
 h^{-3}\,\frac{h}{T_c}\,\frac{h}{\sqrt t}\sim t^{-3/2}\,.
\end{equation*}

Near tangency this description by a single reflected ray ceases to be uniform. As in the wave problem~\cite{doi26wave}, the proof differs substantially
from that for the ball in~\cite{DOI24}. For the ball, rotational symmetry
allowed us to compute the Melrose-Taylor phases explicitly and to use
an expansion in spherical harmonics when both points approached the
boundary. For a general strictly convex obstacle, we have to determine
how the phases vary along and across the apparent contour of~$Q_0$.
When both points approach the boundary, we resort to a different
argument, based on the propagation of two waves from a common source
at a fixed positive distance from the boundary. We must then control
the dependence on the wave frequency throughout the construction
in order to recover the Schr\"odinger decay. We use the representation of the incident and diffracted waves obtained in~\cite{doi26wave} from the parametrix of Melrose and Taylor~\cite{meta87}. When applying stationary phase in the spatial variables, we keep the exponential of the critical value in the integral in~$\tau$. We can then integrate in~$\tau$ with the quadratic factor~$e^{-it\tau^2}$, provided the remaining coefficient has bounded variation on the frequency interval.

The bound~$t^{-3/2}$ is independent of~$h$ and cannot be summed over all dyadic frequencies. For fixed~$Q,Q_0$ we separate the free kernel and show that only a bounded number of dyadic intervals contribute at this size to the boundary term. The difficulty is that both points may approach the same point of~$\partial\Omega$. We denote by~$a$ and~$r$ the distances of~$Q_0$ and~$Q$, respectively, to the boundary. When both are small, for~$t\ge h^2$ and~$t/h$ sufficiently small, the relevant frequencies satisfy
\begin{equation*}
 t/h\sim a+r+|Q-Q_0|\,.
\end{equation*}
Lemma~\ref{lem:near-sch-sum} gives a summable bound outside this range, uniformly as the length tends to zero.

We give the proof for Dirichlet data first. In Section~\ref{sec:wave} we derive the time and frequency localizations and treat bounded frequencies for both problems. The bounded-frequency Dirichlet estimate is stated in~\cite[Lemma~5.2]{DOI24}. Here we prove the estimate for both boundary conditions by bounding the first absolute time moment of the localized sine kernel, including the contribution from frequency zero.

For a source a fixed distance from the boundary, Section~\ref{sec:construction} gives the estimates on the frequency derivatives of the trace and explains how to use the spatial estimates of~\cite{doi26wave} under the Schr\"odinger integral. When both points approach the boundary, the main issue is the summation over frequencies. In Section~\ref{sch:near} we distinguish the intervals on which the spatial oscillation gives the required decay from those on which the Schr\"odinger phase has no stationary frequency. Section~\ref{sec:neumann-sch} treats the change of boundary condition. Near tangency, the lower-order terms in the Neumann condition couple different tangential frequencies at fixed~$\tau$. We can therefore use the same integration in~$\tau$.

\subsection{Strichartz estimates outside a strictly convex obstacle}
We call~$(q,r)$ admissible in dimension~$d$ if
\begin{equation}\label{scaling}
 2\leq q,r\leq\infty,\qquad \frac2q+\frac dr=\frac d2,\qquad
 (q,r,d)\ne(2,\infty,2)\,.
\end{equation}

In free space the estimate with~$q=r=2(d+2)/d$ goes back to Strichartz~\cite{stri77}. Keel and Tao~\cite[Corollary~1.4]{keta98} proved the full range~\eqref{scaling}, including~$q=2$ in dimension~$d\ge3$. Since~$e^{it\Delta_B}(e^{is\Delta_B})^*=e^{i(t-s)\Delta_B}$, unitarity and~\eqref{dispschrodomega3} give the two hypotheses of~\cite[Theorem~1.2]{keta98} with~$\sigma=3/2$. Thus, under the assumptions of Theorem~\ref{thmdisp3D}, the global estimates from~$L^2(\Omega)$ to~$L^q(\R;L^r(\Omega))$ hold for every admissible pair in dimension three, including the endpoint
\begin{equation*}
 \|e^{it\Delta_B}u_0\|_{L^2(\mathbb R;L^6(\Omega))}\le C_\Theta\|u_0\|_{L^2(\Omega)}\,,\qquad B\in\{D,N\}\,.
\end{equation*}

For the Dirichlet problem outside a smooth strictly convex obstacle, the global estimates for admissible pairs with~$q>2$ were proved in~\cite{doi08} in every dimension~$d\ge2$. The proof combines semiclassical Strichartz estimates near the boundary, obtained using the arguments of Smith and Sogge~\cite{smso95} for waves, with local smoothing~\cite{BGT04}. In particular these space-time estimates hold outside the ball even in the dimensions where the pointwise bound fails by Remark~\ref{rmq:poisson}. In dimension three, Lafontaine~\cite{Laf17} extended these global Strichartz estimates to the exterior of two disjoint smooth strictly convex obstacles. He subsequently treated the case of finitely many such obstacles satisfying Ikawa's conditions~\cite[(1.3)--(1.4)]{Laf18}. In both cases, the estimates hold without loss of derivatives for all admissible pairs~$(q,r)$ with~$q>2$, despite the presence of trapped rays.

For the Neumann problem, refined local smoothing estimates were obtained outside the ball in~$\R^3$ in~\cite{IvaSmoothing07}. Outside the unit ball in~$\R^d$, Blair~\cite{Blair14} deduced Strichartz estimates on bounded time intervals with an arbitrarily small loss of derivatives for admissible pairs with~$q>2$ and~$r<\infty$. For a general smooth strictly convex obstacle and either boundary condition, Blair~\cite{blair17} obtained local estimates with data in the domain of~$(1-\Delta_B)^{s/2}$ for~$2<q,r<\infty$ and~$s=d/2-2/q-d/r>0$. The admissible pairs in~\eqref{scaling} correspond to~$s=0$.

\subsection{What does non-trapping imply?}
We now assume that every generalized ray of unit speed eventually leaves each fixed ball containing~$\Theta$ and never returns. For the Dirichlet problem, Burq, G\'erard and Tzvetkov~\cite{BGT04} used local smoothing to recover the free Strichartz estimates away from the boundary on bounded time intervals for admissible pairs with~$q>2$. Their estimate on the whole exterior involves~$1/q$ derivatives. Blair, Smith and Sogge~\cite{bss12} proved estimates at the scaling regularity for a restricted range of exponents, locally in time for both boundary conditions and globally for Dirichlet data. In the plane, for~$2<q,r<\infty$, they require~$3/q+2/r\le1$, whereas admissibility means~$2/q+2/r=1$.

For instance, outside a smooth star-shaped obstacle in the plane,
Planchon and Vega~\cite[Thm.~3, $s=0$]{PV12} proved the global
Dirichlet estimate
\begin{equation*}
 \|e^{it\Delta_D}u_0\|_{L^4(\R;L^8(\Omega))}
 \lesssim \|u_0\|_{H^{1/4}_0(\Omega)}\,,
\end{equation*}
where~$H^{1/4}_0(\Omega)$ is the domain of~$(1-\Delta_D)^{1/8}$. This regularity is prescribed by scaling. Keeping the same
time exponent, we may ask whether the corresponding estimate
for the admissible pair~$(4,4)$ holds with~$L^2$ data.
We show that this fails even for a smooth strictly star-shaped
obstacle, for which the estimate of Planchon and Vega holds.

Grieser~\cite[Theorem~2]{grieser92} and Smith and Sogge~\cite[\S1]{smso07} describe the concentration of eigenfunctions near the boundary of the disk. On the Friedlander model a single whispering gallery mode already forces a loss in the semiclassical Dirichlet estimates for admissible pairs with~$2<q<\infty$~\cite[Theorem~1.8(1)]{doi}. We have to show that the same concentration occurs outside a compact obstacle and determine how long it lasts. In a non-trapping exterior a ray can glide along a short arc and then escape. At frequency~$1/h$, a passage along an arc of fixed length takes a physical time of order~$h$. The question raised in~\cite[discussion following Theorem~4]{Iva23} is whether this short time near the boundary compensates for the concentration of the solution in the Strichartz norms of the classical Schr\"odinger equation.

For~$\|u_{0,h}\|_2=1$ and fixed~$t_0>0$, the change from semiclassical to physical time gives
\begin{equation}\label{eq:classical-time}
 \|e^{it\Delta_B}u_{0,h}\|_{L^q([0,ht_0];L^r(\Omega))}
 =h^{1/q}\|e^{iht\Delta_B}u_{0,h}\|_{L^q([0,t_0];L^r(\Omega))}\,.
\end{equation}
For an admissible pair, $h^{1/q}$ cancels the free growth rate~$h^{-1/q}$. At frequency~$1/h$, a lower bound~$ch^{-1/q-\varepsilon}$ for the rescaled norm, with~$\varepsilon>0$, thus forces a loss of at least~$\varepsilon$ derivatives on every fixed interval~$[0,L]$, $L>0$, and hence on~$\R$. We exhibit such data on a non-trapping exterior. The loss occurs during a single passage along a circular arc.

\begin{example}[A non-trapping plane obstacle]\label{ex:plane}
There exists a smooth compact strictly star-shaped obstacle
in~$\R^2$ whose boundary contains an arc of a unit circle
with curvature vector pointing into~$\Omega$.
For either the Dirichlet or the Neumann Laplacian $\Delta_B$, the global $L^4(\R\times\Omega)$ Strichartz estimate on this exterior requires at least $1/24$ of a derivative. For some $0<t_0<1$ and every sufficiently small $h>0$, there are data
$u_{0,h}$ of unit $L^2$ norm and spectral support $1/2\leq -h^2\Delta_B\leq2$ such that,
simultaneously for $2\leq q,r\leq\infty$,
\begin{equation*}
 \|e^{it\Delta_B}u_{0,h}\|_{L^q([0,ht_0];L^r(\Omega))}
 \geq c_{q,r} h^{1/q-(7/6)(1/2-1/r)}\,.
\end{equation*}
In particular, for every planar admissible pair, the estimate on any fixed interval $[0,L]$,
$L>0$, or on $\R$ requires $s\geq (1/2-1/r)/6$ derivatives.
\end{example}

The proof of the lower bound uses only the sign of the curvature at one point of the arc. In higher dimensions the corresponding sign in one tangential direction suffices.

We denote by~$x$ the distance to the boundary, increasing into~$\Omega$, and by~$y$ the local
boundary coordinates extended along the normals. The Euclidean metric in these coordinates is
$dx^2+g_{ij}(x,y)\,dy_i\,dy_j$. We write~$(g^{ij})$ for the inverse of~$(g_{ij})$
and~$(\xi,\eta)$ for the variables dual to~$(x,y)$. We assume that at a point $p\in\partial\Omega$ there is a
tangential covector $\eta_0$ such that
\begin{equation}\label{eq:signe}
 g^{ij}(0,p)\eta_{0i}\eta_{0j}=1,\qquad
 \partial_x g^{ij}(0,p)\eta_{0i}\eta_{0j}>0\,.
\end{equation}
Here and below repeated tangential indices are summed. For a ray tangent at $p$, the second
Hamilton derivative of $x$ for the symbol $\xi^2+g^{ij}\eta_i\eta_j$ is
$-2\partial_xg^{ij}\eta_i\eta_j$. Condition~\eqref{eq:signe} thus specifies a strictly gliding
direction. In the plane the curvature vector at~$p$ then points into~$\Omega$.

\begin{thm}[A single gliding direction]\label{thm:general}
We assume that~$\Omega$ is the connected exterior of a smooth compact obstacle in~$\R^d$, $d\ge2$, and that~\eqref{eq:signe} holds. We take~$\Delta_B$ to be either the Dirichlet or the Neumann Laplacian. For every admissible pair~$(q,r)$ in~\eqref{scaling} with~$q<\infty$, the global Strichartz estimate
\begin{equation*}
 \|e^{it\Delta_B}u_0\|_{L^q(\R;L^r(\Omega))}
 \le C\|(1-\Delta_B)^{s/2}u_0\|_{L^2(\Omega)}
\end{equation*}
requires
\begin{equation}\label{eq:loss}
 s\ge \frac16\left(\frac12-\frac1r\right)=\frac1{3dq}\,.
\end{equation}
The same condition is necessary on every fixed interval~$[0,L]$, $L>0$.

More precisely, there exist $0<t_0<1$ and $h_0>0$ such that for every
$0<h<h_0$ there is an $L^2$-normalized datum $u_{0,h}$ with spectral support
$1/2\le-h^2\Delta_B\le2$ satisfying, simultaneously for $2\le q,r\le\infty$,
\begin{equation}\label{eq:main}
 \|e^{it\Delta_B}u_{0,h}\|_{L^q([0,ht_0];L^r(\Omega))}
 \ge c_{q,r}h^{1/q-(d/2+1/6)(1/2-1/r)}\,.
\end{equation}
\end{thm}

In Section~\ref{sec:plane} we construct the obstacle of Example~\ref{ex:plane} and verify non-trapping. The packet used in Section~\ref{sec:gliding-proof} for Theorem~\ref{thm:general} has width~$h^{2/3}$ in the normal direction and~$h^{1/2}$ in each tangential direction. It is the difference between these two scales that accounts for the factor~$1/6$ in~\eqref{eq:loss}.\\

\paragraph{Declaration of AI use.} The author used OpenAI to assist with language editing, proofreading and checking mathematical arguments and references. The author takes full responsibility for the content of this article.

\section{From the wave equation to the Schr\"odinger equation}\label{sec:wave}

We start with the Dirichlet problem. We take~$t>0$, since complex conjugation gives the estimate for negative times. We use~$t$ for the Schr\"odinger time and~$T$ for the wave time. For a wave ray of length~$T$, the corresponding stationary Schr\"odinger frequency at time~$t$ is~$\tau=T/(2t)$. We will see this relation directly in the phase. We write
\begin{align*}
 v(Q,Q_0,t)&=e^{it\Delta_D}(\delta_{Q_0})(Q)\,,\\
 H(Q,Q_0,T)&=\frac{\sin(T\sqrt{-\Delta_D})}{\sqrt{-\Delta_D}}(\delta_{Q_0})(Q)\,,\qquad
 u(Q,Q_0,T)=\partial_T H(Q,Q_0,T)\,.
\end{align*}
Thus~$u$ is the kernel of~$\cos(T\sqrt{-\Delta_D})$. We write~$a$ and~$r$ for the distances of the source~$Q_0$ and the observation point~$Q$ to the boundary, respectively,
\begin{equation*}
 a=\dist(Q_0,\partial\Omega)\,,\qquad r=\dist(Q,\partial\Omega)\,,\qquad r\le a\,.
\end{equation*}
We can interchange the points by symmetry of the kernel. We denote a point of~$\partial\Omega$ by~$P$ and surface measure by~$dP$. The unit normal~$\nu_P$ points into~$\Omega$ and~$\vec n_P=-\nu_P$ into~$\Theta$. Near the boundary we write~$Q=y+r\nu_y$ and~$Q_0=y_0+a\nu_{y_0}$. We use~$\sim$ for two-sided bounds, and~$\ll$ and~$\gg$ when the implicit constant in the corresponding inequality must be sufficiently small or sufficiently large. Constants may depend on the obstacle, the fixed charts and cutoffs, and the indicated orders of differentiation, uniformly in~$t,h,Q,Q_0$ in the stated ranges.

\subsection{The formula of Kannai}\label{secHFS}
At frequency~$\tau$ the wave factor~$\cos(T\tau)$ has to give~$e^{-it\tau^2}$. We use the subordination argument of~\cite[\S5]{DOI24}. For~\eqref{SchE} we conjugate the quadratic exponential in that formula and determine the constant by the Gaussian integral. This gives
\begin{equation}\label{eqKanaiSchrod}
 v(Q,Q_0,t)=\frac{e^{-i\pi/4}}{\sqrt{\pi t}}\lim_{\epsilon\downarrow0}
 \int_0^\infty e^{-\epsilon T^2+iT^2/(4t)}u(Q,Q_0,T)\,dT\,.
\end{equation}
Indeed, for~$b=\epsilon-i/(4t)$ and~$\Re\sqrt b>0$ we have
\begin{equation*}
 \int_0^\infty e^{-bT^2}\cos(T\tau)\,dT
 =\frac{\sqrt\pi}{2\sqrt b}\,e^{-\tau^2/(4b)}\,.
\end{equation*}
After multiplication by~$e^{-i\pi/4}/\sqrt{\pi t}$ its modulus is at most one and its limit is~$e^{-it\tau^2}$. This proves strong convergence on~$L^2(\Omega)$ and the kernel identity in distributions. Integrating by parts before taking the limit gives
\begin{equation}\label{formvSchrod}
 v(Q,Q_0,t)=\frac{e^{-i\pi/4}}{\sqrt{\pi t}}\lim_{\epsilon\downarrow0}
 \left(2\epsilon-\frac{i}{2t}\right)\int_0^\infty
 T e^{-\epsilon T^2+iT^2/(4t)}H(Q,Q_0,T)\,dT\,.
\end{equation}
The boundary term at~$T=0$ vanishes since
$H(Q,Q_0,0)=0$ in~$\mathcal D'(\Omega\times\Omega)$.
At infinity, for each fixed~$\epsilon>0$, the Gaussian
factor ensures convergence to zero in view of the bound
\begin{equation*}
 \left\|\frac{\sin(T\sqrt{-\Delta_D})}{\sqrt{-\Delta_D}}
 \right\|_{L^2(\Omega)\to L^2(\Omega)}\le |T|\,.
\end{equation*}
In three dimensions the free term in~$H$, for~$T>0$, is~$\delta(T-|Q-Q_0|)/(4\pi|Q-Q_0|)$. For~$Q\ne Q_0$ the factor~$T$ in~\eqref{formvSchrod} cancels the distance in the denominator. The contribution is
\begin{equation*}
 \frac{e^{-i\pi/4}}{\sqrt{\pi t}}\frac{-i}{2t}\frac1{4\pi}
 e^{i|Q-Q_0|^2/(4t)}
 =(4\pi it)^{-3/2}e^{i|Q-Q_0|^2/(4t)}\,,
\end{equation*}
which extends across~$Q=Q_0$. This computation also indicates why it suffices, after a frequency cutoff, to bound uniformly the first absolute moment in~$T$ of the localized sine kernel. We will use this observation at bounded frequencies in Section~\ref{sec:neumann-low}. At high frequencies we keep the oscillations in~$T$ and in its dual variable~$\tau$.

\subsection{The boundary term at frequency \texorpdfstring{$1/h$}{1/h}}\label{sec:boundary-term}

We explain the normalization of the remaining term. We set~$u_+=\mathbf 1_{T\ge0}u$. As we show at the beginning of Section~\ref{sec:construction}, in~$\Omega$ we have
\begin{align}
 u_+&=u_{+,\mathrm{free}}-u^\#\,,\qquad
 u^\#(Q,Q_0,T)=\frac1{4\pi}\int_{\partial\Omega}
 \frac{\partial_\nu u_+(P,Q_0,T-|Q-P|)}{|Q-P|}\,dP\,,\label{ubardiez}\\
 u-u_{\rm free}&=-u^\#(T)-u^\#(-T)\,.\notag
\end{align}
We use~$\mathcal F_Tf(\tau)=\widehat f(\tau)=\int e^{-iT\tau}f(T)\,dT$. For~$\tau>0$ we define~$I$ by the first of the following identities
\begin{equation}\label{defHWE}
 \widehat{u^\#}(\tau)=\frac{\tau}{4\pi}I(Q,Q_0,\tau)\,,\qquad
 \mathcal F_T[\mathbf 1_{T\ge0}(H_{\rm free}-H)](\tau)
 =\frac{1}{4\pi i}I(Q,Q_0,\tau)\,.
\end{equation}
The second equality follows by differentiating the forward sine difference in~$T$. Its initial value vanishes, and differentiation amounts to multiplication by~$i\tau$. 

We choose an even function~$\kappa\in C^\infty_c((-2,2))$ with~$0\le\kappa\le1$ and~$\kappa=1$ on~$[-1,1]$. On the positive axis we set~$\chi_1(\tau)=\kappa(\tau/2)-\kappa(\tau)$ and extend~$\chi_1$ by zero to the negative axis. We choose~$j_0$ sufficiently large for all the high frequency constructions below. For~$h_j=2^{-j}$ we have
\begin{equation}\label{eq:dyadic}
 1=\kappa(h_{j_0}\tau)+\sum_{j\ge j_0}\chi_1(h_j\tau)\,,\qquad \tau\ge0\,.
\end{equation}
On one of these intervals we write~$h=h_j$. We use two equivalent forms of the localized formula. The first keeps the wave time and will be used with finite propagation. The second keeps the wave frequency and will give the additional half power of decay.

\paragraph{\textit{Integration in the wave time.}}
For a smooth cutoff~$\chi$ supported in a compact subinterval of~$(0,\infty)$ and extended by zero, we set
\begin{equation}\label{eq:sch-wave-time}
 g_{h,t}(T)=\frac1{2\pi}\int_\R e^{iT\tau-it\tau^2}\chi(h\tau)\,d\tau\,.
\end{equation}
For every~$\lambda\ge0$, Fourier inversion gives
\begin{align*}
 2\int_\R g_{h,t}(T)\cos(T\lambda)\,dT
 &=\widehat g_{h,t}(\lambda)+\widehat g_{h,t}(-\lambda)\\
 &=\chi(h\lambda)e^{-it\lambda^2}\,.
\end{align*}
Only~$e^{-iT\lambda}$ in~$2\cos(T\lambda)$ contributes. Thus the frequency-localized form of~\eqref{eqKanaiSchrod} is exactly
\begin{equation}\label{eq:localized-kannai}
 [\chi(h\sqrt{-\Delta_D})e^{it\Delta_D}](Q,Q_0)
 =2\int_\R g_{h,t}(T)u(Q,Q_0,T)\,dT\,.
\end{equation}
In particular the cutoff acts on the spectral variable of the wave. It does not restrict its propagation time to a compact interval. The time localization will follow from the phase in~\eqref{eq:sch-wave-time}.

\paragraph{\textit{Integration in the wave frequency.}}
We denote by~$v_h^\#$ the free kernel localized by~$\chi_1(h\sqrt{-\Delta_{\R^3}})$ minus the Dirichlet kernel localized by~$\chi_1(h\sqrt{-\Delta_D})$. Each cutoff acts on its own Laplacian. We subtract~\eqref{eq:localized-kannai} for the two problems and use~\eqref{ubardiez}. With~$\chi=\chi_1$ this gives
\begin{align}
 v_h^\#(Q,Q_0,t)
 &=2\int_\R g_{h,t}(T)\bigl(u^\#(T)+u^\#(-T)\bigr)\,dT\notag\\
 &=\frac1\pi\int_0^\infty e^{-it\tau^2}\chi_1(h\tau)
 \bigl(\widehat{u^\#}(-\tau)+\widehat{u^\#}(\tau)\bigr)\,d\tau\notag\\
 &=\frac1{4\pi^2}\int_0^\infty e^{-it\tau^2}\chi_1(h\tau)\tau
 \bigl(I(Q,Q_0,\tau)+\overline{I(Q,Q_0,\tau)}\bigr)\,d\tau\,.\label{formvSchroddiez}
\end{align}
The second equality follows by inserting~\eqref{eq:sch-wave-time}, first against test functions in~$Q,Q_0$, since~$g_{h,t}$ is Schwartz for fixed~$h,t$. In the third line we used~\eqref{defHWE} and the reality of~$u^\#$. The conjugation affects only the wave amplitude and phase. The factor~$e^{-it\tau^2}$ is the same in both terms.

\subsection{A ray of length \texorpdfstring{$T_c$}{Tc}}\label{sec:one-ray}
We first consider a ray of optical length~$T_c>0$. For instance,
for a ray reflected transversally at~$P\in\partial\Omega$,
we have~$T_c=|P-Q_0|+|P-Q|$. The corresponding oscillatory
factors in~$I$ and~$\overline I$ are respectively~$e^{-i\tau T_c}$
and~$e^{i\tau T_c}$. After multiplication by~$e^{-it\tau^2}$,
only the latter gives rise to a stationary point for~$t,\tau>0$.
To see how the optical length determines the relevant wave
frequencies, we extend the cosine in~\eqref{eqKanaiSchrod}
evenly to the full line, with an additional factor~$1/2$.
In Fourier inversion, the contribution of~$\widehat{u^\#}(-\tau)$,
$\tau>0$, carries the factor~$e^{-iT\tau+i\tau T_c}$.
Together with the quadratic exponential in~\eqref{eqKanaiSchrod},
this gives the phase
\begin{equation*}
 \frac{T^2}{4t}-\tau(T-T_c)
 =\frac{(T-2t\tau)^2}{4t}-t\tau^2+T_c\tau\,.
\end{equation*}
The stationary equations in~$T$ and~$\tau$ are respectively
$T=2t\tau$ and~$T=T_c$. Integrating the Gaussian in~$T$ leaves
precisely the phase~$-t\tau^2+T_c\tau$ of the outgoing
contribution in~\eqref{formvSchroddiez}. In particular,
\begin{equation}\label{eq:Tc}
 T=T_c\,,\qquad \tau=\frac{T_c}{2t}\,,\qquad
 h_j\tau\sim1\quad\Longrightarrow\quad t/h_j\sim T_c\,.
\end{equation}
Thus, if~$2^{j_c}\le T_c/(2t)<2^{j_c+1}$, the stationary
frequency belongs to only a bounded number of dyadic intervals,
with~$|j-j_c|\lesssim1$.

\begin{lemma}[Contribution of one reflected ray]\label{lem:one-ray}
We assume that~$t/h\sim T_c$ and that the coefficient~$c(\tau)$ of~$e^{i\tau T_c}$ satisfies
\begin{equation*}
 |c(\tau)|+|\tau\partial_\tau c(\tau)|
 \le C/T_c\qquad(\tau\sim1/h)\,,
\end{equation*}
as for a reflected ray away from tangency. Then
\begin{equation}\label{eq:one-ray}
 \left|\int_0^\infty e^{-it\tau^2+i\tau T_c}
 \chi_1(h\tau)\tau c(\tau)\,d\tau\right|
 \lesssim h^{-2}\frac1{T_c}\frac{\sqrt t}{T_c}
 \sim t^{-3/2}\qquad(t/h\sim T_c)\,.
\end{equation}
\end{lemma}
\begin{proof}
We divide the frequency by its stationary value. This gives
\begin{equation*}
 \tau=\frac{T_c}{2t}\tilde\tau\,,\qquad
 -t\tau^2+T_c\tau
 =\frac{T_c^2}{4t}\bigl(1-(\tilde\tau-1)^2\bigr)\,.
\end{equation*}
When~$t/h\sim T_c$, the support of~$\chi_1(h\tau)$ in the
variable~$\tilde\tau$ lies in a fixed compact subinterval
of~$(0,\infty)$. The measure~$\tau\,d\tau$ contributes a
factor of order~$h^{-2}$, while the amplitude and its first
derivative in~$\tilde\tau$ are bounded by~$C/T_c$.
The quadratic oscillation yields the additional
factor~$\sqrt t/T_c$ by the second derivative estimate
in Lemma~\ref{lem:frequency}. Since~$T_c\sim t/h$, the product of the three factors is bounded by~$Ct^{-3/2}$.
\end{proof}

Near tangency, the boundary integral can no longer be
described by a single reflected ray with a smooth amplitude.
The point~$P$ remains a variable of integration and the
optical length~$\Phi(P,Q,Q_0)$ may have a degenerate
stationary point. We first use~\eqref{eq:localized-kannai}
to restrict the range of wave times. For the remaining frequencies we return to~\eqref{formvSchroddiez}.
We shall see how to obtain the same factor~$h/\sqrt t$ as in~\eqref{eq:one-ray} when the phase of the integral in~$P$ has a degenerate critical point.

\subsection{Which wave times contribute?}
We fix~$0<b<1/4$. The following estimates apply to any~$\chi\in C^\infty_c((b,b^{-1}))$, extended by zero. In particular they apply to~$\chi_1$. 

\begin{lemma}[Spectral projections]\label{lem:projection}
For~$B=D,N$ and~$R\ge1$ we have
\begin{equation}\label{eq:extension}
 \|\ind_{[0,R]}(\sqrt{-\Delta_B})\|_{L^2(\Omega)\to L^\infty(\Omega)}
 \le C R^{3/2}\,.
\end{equation}
Consequently a bounded spectral multiplier supported in~$[0,R]$ has
$L^1\to L^\infty$ norm at most~$CR^3$ times its supremum.
\end{lemma}

\begin{proof}
For~$v$ in the range of this projection, $\|\Delta_Bv\|_2\le R^2\|v\|_2$. The global elliptic estimate gives~$\|v\|_{H^2}\le CR^2\|v\|_2$ by a finite covering near the smooth compact boundary and the Euclidean estimate outside. We extend~$v$ to~$V$ on~$\R^3$ by an extension bounded both in~$L^2$ and in~$H^2$. In flattened boundary coordinates we can use~$3v(-x,y)-2v(-2x,y)$ for~$x<0$, matching the value and first derivative at zero, with a partition of unity. By Fourier inversion and Cauchy--Schwarz,
\begin{equation*}
 \|V\|_\infty\le C\|(1+|\xi|^2/R^2)^{-1}\|_2
 \bigl(\|V\|_2+R^{-2}\|\Delta V\|_2\bigr)
 \le CR^{3/2}\|v\|_2\,.
\end{equation*}
Inserting the projection on both sides of a multiplier supported in~$[0,R]$ and using duality bounds its~$L^1\to L^\infty$ norm by~$CR^3$ times the supremum of its symbol.
\end{proof}

\begin{lemma}[Restriction to wave times $T\sim t/h$]\label{lem:sch-wave-time}
We assume that~$0<h\le1$, $t\ge h^2$ and~$B=D,N$. If we multiply the integrand in~\eqref{eq:localized-kannai}, with~$\Delta_B$ in place of~$\Delta_D$, by a smooth function of~$hT/t$ supported in~$(b,4/b)$ and equal to one near~$[2b,2/b]$, the kernel of~$\chi(h\sqrt{-\Delta_B})e^{it\Delta_B}$ changes by at most~$C_Nh^{-3}(1+t/h^2)^{-N}$ for every~$N$.
\end{lemma}
\begin{proof}
The first derivative in~$\tau$ of the phase in~\eqref{eq:sch-wave-time} is~$T-2t\tau$. On~$b<h\tau<b^{-1}$ this derivative can vanish only for~$2bt/h<T<2t/(bh)$. Where the cutoff differs from one,~$|T-2t\tau|\gtrsim|T|+t/h$. In the rescaled variable~$h\tau$, each integration by parts gains a factor~$O(h/(|T|+t/h))$. The omitted function and its~$k$th time derivative are bounded by
\begin{equation*}
 C_{k,N}h^{-1-k}\bigl(1+|T|/h+t/h^2\bigr)^{-N}\,,
\end{equation*}
since~$h/t\le h^{-1}$ for derivatives of the cutoff. Integrating in~$T$ with~$N+1$ in place of~$N$, and integrating by parts~$m$ times there when~$h\lambda\ge1$, bounds its cosine transform by~$C_{m,N}(1+h\lambda)^{-m}(1+t/h^2)^{-N}$.

We apply Lemma~\ref{lem:projection} to the resulting multiplier on~$[0,1/h]$
and then on~$[2^j/h,2^{j+1}/h]$, $j\ge0$. Taking~$m>3$, we obtain the stated bound since~$\sum_{j\ge0}2^{(3-m)j}<\infty$.
\end{proof}

For~$0<t\le h^2$, two applications of~\eqref{eq:extension} with~$R=1/(bh)$ bound the full dyadic kernel by~$Ch^{-3}$. These bounds and the bounds for the omitted terms in Lemma~\ref{lem:sch-wave-time} sum to~$O(t^{-3/2})$, since
\begin{equation}\label{eq:sch-sum}
 \sum_{j\ge j_0} h_j^{-3}(1+t/h_j^2)^{-2}
 \le \sum_{h_j\ge\sqrt t}h_j^{-3}
       +t^{-2}\sum_{h_j<\sqrt t}h_j\lesssim t^{-3/2}\,,
\end{equation}
where the sums on the right are over the same indices. The free high frequency sum is the free kernel minus its convolution with the inverse Fourier transform
of~$\kappa(h_{j_0}|\cdot|)$. By scaling, the~$L^1$ norm
of the latter is independent of~$j_0$, so the sum is
bounded by~$Ct^{-3/2}$. We shall estimate the boundary contribution in~\eqref{formvSchroddiez}.

The wave from~$Q_0$ cannot be affected at~$Q$ by the boundary before the time
\begin{equation}\label{eq:first-time}
 T_\partial=\inf_{P\in\partial\Omega}(|P-Q_0|+|P-Q|)\ge\max\{a+r,|Q-Q_0|\}\,.
\end{equation}
Here and below, when both boundary conditions are considered, $u(Q,Q_0,T)$ denotes the kernel of~$\cos(T\sqrt{-\Delta_B})$ for the chosen~$B$.
The difference~$u-u_{\rm free}$ solves the wave equation in~$\Omega$
with zero initial data. Its boundary data at~$P$ are~$-u_{\rm free}$
in the Dirichlet case and~$-\partial_\nu u_{\rm free}$ in the Neumann
case. At~$P$ they vanish until time~$|P-Q_0|$, and a disturbance at~$P$ takes at least another~$|Q-P|$ to reach~$Q$. By finite propagation speed and evenness in~$T$,
\begin{equation*}
 u(Q,Q_0,T)=u_{\rm free}(Q,Q_0,T)\qquad (|T|<T_\partial)\,.
\end{equation*}
If~$t\ge h^2$ and~$4t/(bh)<T_\partial$, the time cutoff in
Lemma~\ref{lem:sch-wave-time} is supported in this interval.
The two localized Schr\"odinger kernels therefore differ by at most
$C_Nh^{-3}(1+t/h^2)^{-N}$.

\begin{lemma}[Large wave times]\label{sec:late}
For either boundary condition there is a constant~$C_*>\operatorname{diam}\Theta$ such that, for every~$m\ge1$,
\begin{equation}\label{eq:late}
 |u(Q,Q_0,T)|\le C_m(1+T)^{-m}\,,\qquad T\ge2(a+r+C_*)\,.
\end{equation}
\end{lemma}
\begin{proof}
Melrose~\cite{mel79} studied local energy decay for non-trapping obstacles in odd dimensions.
We give the pointwise argument for both boundary conditions.

We first prove decay for~$Q,Q_0$ in a fixed ball. For a point outside the ball we shall use the free wave equation to reduce the estimate to points inside it.

We consider compact sets~$K_0,K_1\subset\overline\Omega$
and~$J\subset(0,\infty)$. If no ray joins~$K_0$ to~$K_1$
in a time belonging to~$J$, then for every~$k\ge0$,
\begin{equation}\label{eq:no-ray-local}
 \sup_{Q_0\in K_0,\,Q\in K_1,\,T\in J}
 |\partial_T^k u(Q,Q_0,T)|<\infty\,.
\end{equation}
By strict convexity each ray reflects at most once and continues
straight at tangency. Compactness of the directions and reflection
points thus allows us to enlarge the three sets slightly.

We denote by~$S_B(T)$ the operator~$\sin(T\sqrt{-\Delta_B})/\sqrt{-\Delta_B}$.
For~$f\in L^2(\Omega)$ supported near~$K_0$, the wave~$S_B(T)f$ has finite energy.
Every ray traced back from~$J\times K_1$ reaches time zero outside~$\operatorname{supp}f$.
By finite propagation speed, the wave vanishes in a space-time neighbourhood of each such point.
Thus~\cite[Corollary~8.4 and Theorem~8.5]{vasy} give all time derivatives
of~$S_B(T)f$ in~$H^1$ near~$J\times K_1$, since~$\partial_T$ is tangent to the boundary.
The wave equation and elliptic regularity give all spatial derivatives
there, with bounds proportional to~$\|f\|_2$ by the closed graph theorem
since~$\|S_B(T)f\|_2\le |T|\|f\|_2$.
Evaluating at~$Q$ and using duality gives a local~$L^2$ bound
in~$Q_0$ for every time derivative of~$u$. To apply the equation in~$Q_0$, we first average in~$Q$ against smooth approximations of~$\delta_Q$ of unit~$L^1$ norm.
By symmetry these averages satisfy the same boundary condition in~$Q_0$.
The bounds just proved, also for two more time derivatives, give uniform local~$H^2$ bounds in~$Q_0$ by elliptic regularity.
Passing to the weak limit and using~$H^2\hookrightarrow L^\infty$ gives~\eqref{eq:no-ray-local}.

We fix~$R_0$ with~$\Theta\subset B(0,R_0)$. For~$R>R_0$ any ray joining two points
of~$B(0,R)$ has length at most~$4R$. We choose~$\varphi\in C_c^\infty(B(0,R))$
equal to one near~$\overline{B(0,R_0)}$.
The preceding bounds show that~$\varphi S_B(T)\varphi$ and all its time derivatives
map~$L^2$ into the domain of~$-\Delta_B$, uniformly on compact intervals in~$(4R,\infty)$.
Taylor's formula with the bound for the next two derivatives gives smoothness in operator norm.
This verifies~\cite[Definition~4.42]{dyatlovzworski}.

For~$\operatorname{Im}z>0$ we write~$R_B(z)=(-\Delta_B-z^2)^{-1}$.
By~\cite[Theorem~4.43]{dyatlovzworski} (for a quantitative version of the argument we refer to~\cite{galkowski}),
$\varphi R_B(z)\varphi$ has no poles for~$|z|$ large and
$\operatorname{Im}z>-\log|z|$, and satisfies
\begin{equation}\label{eq:log-res}
 \|\varphi R_B(z)\varphi\|_{2\to2}
 \le C|z|^{-1}e^{L|\operatorname{Im}z|}\,.
\end{equation}

The same bound holds between any two fixed compact cutoffs by choosing~$\varphi$ equal to one on both supports.
For~$\operatorname{Im}z>0$ we have
$\int_0^\infty e^{izT}S_B(T)\,dT=R_B(z)$.
Since there are no real poles, including at zero
(Lemma~\ref{lem:real-resolvent} below), we may move the line of Fourier
inversion from~$\operatorname{Im}z=1$ to
$z=\xi-i\epsilon\log(2+\xi^2)$ for small~$\epsilon>0$.
Testing first against a smooth function compactly supported in~$T>0$
makes the integrals on the vertical sides tend to zero.
By~\eqref{eq:log-res} and continuity for bounded~$\xi$, the integrand
for~$\varphi\partial_T^j S_B(T)\varphi$ has~$L^2\to L^2$ norm at most
\begin{equation*}
 C_j(1+|\xi|)^{j-1}(2+\xi^2)^{-\epsilon(T-L)}
 \le C_j e^{-cT}(1+|\xi|)^{-2}
\end{equation*}
for large~$T$. Taking~$\varphi=1$ near~$\overline{B(0,R)}$,
with support in a larger ball, we obtain for~$|Q|,|Q_0|\le R$
\begin{equation}\label{eq:cos-compact}
 |\partial_T^k u(Q,Q_0,T)|\le Ce^{-cT}\,,\qquad
 0\le k\le2\,,\quad T\ge T_R\,.
\end{equation}

Indeed~$u$ is the kernel of~$\partial_T S_B(T)$ and the local~$H^2$
estimate uses two more time derivatives in each variable, so~$j\le7$ suffices.

We now choose~$R$ so that~$B(0,R)$ contains all points within distance one of~$\Theta$.
When~$r\ge1$, we choose a smooth function~$\psi$ equal to zero within distance~$1/4$ of~$\Theta$ and to one at distance at least~$1/2$.
Extending~$\psi u$ by zero into~$\Theta$ gives
$(\partial_T^2-\Delta)(\psi u)=[-\Delta,\psi]u$ in~$\R^3$.
For~$Y\in\operatorname{supp}\nabla\psi$ we have
$r-1/2\le |Q-Y|\le r+C$, where~$C=1+\operatorname{diam}\Theta$.
For~$T>\max\{|Q-Q_0|,r+C\}$ the free wave with the given initial data vanishes at~$Q$.
The free sine kernel therefore gives
\begin{equation*}
 u(Q,Q_0,T)=\frac1{4\pi}\int_\Omega
 \frac{([-\Delta,\psi]u)(Y,Q_0,T-|Q-Y|)}{|Q-Y|}\,dY\,.
\end{equation*}
Writing~$d=|Q-Y|$, we use
\begin{equation*}
 (\nabla_Yu)(Y,Q_0,T-d)
 =\nabla_Y[u(Y,Q_0,T-d)]+\nabla_Yd\,\partial_Tu(Y,Q_0,T-d)\,.
\end{equation*}
After integration by parts in~$Y$, only~$u$ and~$\partial_Tu$ remain, with bounded coefficients since~$d\ge1/2$.
These identities hold first after testing in~$T$.
We now take~$C_*\ge 2C+T_R$ and~$T\ge 2(a+r+C_*)$.
If~$a\ge1$, we use the same formula in~$Q_0$ by symmetry, directly
when~$r<1$, and otherwise at time~$T-|Q-Y|>a+C\ge |Y-Q_0|$.
The two spatial variables now lie in~$B(0,R)$ and at most two time derivatives occur.
The remaining wave time is at least
$T-a-r-2C\ge T/2+T_R$. Hence~\eqref{eq:cos-compact} proves~\eqref{eq:late}.
The free kernel vanishes in this range since
$|Q-Q_0|\le a+r+\operatorname{diam}\Theta$.
\end{proof}

\noindent\textit{The remaining frequencies.}
For~$bt/h\ge2(a+r+C_*)$, estimate~\eqref{eq:late} holds on the support of the time cutoff in Lemma~\ref{lem:sch-wave-time}. Using~$|g_{h,t}|\le C/h$ and the length of the interval bounds the contribution on this support by
\begin{equation}\label{eq:late-sum}
 \frac{C_m}{t}\left(\frac{t}{h}\right)^2(1+t/h)^{-m}\,.
\end{equation}
Here~$t/h\gtrsim 1+t$ since~$h\le1$ and~$bt/h\ge2C_*$. As~$j$ increases by one, $t/h_j$ doubles. The sum is~$O(t^{-1}(1+t)^{2-m})=O(t^{-3/2})$ for~$m\ge3$. Combining this estimate with the restriction imposed by~$T_\partial$, we are left with
\begin{equation*}
 \frac b4\max\{a+r,|Q-Q_0|\}\le t/h\le 2(a+r+C_*)/b\,.
\end{equation*} Since~$r\le a$, for~$a\ge c_0>0$ this gives~$t/h\sim1+a$ with constants depending on~$c_0$ and hence only a bounded number of indices. For these indices we return to the exact spectral formula, without the time cutoff.

\subsection{Bounded frequencies, including zero}\label{sec:neumann-low}
Here we only assume that~$\Theta$ is smooth and compact and that its exterior in~$\R^3$ is connected.
We fix~$\chi_0\in C^\infty_c([0,\infty))$, for instance~$\chi_0(\tau)=\kappa(h_{j_0}\tau)$ in~\eqref{eq:dyadic}.
We write~$H_{\chi_0}$ for the kernel of~$\chi_0(\sqrt{-\Delta_B})S_B(T)$.

\begin{lemma}[Dispersion at bounded frequencies]\label{lem:low}
For~$B=D,N$ we have
\begin{equation}\label{eq:neumann-bounded-frequencies}
 \|\chi_0(\sqrt{-\Delta_B})e^{it\Delta_B}\|_{L^1(\Omega)\to L^\infty(\Omega)}
 \le C_{\chi_0,\Omega}(1+|t|)^{-3/2}\qquad(t\in\R)\,.
\end{equation}
\end{lemma}

For~$|t|\le1$ the result follows from Lemma~\ref{lem:projection} with~$R$ larger than the frequencies in the support of~$\chi_0$.
For~$t\ge1$, the factor~$T$ in~\eqref{formvSchrod} shows that it suffices to prove
\begin{equation}\label{eq:moment}
 \sup_{Q,Q_0\in\Omega}\int_0^\infty T|H_{\chi_0}(Q,Q_0,T)|\,dT<\infty\,.
\end{equation}
Indeed, after integration against two test functions~$f,g$, the integral of the absolute value is then bounded by~$C\|f\|_1\|g\|_1$.
Dominated convergence gives~\eqref{formvSchrod} with the cutoff and a constant of modulus~$1/(2\sqrt\pi\,t^{3/2})$. For negative times we conjugate the formula with the conjugate cutoff.

When both points lie in a fixed ball, we shall obtain~\eqref{eq:moment} by three integrations by parts in the frequency.
When a point goes to infinity, differentiating the exponential in the Green function would introduce a large distance.
We shall keep this exponential and see how it translates the wave time.

We write~$G_B(Q,Q_0;\tau)$ for the kernel of~$R_B(\tau)=(-\Delta_B-(\tau+i0)^2)^{-1}$ and
$G_0(Q,Q_0;\tau)=e^{i\tau|Q-Q_0|}/(4\pi|Q-Q_0|)$ for the free kernel.

\begin{lemma}[The resolvent on the real axis]\label{lem:real-resolvent}
For~$B=D,N$, the resolvent~$R_B(z)$ on compactly supported data extends meromorphically to~$\mathbb C$ with no real poles, including at zero.
On fixed balls its derivatives in~$\tau$ are bounded from~$L^2$ to~$H^2$ uniformly on compact real intervals.
\end{lemma}
\begin{proof}
We give the argument in dimension three, cf.~\cite[Theorem~4.4]{dyatlovzworski}.
On a fixed ball containing~$\Theta$ in its interior we choose smooth compactly supported cutoffs~$\chi_1^*,\chi^*,\chi_2^*$ equal to one near~$\Theta$, each equal to one on a neighbourhood of the support of the preceding one. For data supported in this ball we set
\begin{equation*}
 A(z)=\chi_2^*R_B(iM)\chi^*+(1-\chi_1^*)R_0(z)(1-\chi^*)\,,
\end{equation*}
where~$M>1$ and~$R_0(z)$ has the free kernel just displayed, acting on data extended by zero. The free resolvent is entire from compactly supported~$L^2$ to local~$H^2$ by its kernel and interior elliptic regularity. The boundary condition holds for~$A(z)$, and~$(-\Delta_B-z^2)A(z)=I+K(z)$ with
\begin{align*}
 K(z)={}&\bigl([-\Delta,\chi_2^*]-(M^2+z^2)\chi_2^*\bigr)R_B(iM)\chi^*\\
 &+[-\Delta,1-\chi_1^*]R_0(z)(1-\chi^*)\,.
\end{align*}
On~$L^2$ of the exterior part of the ball, $K(z)$ is compact by the local~$H^2$ estimate and Rellich's theorem. At~$z=iM$ only first order commutators remain. Their norms are~$O(M^{-1})$ after composition with the resolvents, by the energy identity. We fix~$M$ large enough that~$I+K(iM)$ is invertible. The analytic Fredholm theorem gives a meromorphic inverse of~$I+K(z)$, and~$A(z)(I+K(z))^{-1}$ agrees with~$R_B(z)$ near~$iM$ by uniqueness. Enlarging the ball gives continuation for arbitrary compactly supported data into local~$H^2$ up to the boundary.

We now exclude real poles for both boundary conditions, cf.~\cite[Theorems~4.18 and~4.19]{dyatlovzworski}. If a pole existed, a nonzero leading Laurent coefficient applied to a compactly supported datum would give a homogeneous solution~$w$ at that frequency. For a smooth~$\psi$ vanishing on a ball containing the obstacle and the datum, equal to one outside a larger ball, the resolvent identity outside the obstacle gives
\begin{equation*}
 \psi w=G_0(\tau)*[-\Delta,\psi]w\,.
\end{equation*}
Indeed, we take the leading coefficient in the same identity for the resolvent, valid first in the upper half-plane. At~$\tau=0$ this implies~$w=O(|Q|^{-1})$ and~$\nabla w=O(|Q|^{-2})$. Green's identity on expanding balls then gives~$\|\nabla w\|_2=0$, so that~$w=0$ by connectedness and decay. In particular a constant Neumann solution cannot produce a pole. At a real~$\tau\ne0$ the same representation gives~$w(R\omega)=R^{-1}e^{i\tau R}w_\infty(\omega)+O(R^{-2})$, with radial derivative~$i\tau w+O(R^{-2})$. The imaginary part of Green's identity yields~$\tau\|w_\infty\|_2^2=0$. Each spherical harmonic coefficient outside the ball is a linear combination of the two radial Hankel solutions, with leading terms proportional to~$R^{-1}e^{\pm i|\tau|R}$. Decay of order~$R^{-2}$ forces both coefficients to vanish. Unique continuation in the connected exterior gives~$w=0$ again.
\end{proof}

\begin{lemma}[Both points in a fixed ball]\label{lem:compact-sine}
For any fixed~$R>0$ and~$|Q|,|Q_0|\le R$,
\begin{equation*}
 |H_{\chi_0}(Q,Q_0,T)|\le C_{R,\chi_0}(1+|T|)^{-3}\,.
\end{equation*}
\end{lemma}
\begin{proof}

For either boundary condition, zero is not an eigenvalue of~$-\Delta_B$.
Indeed, if~$f$ belongs to the domain of~$\Delta_B$ and satisfies
$-\Delta_B f=0$, integration by parts gives
$\|\nabla f\|_{L^2(\Omega)}^2=0$.
Since~$\Omega$ is connected, $f$ is constant and must vanish,
as~$\Omega$ has infinite volume and~$f\in L^2(\Omega)$.
For~$\tau>0$, Stone's formula~\cite[Theorems~4.20 and~B.10]{dyatlovzworski} gives the spectral density~$(2\tau/\pi)\operatorname{Im}G_B$ for~$\sqrt{-\Delta_B}$, since~$d(\tau^2)=2\tau\,d\tau$. Indeed on the spectral variable~$\lambda$ of~$-\Delta_B$, the imaginary part of~$(\lambda-E-i\epsilon)^{-1}/\pi$ is the Poisson kernel~$\epsilon/(\pi((\lambda-E)^2+\epsilon^2))$. Testing in~$E>0$ and letting~$\epsilon\downarrow0$ recovers the spectral measure, while the localized resolvent converges uniformly on compact subintervals by regularity on the real axis. Using~$G_B(Q,Q_0;-\tau)=\overline{G_B(Q,Q_0;\tau)}$ we obtain
\begin{align}
 H_{\chi_0}(Q,Q_0,T)
 &=\frac2\pi\int_0^\infty\sin(T\tau)\chi_0(\tau)\operatorname{Im}G_B(Q,Q_0;\tau)\,d\tau\notag\\
 &=\frac1{\pi i}\int_\R e^{iT\tau}\chi_0(|\tau|)\operatorname{Im}G_B(Q,Q_0;\tau)\,d\tau\,.\label{eq:sin-low}
\end{align}
The factor~$\tau$ in the spectral density cancels the denominator in the sine operator. These formulas hold first between test functions. We give bounds uniform up to the diagonal.

By Lemma~\ref{lem:real-resolvent}, local~$H^2$ regularity and point evaluation in~$Q$ give local~$L^2_{Q_0}$ bounds for~$B_j=\partial_\tau^j\operatorname{Im}G_B$, $0\le j\le3$. For pointwise bounds in the second variable, we set~$B_{-1}=B_{-2}=0$ and use
\begin{equation*}
 (-\Delta_{Q_0}-\tau^2)B_j=2j\tau B_{j-1}+j(j-1)B_{j-2}\,,\qquad 0\le j\le3\,,
\end{equation*}
with the homogeneous boundary condition in~$Q_0$. To justify this up to the boundary, we apply the differentiated resolvent difference~$\partial_\tau^j[(R_B(\tau)-R_B(-\tau))/(2i)]$ to smooth approximations of~$\delta_Q$ of unit~$L^1$ norm. Duality and the local~$L^2\to H^2$ bounds give uniform local~$L^2$ bounds for these solutions and the lower derivatives. Their equations follow by differentiation, since the two sources cancel. The local elliptic estimate gives uniform~$H^2$ bounds on a smaller ball. By symmetry, the weak limits are~$B_j(Q,\cdot)$, with the same boundary condition. Starting on a slightly larger ball and using~$H^2\hookrightarrow L^\infty$ gives the bounds on~$|Q|,|Q_0|\le R$, including the diagonal. The odd function~$B_0$ vanishes at zero. Thus~$\chi_0(|\tau|)B_0$ is~$C^1$ across zero even if~$\chi_0'(0)\ne0$. Three integrations by parts on the two half-lines give~$O((1+|T|)^{-3})$ in~\eqref{eq:sin-low}, using absolute integration for~$|T|\le1$. Only a bounded jump of the second derivative can occur at zero. The term from this jump is bounded by~$C|T|^{-3}$ for~$|T|\ge1$.
\end{proof}

We fix~$R_*>1$ with~$\Theta\subset B(0,R_*)$. By symmetry, if one point lies outside~$B(0,6R_*)$, we may assume that it is~$Q_0$.

\begin{lemma}[One or both points outside the ball]\label{lem:low-far}
We assume that~$|Q_0|\ge6R_*$. We take~$\ell=|Q_0|$ if~$|Q|\le6R_*$ and~$\ell=|Q_0|+|Q|$ otherwise. Then
\begin{equation}\label{eq:length}
 G_B-G_0=e^{i\tau\ell}c(\tau)\,,\qquad
 \max_{0\le j\le3}|\partial_\tau^j c(\tau)|\le C/(1+\ell)
\end{equation}
on any fixed compact frequency interval, uniformly in the two points.
\end{lemma}
\begin{proof}
We choose~$\psi$ smooth, equal to one near~$\Theta$ and supported in~$B(0,2R_*)$. For~$W=G_B(\cdot,Q_0;\tau)-G_0(\cdot,Q_0;\tau)$ we have
\begin{equation*}
 W=-\psi G_0(\cdot,Q_0;\tau)+R_B(\tau)[-\Delta,\psi]G_0(\cdot,Q_0;\tau)\,.
\end{equation*}
Indeed~$W+\psi G_0$ has homogeneous boundary data for either condition, and its equation has precisely the commutator on the right since~$\psi(Q_0)=0$. This identity holds first in the upper half-plane and continues to real frequencies. On the support of~$\psi$,
\begin{equation*}
 |Q_0|e^{-i\tau|Q_0|}G_0(Y,Q_0;\tau)
 =\frac{|Q_0|}{4\pi|Y-Q_0|}e^{i\tau(|Y-Q_0|-|Q_0|)}\,.
\end{equation*}
The right hand side and all its derivatives in~$Y,\tau$ are bounded on the indicated sets.
Thus the first three frequency derivatives of~$|Q_0|e^{-i\tau|Q_0|}[-\Delta,\psi]G_0$ are bounded in~$L^2$, as is the function itself.
By Lemma~\ref{lem:real-resolvent}, the corresponding bounds for~$|Q_0|e^{-i\tau|Q_0|}W$ hold in~$H^2$ on the fixed ball. This proves~\eqref{eq:length} for~$|Q|\le6R_*$, including the continuous extension of the difference to the diagonal.

For~$|Q|>6R_*$ we choose a smooth~$\vartheta$ equal to zero on~$B(0,2R_*)$ and to one outside~$B(0,3R_*)$.
Since both Green functions satisfy
\begin{equation*}
 (-\Delta-\tau^2)G_B(\cdot,Q_0;\tau)
 =(-\Delta-\tau^2)G_0(\cdot,Q_0;\tau)
 =\delta_{Q_0}\qquad\text{in }\Omega,
\end{equation*}
their difference~$W$ satisfies $(-\Delta-\tau^2)W=0$ in~$\Omega$.
As~$\vartheta$ vanishes near the obstacle, extending~$\vartheta W$
by zero to~$\R^3$ gives
\begin{equation*}
 (-\Delta-\tau^2)(\vartheta W)=[-\Delta,\vartheta]W
 \qquad\text{in }\R^3.
\end{equation*}
Applying the free resolvent, first for $\operatorname{Im}\tau>0$
and then by continuation to real frequencies, we obtain
\begin{equation*}
 \vartheta W=G_0(\tau)*[-\Delta,\vartheta]W\,.
\end{equation*}
The commutator is supported in~$2R_*\le |Y|\le3R_*$. The preceding~$H^2$ bounds give the same bounds in~$L^1$ for the commutator after multiplication by~$|Q_0|e^{-i\tau|Q_0|}$.
We now write the free kernel with~$Q$ in place of~$Q_0$ in the preceding calculation.
After removing~$e^{i\tau(|Q|+|Q_0|)}$, we obtain a bound~$C/(|Q||Q_0|)\le C'/(1+\ell)$ for the coefficient and its first three derivatives.
\end{proof}
 
\begin{proof}[Conclusion of the proof of Lemma~\ref{lem:low}]
Lemma~\ref{lem:compact-sine} gives~\eqref{eq:moment} for two points in the ball.
For~$|Q_0|\ge6R_*$, we treat the difference with the free kernel first. We use Lemma~\ref{lem:low-far}. Since the equation has real coefficients, $c(-\tau)=\overline{c(\tau)}$ in~\eqref{eq:length}.
Writing
\begin{equation*}
 F(s)=\int_\R e^{is\tau}\chi_0(|\tau|)c(\tau)\,d\tau\,,
\end{equation*}
we obtain from~\eqref{eq:sin-low} that the contribution of~$G_B-G_0$ is
$-(F(T+\ell)-F(\ell-T))/(2\pi)$.
For the even cutoff in~\eqref{eq:dyadic}, three integrations by parts give the bound
\begin{equation*}
 \frac C{1+\ell}\big((1+|T-\ell|)^{-3}+(1+|T+\ell|)^{-3}\big)\,.
\end{equation*}
The integral of this bound against~$T\,dT$ is uniformly bounded. The factor~$(1+\ell)^{-1}$ compensates for the translation by~$\ell$.
For arbitrary~$\chi_0$, the first derivative of~$\chi_0(|\tau|)c(\tau)$ may jump at zero.
Integrating by parts on each half-line gives
\begin{equation*}
 |F(s)|\le\frac{C}{(1+\ell)(1+|s|)^2}\,,\qquad
 F(s)=-\frac{2\chi_0'(0)c(0)}{s^2}
       +O\big((1+\ell)^{-1}|s|^{-3}\big)\quad (|s|\ge1)\,.
\end{equation*}
For~$0<T\le2(1+\ell)$, the moment is bounded by~$C(1+\ell)\|F\|_1\le C'$.
For larger~$T$, the leading terms in the difference give a bound~$CT^{-3}$ since
$|(T+\ell)^{-2}-(T-\ell)^{-2}|\lesssim\ell T^{-3}$. Thus the remaining integral converges uniformly.

The free kernel has the same form~\eqref{eq:length} with~$\ell=|Q-Q_0|$ and~$c=1/(4\pi\ell)$ when~$\ell\ge1$.
For~$\ell<1$, its imaginary part~$\sin(\tau\ell)/(4\pi\ell)$ has uniformly bounded derivatives on the fixed frequency interval, with value~$\tau/(4\pi)$ at~$\ell=0$.
The integrations by parts of Lemma~\ref{lem:compact-sine} apply. This proves~\eqref{eq:moment} and hence~\eqref{eq:neumann-bounded-frequencies}.
\end{proof}

\subsection{The integral in the wave frequency}\label{sec:radial}
The next two estimates will allow us to integrate in~$\tau$ even when the spatial phase has a critical point. We write~$D_\tau=\tau\partial_\tau$.

\begin{lemma}[Integration in $\tau$]\label{lem:frequency}
For~$t>0$, $\Phi\in\R$ independent of~$\tau$ and~$c\in C_c^1((b/h,1/(bh)))$,
\begin{equation}\label{eq:sch-radial}
 \left|h\int e^{-it\tau^2+i\tau\Phi}c(\tau)\,d\tau\right|
 \le C\frac{h}{\sqrt t}\left(\|c\|_\infty+\int|\partial_\tau c|\,d\tau\right)\,.
\end{equation}
If in addition~$|\Phi|\le bt/h$ and~$c\in C_c^2((b/h,1/(bh)))$, the left hand side is bounded by
\begin{equation}\label{eq:radial-twice}
 C(h^2/t)^2\max_{0\le j\le2}\|D_\tau^jc\|_\infty\,.
\end{equation}
\end{lemma}
\begin{proof}
Indeed the interval~$|2t\tau-\Phi|\le\sqrt t$ has length~$t^{-1/2}$, and on either side integration by parts uses the monotonicity of~$(2t\tau-\Phi)^{-1}$. If~$|\Phi|\le bt/h$, the phase in the variable~$h\tau$ has first derivative of modulus at least~$bt/h^2$ and second derivative~$-2t/h^2$. With~$v=h\tau$ we write this phase as~$(t/h^2)f(v)$, where~$f(v)=-v^2+(h\Phi/t)v$. Since~$|f'|\ge b$ on the support, the operator~$A\mapsto\partial_v(A/f')$ applied twice to~$c(v/h)$ has~$L^1_v$ norm bounded by~$C_b\max_{0\le j\le2}\|(\tau\partial_\tau)^jc\|_\infty$. This gives~\eqref{eq:radial-twice} by two integrations by parts.
\end{proof}

For~$t\ge h^2$ and~$T\sim t/h$, the spatial gain we seek is~$h/T\sim h^2/t$. In the variable~$h\tau$ the quadratic oscillation has parameter~$t/h^2$. Its inverse square root is the factor~$h/\sqrt t$ in~\eqref{eq:sch-radial}. Starting from the size~$h^{-3}$ of the localized kernel we therefore seek
\begin{equation}\label{eq:target}
 h^{-3}\frac{h^2}{t}\frac h{\sqrt t}=t^{-3/2}\,.
\end{equation}
For fixed~$h,t,Q,Q_0$ we choose the intervals in the spatial variables independently of~$\tau$. We can then integrate in~$\tau$ before taking absolute values in space.

\begin{lemma}[Integration in a spatial variable and in $\tau$]\label{lem:joint}
We work on a bounded interval~$J$ with~$\Phi\in C^2(\overline J;\R)$ and a smooth amplitude~$A$ on~$\overline J\times\R$, compactly supported in~$b<h\tau<1/b$. We assume that
\begin{equation*}
 \sup_{\tau}\sum_{p=0}^1\left(\|D_\tau^p A(\cdot,\tau)\|_{L^\infty(J)}
 +\|\partial_s D_\tau^p A(\cdot,\tau)\|_{L^1(J)}\right)\le B\,.
\end{equation*}
If~$|\Phi^{\prime\prime}|\ge m>0$ on~$J$, then
\begin{equation}\label{eq:joint}
 \left|h\int\!\!\int_J e^{-it\tau^2+i\tau\Phi(s)} A(s,\tau)\,ds\,d\tau\right|
 \le C_b B\,\frac h{\sqrt t}\sqrt{\frac hm}\,.
\end{equation}
If instead~$\Phi'$ is monotone and~$|\Phi'|\ge d>0$, the same estimate holds with~$h/d$ in place of~$\sqrt{h/m}$.
\end{lemma}
\begin{proof}
When~$|\Phi''|\ge m$, the set~$|\Phi'|\le\sqrt{hm}$ is an interval of length at most~$2\sqrt{h/m}$. On it we apply~\eqref{eq:sch-radial} at fixed~$s$.
On either side we integrate first in~$s$ using~$(i\tau\Phi')^{-1}\partial_s$.
The supremum and total variation of~$1/\Phi'$ are at most~$C/\sqrt{hm}$.
By~\eqref{eq:sch-radial}, the boundary terms and the integral containing~$\partial_s(1/\Phi')$ are bounded by~$C_b B(h/\sqrt t)h/\sqrt{hm}$.
For the term containing~$F=\partial_s A$ we use the same estimate and
\begin{equation*}
 \int\sup_\tau|F(s,\tau)|\,ds\le\iint|\partial_\tau F(s,\tau)|\,d\tau\,ds \le\log(b^{-2})\sup_\tau\|\tau\partial_\tau F(\cdot,\tau)\|_{L^1_s}\,.
\end{equation*}
This gives~\eqref{eq:joint}. When~$\Phi'$ is monotone and~$|\Phi'|\ge d$, the integration by parts applies on all of~$J$ with~$C/d$ in place of~$C/\sqrt{hm}$.
\end{proof}

At a nondegenerate spatial critical point we retain the exponential of the critical value. In Morse coordinates the remaining integral in~$k$ variables has phase~$\mu X\cdot JX/2$, where~$J=\operatorname{diag}(\pm1,\ldots,\pm1)$ and~$\mu\ge1$ is proportional to~$\tau$. For a compactly supported smooth amplitude~$c$ this integral equals
\begin{equation*}
 (2\pi/\mu)^{k/2}e^{i\pi\operatorname{sgn}(J)/4}
 \int e^{-i\xi\cdot J\xi/(2\mu)}\widehat c(\xi,\tau)\,\frac{d\xi}{(2\pi)^k}\,.
\end{equation*}
This follows by Gaussian regularization and Fourier inversion. Replacing the last exponential by one changes the integral by~$O(\mu^{-1})$ before multiplication by~$(2\pi/\mu)^{k/2}e^{i\pi\operatorname{sgn}(J)/4}$. The same estimate holds after any fixed number of derivatives~$D_\tau$ for amplitudes with uniform symbol bounds, since each resulting difference or derivative is bounded by~$\mu^{-1}$ times a polynomial in~$\xi$. Uniform smooth symbol estimates on the chart give the required integrable Fourier majorants. The same bound holds for~$b\le\mu\le1$ by absolute integration on the fixed chart. We use both signs of the spatial phases.

\section{A source away from the boundary}\label{sec:construction}
We assume that~$r\le a$ and~$a\ge c_0>0$. For the Dirichlet problem, Section~\ref{sec:wave} reduces the proof to the estimate
\begin{equation*}
 |v_h^\#(Q,Q_0,t)|\lesssim t^{-3/2}\qquad\text{for }t\ge h^2\,,\quad t/h\sim1+a\,.
\end{equation*}
When~$r$ is bounded below we integrate the normal derivative of the wave over~$\partial\Omega$. When~$Q$ is close to the boundary we evaluate the outgoing Green function directly at~$Q$.

\subsection{The boundary integral and the Green function}
To check the sign of the boundary term in~\eqref{ubardiez}, we extend the forward Dirichlet cosine~$u_+$ by zero through~$\Theta$. Since the trace vanishes and~$\nabla\mathbf 1_\Omega=\nu\,dP$ in distributions, its wave operator is~$\delta'_0(T)\delta_{Q_0}-(\partial_\nu u_+)\,dP$, where~$dP$ denotes surface measure. Convolution in time and space with~$\delta(T-|X|)/(4\pi|X|)$ gives the first line of~\eqref{ubardiez}. Evenness of the cosine gives the second. The identity follows first for smooth interior data by Green's formula and then for the kernels by duality.

For~$r$ bounded below we use the layer potential~\eqref{formvSchroddiez}. The first line below defines the normalized trace~$a_{Q_0}$. Substitution in~\eqref{ubardiez} and~\eqref{defHWE} gives the second line.
\begin{align}
 \widehat{\partial_\nu u_+}(\tau,P)&=\tau^2\frac{e^{-i\tau|P-Q_0|}}{|P-Q_0|}a_{Q_0}(\tau,P)\,,\notag\\
 I(Q,Q_0,\tau)&=\int_{\partial\Omega}e^{-i\tau\Phi(P,Q,Q_0)}
 \frac{\tau a_{Q_0}(\tau,P)}{|P-Q_0|\,|P-Q|}\,dP\,,\quad  \Phi(P,Q,Q_0)=|P-Q_0|+|P-Q|\,.\label{sch:far-int}
\end{align}
Here~$a+r\le\Phi\le a+r+2\operatorname{diam}\Theta$. As~$Q$ approaches the boundary the factor~$|P-Q|^{-1}$ becomes singular. The second representation avoids this factor. Stone's formula, with the change of spectral variable from~$\tau^2$ to~$\tau$, gives
\begin{equation}\label{VB}
 [\chi_1(h\sqrt{-\Delta_D})e^{it\Delta_D}](Q,Q_0)
 =\frac2\pi\int_0^\infty e^{-it\tau^2}\chi_1(h\tau)\tau
 \operatorname{Im}G_D(Q,Q_0;\tau)\,d\tau\,.
\end{equation}
The imaginary part is taken before multiplication by~$e^{-it\tau^2}$. Integrating~$H$ against~$e^{(i\tau-\epsilon)T}$ for~$T>0$ gives the resolvent at~$(\tau+i\epsilon)^2$. Thus~\eqref{defHWE} gives~\mbox{$G_0-G_D=i\overline I/(4\pi)$}, in agreement with~\eqref{formvSchroddiez}. For~$Q\ne Q_0$ we have~$G_0=e^{i\tau|Q-Q_0|}/(4\pi|Q-Q_0|)$.
Both~$G_0-G_D$ and~$\operatorname{Im}G_D$ extend smoothly across the interior diagonal, since the point sources cancel in their equations.
Since the forward cosine is the derivative of the forward sine propagator, its Fourier transform at positive~$\tau$ is~$i\tau\overline{G_D}$. Thus
\begin{equation}\label{eq:trace-normalization}
 a_{Q_0}(\tau,P)=i\,
  \frac{|P-Q_0|}{\tau}\overline{ e^{-i\tau|P-Q_0|}\partial_\nu G_D(P,Q_0;\tau)}\,.
\end{equation}
In what follows a symbol of order zero has bounded derivatives under any fixed number of applications of~$D_\tau=\tau\partial_\tau$ and derivatives in its smooth variables. The optical exponentials are always displayed separately.

\subsection{Local waves at the boundary}\label{lem:contour-coordinates}
We write~$\omega(X,Y)=(X-Y)/|X-Y|$. The normal~$\nu$ points into~$\Omega$, and~$\vec n=-\nu$ points into the obstacle. At~$M$ on the apparent contour
\begin{equation*}
 \mathcal C_{Q_0}=\{P\in\partial\Omega:\omega(P,Q_0)\cdot\nu_P=0\}
\end{equation*}
we set~$\vec t_M=\omega(M,Q_0)$ and~$\vec b_M=\vec t_M\times\vec n_M$. We denote by~$\gamma_M(s)$ the unit-speed boundary geodesic starting at~$M$ with velocity~$\vec t_M$. By~\cite[Lemma~2.5]{doi26wave}, for~$a\ge c_0$ the coordinates~$P=\gamma_M(s)$ cover a fixed neighbourhood of the contour in a bounded number of charts, with uniformly transverse coordinate curves. We write~$\partial_M$ for arclength differentiation along the contour at fixed~$s$. If~$\rho_M=\gamma_M''(0)\cdot\vec n_M>0$, then
\begin{equation*}
 \omega(P,Q_0)\cdot\nu_P=\rho_Ms+O(s^2)\,.
\end{equation*}
Indeed~$\partial_s\omega(P,Q_0)=0$ at zero, and~$\gamma'_M\cdot\nu_{\gamma_M}=0$. Thus the side~$s<0$ faces~$Q_0$, while~$s>0$ lies in the shadow. For large~$|Q_0|$ we use~$Q_0/|Q_0|$ and~$1/|Q_0|$ as parameters. The formulas extend smoothly to~$1/|Q_0|=0$.

\paragraph{\textit{The incoming coefficient.}}
Near a tangent ray we represent the incident and diffracted waves by Airy functions with the same phase and argument. Since the principal symbol of the wave operator is of real principal type at unit time frequency and the second derivative of the height along the tangent ray is positive, the diffractive hypotheses hold. We use the boundary normalization of Melrose and Taylor~\cite[Proposition~7.1.9 and (8.1.8)]{meta87} and the free continuation across the boundary of Smith and Sogge~\cite[Lemmas~A.1 and~A.2]{ss}. At a point~$X=y+x\nu_y$ near the boundary, with~$y\in\partial\Omega$ and~$x=x(X)=\dist(X,\partial\Omega)$, the phase and the Airy argument are~$\tau\theta(X,\xi)$ and~$\tau^{2/3}\zeta(X,\xi)$, respectively. Here
\begin{equation}\label{near:eik}
 \xi=(\zeta_0,\eta),\qquad \zeta=\zeta_0-xm,\quad m>0,\qquad
 A_\pm(w)=\Ai(e^{\mp 2\pi i/3}w)\,.
\end{equation}
The smooth functions satisfy~$\partial_x\zeta<0$, $\partial_x\theta|_{x=0}=0$ and
\begin{equation*}
 |\nabla\theta|^2-\zeta|\nabla\zeta|^2=1,\qquad
 \nabla\theta\cdot\nabla\zeta=0
\end{equation*}
for~$\zeta\le0$, and to infinite order at~$\zeta=0$ from the side~$\zeta>0$. At~$\zeta_0=0$ the parameter~$\eta$ is a regular coordinate on the unit tangent directions~$\nabla\theta(M,0,\eta)$, centred at~$\vec t_M$. In particular the matrix~$\partial_y\partial_\xi\theta$ is invertible there. Indeed the derivative of~$|\nabla_y\theta|^2$ in~$\zeta_0$ is~$(\partial_x\zeta)^2$ at tangency.

For an Airy solution~$A$ we define
\begin{equation*}
 T_A f(X)=\tau^{7/6}\int e^{i\tau\theta(X,\xi)}
 \big(a_0 A(\tau^{2/3}\zeta)+\tau^{-1/3}a_1 A'(\tau^{2/3}\zeta)\big)f(\xi)\,d\xi\,.
\end{equation*}
The two transport symbols are of order zero, $a_0$ is elliptic and~$a_1|_{x=0}=0$. We include constant density factors in these symbols. The free wave uses~$\Ai$. For real~$w$,
\begin{equation*}
 2e^{-i\pi/3}A_-(w)=\Ai(w)-i\Bi(w)\,.
\end{equation*}
Neither~$A_-$ nor~$A_-'$ has real zeros, by the Wronskian. We record the Airy bounds used below. On~$w\ge1$ the functions~$A_-^{(j)}(-w)$, $j=0,1$, after division by~$e^{2iw^{3/2}/3}$, are elliptic symbols of orders~$j/2-1/4$. At~$+w$ the corresponding factors for~$A_-$ and~$\Ai$ are~$e^{2w^{3/2}/3}$ and~$e^{-2w^{3/2}/3}$, respectively. These asymptotics follow from~\cite[\S\S9.2, 9.7]{dlmf}. The expansions of the functions and their first derivatives to arbitrary order, together with~$A''(w)=wA(w)$, show that each derivative of a reduced symbol lowers its order by one. With the time factor~$e^{-iT\tau}$ the outgoing branch is~$A_-$, since its phase increases with~$x$ on the oscillatory side at the boundary.

We apply~\cite[Lemma~A.4]{doi26wave} to the free spherical wave for~$a\ge c_0$. Near the boundary it splits into a uniformly bounded number of pieces localized on incident rays, solving the equation to any prescribed order. Once we factor out~$e^{i\tau|X-Q_0|}$, each coefficient of~$\tau^{-j}$ in the transport expansion and its fixed spatial derivatives are~$O((1+a)^{-1})$. Near a tangent ray we write~$L=|M-Q_0|\sim1+a$, choose a fixed small~$0<d<c_0/4$ and set
\begin{equation*}
 Z_*=M-d\vec t_M,\quad Z=Z_*+\beta\vec n_M+\gamma\vec b_M,\quad
 \varphi(X,\xi)=\theta(X,\xi)-\tfrac23(-\zeta(X,\xi))^{3/2}.
\end{equation*}
Here~$\varphi$ is defined wherever~$\zeta(X,\xi)<0$ in the chart. The point~$Z$ varies in the plane through~$Z_*$ perpendicular to~$\vec t_M$.
The plane, the disk and its coordinates are fixed at the centre of each chart when we differentiate in the contour coordinate of~$P=\gamma_M(s)$. We use the trace on this plane to express the incident wave in the two parameters~$\zeta_0,\eta$.
By~\cite[Lemma~3.4]{doi26wave}, on the disk~$|Z-Z_*|<x(Z_*)/2$ the distance to the boundary is comparable to~$d^2$. For~$|\zeta_0|$ sufficiently small compared with~$d^2$, the two momenta are separated there and the incoming amplitude near the central ray has modulus comparable to~$\tau$. On this branch, by~\cite[Lemma~3.6]{doi26wave}, the incident coefficient in~$T_{\Ai}\widehat F$ is
\begin{equation}\label{eq:incident-section}
 \widehat F(\xi)=\frac{\tau}{L}\iint e^{i\tau(|Z-Q_0|-\varphi(Z,\xi))}
 c(Z,\xi,\tau)\,d\beta\,d\gamma
\end{equation}
modulo~$O_N(L^{-1}\tau^{-N})$ for each~$N$, with~$c$ a uniform symbol of order zero. 

We explain how the trace on this disk determines~$\widehat F$ near the incoming ray and gives the factor~$\tau$ in~\eqref{eq:incident-section}. The incident trace has phase~$\varphi$ and factor~$\tau$. With~$\nabla_Z$ denoting the ambient gradient before restriction to the plane, we introduce a real parameter~$\varrho$ and consider
\begin{equation*}
 (\tau,\zeta_0,\eta,\varrho)\longmapsto
 \bigl(\tau(\nabla_Z\theta+\varrho\nabla_Z\zeta),\,\zeta+\varrho^2\bigr)\,.
\end{equation*}
At~$Z=M$, $\tau=1$ and~$\zeta_0=\varrho=0$, the differential of the last component is~$d\zeta_0$. The three columns of the first component in~$\tau,\eta,\varrho$ are the unit tangent direction, its nonzero orthogonal angular derivative and the nonzero normal vector~$\nabla_Z\zeta$. Thus the differential remains invertible on a small chart. On the incident disk the incoming root of~$\zeta+\varrho^2=0$ is~$\varrho=\sqrt{-\zeta}>0$. The map~$(\tau,\xi)\mapsto\tau\nabla_Z\varphi$ then has invertible differential. At fixed~$\tau=1$ this momentum has unit length and is transverse to the disk, so projection onto the disk gives local coordinates on the unit sphere. This proves invertibility of~$\partial_{(\beta,\gamma)}\partial_\xi\varphi$.

On a smaller disk the average of~$\partial_{(\beta,\gamma)}\varphi$ along a chord is therefore a local change of variables in~$\xi$. In composition with the adjoint, this change and Fourier inversion give an elliptic symbol of order zero, with diagonal factor~$(2\pi)^2|a_{\rm in}|^2/|\det\partial_{(\beta,\gamma)}\partial_\xi\varphi|$ for incident amplitude~$\tau a_{\rm in}$. In the reverse composition we use the average of~$\partial_\xi\varphi$. Inverting the two symbols order by order gives the inverse with phase~$-\varphi$ and factor~$\tau$. The transport symbol of the localized incident wave is thus absorbed into~$c$. By uniqueness for the transport equations along each ray, the two representations agree through tangency in the extended neighbourhood.

For Dirichlet data,~\cite[Lemma~3.3]{doi26wave} gives the outgoing wave~$-T_{A_-}((\Ai/A_-)(\tau^{2/3}\zeta_0)\widehat F)$ to every order on the smaller chart. Substituting~\eqref{eq:incident-section} gives~$L^{-1}$ times
\begin{multline}\label{eq:correction}
 \tau^{13/6}\int e^{i\tau\Phi}
 \frac{\Ai(\tau^{2/3}\zeta_0)}{A_-(\tau^{2/3}\zeta_0)}
 \left(b_0 A_-(\tau^{2/3}\zeta)+\tau^{-1/3}b_1 A_-'(\tau^{2/3}\zeta)\right)
 \,d\beta\,d\gamma\,d\eta\,d\zeta_0,\\
 \Phi=\theta(Q,\xi)-\varphi(Z,\xi)+|Z-Q_0|\,,
\end{multline}
where~$b_j=-a_j c$ with the chart cutoffs included. Here~$\Phi$ depends on~$Q,Z,\xi$ and~$Q_0$. In the boundary integral~\eqref{sch:far-int}, $\Phi$ denotes the sum of the two distances from~$P$.

\begin{lemma}[Comparison with the outgoing field]\label{lem:paired-field}
For~$a\ge c_0$ and~$Q$ in a sufficiently small fixed neighbourhood of~$\partial\Omega$, the difference~$G_D-G_0$ is the sum of the diffracted waves near tangency, each given by~$L^{-1}$ times~\eqref{eq:correction}, and the transverse waves described below, up to~$O_N((1+a)^{-1}\tau^{-N})$ for every~$N$. After we factor out~$e^{i\tau|Q_0|}$ the remainder satisfies the same bounds after any fixed number of derivatives in~$Q$ and~$\tau$, uniformly in~$Q_0$.

The same estimates for the remainder hold for~$G_N-G_0$ with the corresponding Neumann waves if these satisfy the following conditions. They cancel the prescribed data to arbitrary order and solve the equation to arbitrary order near~$\partial\Omega$, also after fixed tangential derivatives of the boundary data and spatial derivatives of the wave operator applied to the approximate solution. After multiplication by~$(1+a)e^{-i\tau |Q_0|}$ their derivatives of each fixed order grow at most polynomially, with powers independent of the order of truncation. Where we differentiate the cutoff in the normal variable the glancing terms have outgoing phase~$\theta+2(-\zeta)^{3/2}/3$ where~$-\zeta\gtrsim x$, with polynomially bounded coefficients whose derivatives in~$x$ introduce no further powers of~$\tau$, modulo rapidly decreasing terms. The estimates for the waves, for the equation and for the boundary data all include the weight~$1+a$.
\end{lemma}
\begin{proof}
Where~$\omega(P,Q_0)\cdot\nu_P$ is positive and bounded away from zero, the free wave travels into~$\Omega$. We subtract its continuation there. Where~$\omega(P,Q_0)\cdot\nu_P$ is negative and bounded away from zero, the reflected direction is
\begin{equation*}
 w=\omega(P,Q_0)-2(\omega(P,Q_0)\cdot\nu_P)\nu_P\,.
\end{equation*}
By~\cite[Lemma~3.9]{doi26wave}, for incidence bounded away from tangency the length of the reflected ray up to height~$\epsilon$ is~$O(\epsilon)$ and the transport amplitudes are~$O(1/a)$. For either boundary condition the coordinates~$P+l w$ have absolute Jacobian~$|w\cdot\nu_P|$ at~$l=0$. They remain regular on these short segments. The phase~$\phi=|P-Q_0|+l$ has gradient~$w$ by differentiation in~$P,l$. For the coefficients of~$\tau^{-k}$ we solve
\begin{equation*}
 (2\nabla\phi\cdot\nabla+\Delta\phi)b_k=i\Delta b_{k-1},\qquad b_{-1}=0\,.
\end{equation*}
In the Dirichlet case~$b_k$ cancels the incident coefficient at the boundary. In the Neumann case the coefficient of~$\tau^{1-k}$ in the normal datum determines~$b_k$ by division by~$i w\cdot\nu_P$, using the previous normal derivatives. Integration along the short rays bounds all fixed derivatives by~$C_k/(1+a)$. We can use cutoffs equal to one on these ray supports.

For the waves near tangency we first fix the chart, then restrict the height and the support of the incident wave. We show that~\eqref{eq:correction} decreases faster than any power of~$\tau^{-1}$ where we differentiate the cutoffs in the tangential variables. We denote by~$\xi_*=(0,\eta_*)$ the parameter of the central ray. Along this ray~$\varphi_\xi$ is constant, and its limit at tangency gives
$\theta_\xi(M,\xi_*)=\varphi_\xi(Z_*,\xi_*)$.
Where the tangential cutoff varies, invertibility of~$\theta_{y\xi}$ gives a positive lower bound for~$|\theta_\xi(y,\xi_*)-\theta_\xi(M,\xi_*)|$.
By continuity, restricting~$Z$ to a smaller disk, $\xi$ to a smaller neighbourhood and~$x$ to smaller heights gives a positive lower bound for~$|\theta_\xi(Q,\xi)-\varphi_\xi(Z,\xi)|$ there. The additional phase derivatives from the Airy factors are~$O(\sqrt{x+|\zeta_0|})$ and can be made smaller than half this bound.

Smooth cutoffs separate bounded Airy arguments from large positive and large negative ones. For large negative arguments we separate the oscillatory exponentials from the symbols, using the two terms for~$\Ai$ and one for~$A_-$. For large positive arguments we estimate the exponentials together. Their product is bounded since~$\zeta\le\zeta_0$ and the quotient~$\Ai/A_-$ at the boundary supplies twice the decay needed at~$\zeta_0>0$. The remaining exponential decay absorbs any fixed power of the positive Airy arguments. Apart from a fixed power of~$\tau$, the Airy bounds then give at most a factor~$C\tau^{2/3}$ per derivative. The same bound holds for each derivative of the phase gradient divided by its squared norm on these supports. Integration by parts in~$\xi$ thus gains~$\tau^{-1/3}$ per step. For~$\zeta>0$ the terms left in the eikonal and transport equations vanish to infinite order at zero. Multiplying them by~$e^{-c\tau\zeta^{3/2}}$ gives~$O_N(\tau^{-N})$ for every~$N$. This proves the claimed localization, also after fixed spatial derivatives.

We now compare the sum~$V$ of the added waves with~$G_B-G_0$.
The construction of~$V$ is local, whereas~$G_B-G_0$ is outgoing in the whole exterior.
We fix~$0<\epsilon<c_0/4$ sufficiently small and choose~$\kappa(x)$ equal to one for~$x\le\epsilon$ and zero for~$x\ge2\epsilon$,
within the region where~$V$ is defined. Cutting off~$V$ introduces the source
$[-\Delta,\kappa]V$ in the strip~$\epsilon<x<2\epsilon$. To cancel it we set
\begin{equation*}
 W=\kappa V-R_0(\tau)[-\Delta,\kappa]V\,,
 \qquad (-\Delta-\tau^2)W=\kappa(-\Delta-\tau^2)V\quad\text{in }\Omega\,.
\end{equation*}
Here~$R_0(\tau)$ is the outgoing free resolvent, applied to the source extended by zero.
Thus~$W$ is outgoing.

We claim that~$W-V=O_N((1+a)^{-1}\tau^{-N})$ for~$x(Q)<\epsilon/2$,
also after fixed derivatives in~$Q$. Indeed, the free kernel adds~$|Y-Q|$ to
the phase of each outgoing wave. For~$Y=y+x\nu_y$ in the strip,
the supporting plane at~$y$ gives~$(Q-y)\cdot\nu_y\le x(Q)$. Hence
\begin{equation*}
 \partial_x|Y-Q|=\frac{(Y-Q)\cdot\nu_y}{|Y-Q|}
 \ge\frac{x-x(Q)}{|Y-Q|}\ge c_\epsilon>0\,.
\end{equation*}
The transverse phases have nonnegative~$x$ derivative for~$\epsilon$ small.
In~\eqref{eq:correction}, the contribution of~$\zeta_0>c\epsilon$ is exponentially
small for any fixed~$c>0$. Otherwise, choosing~$c<\inf m/2$ gives~$-\zeta\gtrsim x$.
Since~$\zeta=\zeta_0-xm$, orthogonality gives
$m\,\partial_x\theta=-x\,\nabla\theta\cdot\nabla m$ at fixed~$\xi$.
Thus~$\partial_x\theta=O(x)$ uniformly and
\begin{equation*}
 \partial_x\bigl(\theta+\tfrac23(-\zeta)^{3/2}\bigr)
 =\partial_x\theta-\sqrt{-\zeta}\,\partial_x\zeta
 \ge c_1\sqrt{x}-Cx>0\,.
\end{equation*}
The full phase therefore has~$x$ derivative bounded away from zero.
Repeated integration by parts in~$x$ proves the claim, since on this strip
derivatives of the coefficients in~$x$ introduce no further powers of~$\tau$.

We now impose the boundary condition and solve the equation exactly.
We denote by~$g_D$ the trace of~$G_0+W$ for Dirichlet data and by~$g_N$ its normal derivative for Neumann data. With~$\rho(x)$ smooth, supported in~$x<\epsilon/2$
and equal to one near zero, we set
\begin{equation*}
 U_D=W-\rho(x)g_D(y)\,,\qquad U_N=W-x\rho(x)g_N(y)\,.
\end{equation*}
Then~$G_0+U_B$ satisfies the required boundary condition exactly.
The function~$f_B=(-\Delta-\tau^2)U_B$ is compactly supported and, like~$g_B$,
is~$O_N((1+a)^{-1}\tau^{-N})$ with all fixed spatial derivatives.
By uniqueness of the outgoing solution,
\begin{equation*}
 G_B-G_0=U_B-R_B(\tau)f_B\,.
\end{equation*}
By~\eqref{eq:log-res} and Cauchy's formula on fixed small circles about large real~$\tau$,
the localized resolvent and its fixed frequency derivatives have~$L^2$ operator norm~$O(\tau^{-1})$.
Local elliptic estimates for the homogeneous boundary condition introduce at most a fixed
power of~$\tau$ for each fixed number of spatial derivatives. Since~$N$ is arbitrary,
the last term has the same rapid decay near the boundary. This proves the comparison
for spatial derivatives.

To estimate frequency derivatives we multiply by~$(1+a)e^{-i\tau|Q_0|}$. Every fixed derivative of the explicit approximations is polynomially bounded, since all the remaining phases are bounded and the combined Airy factors have at most polynomial growth. The exact difference satisfies the same polynomial bounds by extending the boundary data of~$-G_0$ with a cutoff in~$x<c_0/2$ and using the preceding resolvent estimate. If a function is rapidly decreasing and its second derivative is polynomially bounded, Taylor's formula with step~$\tau^{-K}$ proves rapid decrease of its first derivative by choosing~$K$ arbitrarily large. We iterate this argument, also for the spatial derivatives.

Here and below we can sum the transport expansions to symbols by cutting off each successive term below a sufficiently large frequency so its first~$k$ seminorms, after factoring out half its order of decay, are at most~$2^{-k}$ at step~$k$. For any fixed bound it also suffices to retain finitely many terms, since the polynomial losses for fixed derivatives are independent of the truncation order.
\end{proof}

\subsection{Differentiation in the wave frequency}

For~$\Phi$ in~\eqref{eq:correction},~\cite[Lemma~3.7]{doi26wave} gives a nondegenerate critical point in~$Y=(\beta,\gamma,\eta)$ at~$Q=M$, $\zeta_0=0$, $Z=Z_*$ and the central angle. The Hessian stays uniformly invertible for~$a\ge c_0$ in a fixed neighbourhood, also for~$\widetilde\Phi=\Phi+2(-\zeta)^{3/2}/3$ when~$\zeta<0$, $r\lesssim-\zeta$. At~$Q=P$ on the boundary we denote the critical value of~$\Phi$ by~$G(P,\zeta_0)$.

The normalization in~\eqref{eq:trace-normalization} subtracts~$|P-Q_0|$ from the phase. For~$s<0$, once we include the phase of~$1/A_-$, the critical value is zero. Thus the exponential at the critical point is independent of~$\tau$.

\begin{lemma}[The critical value on the boundary]\label{lem:reduced-phase}
For~$a\ge c_0$ and~$P=\gamma_M(s)$ near the contour, we set~$E(P,\zeta_0)=G(P,\zeta_0)-|P-Q_0|$. Uniformly in these charts,
\begin{equation*}
 E(P,0)=O(s^3),\qquad \partial_{\zeta_0}E(P,0)=c(M)s+O(s^2),\qquad
 0<c_1\le c(M)\le c_2\,.
\end{equation*}
For~$s<0$ the function~$\zeta_0\mapsto E(P,\zeta_0)-2(-\zeta_0)^{3/2}/3$ has exactly one critical point in a fixed interval~$(-\epsilon,0)$. At this point~$-\zeta_0\sim s^2$ and the critical value is zero. For~$s\ge0$ there is no critical point in that interval.
\end{lemma}
\begin{proof}
The two Taylor estimates follow from~\cite[Lemma~A.2]{doi26wave}.
The remainders are smooth with uniform derivatives by the Hessian bound and the corresponding bounds on~$\Phi-L$. The stationary equation is
\begin{equation*}
 \partial_{\zeta_0}E(P,\zeta_0)+\sqrt{-\zeta_0}=0\,.
\end{equation*}
Its left hand side is strictly decreasing for~$-\epsilon<\zeta_0<0$, since~$\partial_{\zeta_0}^2E$ is bounded. It is positive at~$-\epsilon$ for~$|s|$ small enough and has limit~$c(M)s+O(s^2)$ at zero. Thus a root exists exactly when~$s<0$, and there~$\sqrt{-\zeta_0}=-c(M)s+O(s^2+|\zeta_0|)\sim |s|$.

For~$s<0$ we choose~$\xi=(\zeta_0,\eta)$ so that the tangential component of~$\nabla\theta(P,\xi)$ equals that of~$\omega(P,Q_0)$. This determines~$\xi$ near tangency by the invertibility of~$\partial_y\partial_\xi\theta$. At fixed~$\eta$ the squared length of the tangential gradient is one at~$\zeta_0=0$ and has strictly positive~$\zeta_0$ derivative there. The squared length of the prescribed component is~$1-(\omega(P,Q_0)\cdot\nu_P)^2<1$, hence~$\zeta_0<0$. The unit vector
\begin{equation*}
 \nabla\varphi(P,\xi)=\nabla\theta(P,\xi)+\sqrt{-\zeta_0}\,\nabla\zeta(P,\xi)
\end{equation*}
has the prescribed tangential component since~$\zeta(P,\xi)=\zeta_0$ on the boundary. Its normal component~$\sqrt{-\zeta_0}\,\partial_\nu\zeta$ is negative, as is~$\omega(P,Q_0)\cdot\nu_P$. Thus~$\nabla\varphi(P,\xi)=\omega(P,Q_0)$. Since~$\nabla\varphi\cdot\nabla\zeta=\sqrt{-\zeta}\,|\nabla\zeta|^2$, $\zeta$ decreases along the backward ray.
The eikonal equation gives a constant direction~$\nabla\varphi$. The central ray crosses the disk transversally between~$Q_0$ and~$M$ since~$d<c_0/4$. Thus, on a smaller chart, the segment from~$P$ to~$Q_0$ meets the disk at a point~$Z$. On the segment from~$Z$ to~$P$, $\partial_\xi\varphi$ is constant by differentiation of the same equation, and~$\varphi(P,\xi)-\varphi(Z,\xi)=|P-Z|$. Thus the derivatives in~$Z,\eta,\zeta_0$ of~$\varphi(P,\xi)-\varphi(Z,\xi)+|Z-Q_0|$ vanish. The value is~$|P-Q_0|$ since~$Z$ lies between~$P$ and~$Q_0$. This gives the claimed cancellation.
\end{proof}

\begin{lemma}[Frequency derivatives of the normalized trace]\label{sch:trace}
For~$a\ge c_0$, $b<h\tau<b^{-1}$ and fixed integers~$p\ge0$ and~$j,k,N\ge0$, we have
\begin{equation*}
 \left|(\tau\partial_\tau)^p\partial_M^j\partial_s^k a_{Q_0}(\tau,\gamma_M(s))\right|
 \le C_{p,j,k,N}
 \begin{cases}
 (h^{1/3}+|s|)^{1-k},&s\le0\,,\\
 h^{(1-k)/3}(1+s/h^{1/3})^{-N},&s\ge0\,.
 \end{cases}
\end{equation*}
Away from the contour the frequency derivatives are bounded on the side facing~$Q_0$ and rapidly decreasing in the shadow, also after fixed spatial derivatives.
\end{lemma}
\begin{proof}
For~$p=0$ the statement, including the classical symbol assertion on closed subsets of the side facing~$Q_0$ away from the contour, is~\cite[Proposition~2.6]{doi26wave} in the normalization~\eqref{eq:trace-normalization}. On these subsets, the mixed bounds follow from the transverse construction in Lemma~\ref{lem:paired-field}. At the boundary the incident and reflected phases coincide, so~\eqref{eq:trace-normalization} removes their common exponential. On closed subsets of the shadow away from the contour we use the interpolation argument of Lemma~\ref{lem:paired-field} on the rapidly decreasing spatial derivatives. Near the contour,~\cite[Lemma~A.1]{doi26wave} represents each local contribution to~$i\,\overline{a_{Q_0}(\tau,P)}$ by an integral of the form
\begin{equation}\label{eq:reduced}
 \tau^{1/3}\int e^{i\tau(G(P,\zeta_0)-|P-Q_0|)}
 \frac{a_{\rm tr}(P,\zeta_0,\tau)}{A_-(\tau^{2/3}\zeta_0)}\,d\zeta_0\,,
\end{equation}
with~$a_{\rm tr}$ a classical symbol of order zero, including all derivatives in~$M,s,\zeta_0$, supported on a fixed small~$\zeta_0$ interval. The remainder is~$O_N(\tau^{-N})$ with all fixed~$M,s$ derivatives. For the exact normal derivative,~\cite[Lemma~A.5]{doi26wave} gives the same conclusion for the sum of the incident and added fields, since the remainder before normalization is~$O_N(a^{-1}\tau^{-N})$ with fixed tangential derivatives. The difference between~$i\,\overline{a_{Q_0}(\tau,P)}$ and the sum of the reduced integrals has polynomial bounds with all fixed frequency derivatives, by Lemma~\ref{lem:paired-field} and the Airy bounds. Interpolation therefore gives rapid decay for these derivatives as well.

In~\eqref{eq:reduced} we set~$S=\tau^{1/3}|s|$. For large~$S$ we first separate the region~$-\zeta_0\sim s^2$, using a smooth cutoff in~$-\zeta_0/s^2$ supported in~$(0,\infty)$ and equal to one on a sufficiently large compact interval containing the critical ratios of Lemma~\ref{lem:reduced-phase}. There we apply stationary phase before differentiation. Elsewhere, and for the whole integral when~$S$ is bounded, we use
\begin{equation*}
 D_\tau\int f\,d\zeta_0
 =\int\left(D_\tau f-\tfrac23\partial_{\zeta_0}(\zeta_0 f)\right)d\zeta_0\,.
\end{equation*}
The boundary term vanishes by compact support. The operator~$D_\tau-\tfrac23\zeta_0\partial_{\zeta_0}$ annihilates~$\tau^{2/3}\zeta_0$, so no derivative falls on $1/A_-(\tau^{2/3}\zeta_0)$. Acting on~$e^{i\tau E}$ it gives the same exponential times
\begin{equation*}
 i\tau\bigl(E-\tfrac23\zeta_0\partial_{\zeta_0}E\bigr)
 =O\bigl(\tau(|s|^3+|s\zeta_0|+\zeta_0^2)\bigr)
\end{equation*}
by Lemma~\ref{lem:reduced-phase}. The same Taylor estimates give at most polynomial factors in~$S$ and~$\tau^{2/3}|\zeta_0|$ after further~$D_\tau,\partial_M,\tau^{-1/3}\partial_s$ derivatives. This includes the cutoffs, since~$\tau^{-1/3}/|s|=S^{-1}$ where we use~$\zeta_0/s^2$. For bounded~$S$, the region~$|\zeta_0|\lesssim\tau^{-2/3}$ includes~$-\zeta_0\sim s^2$. Together with the exponentially decreasing part~$\zeta_0>\tau^{-2/3}$ it gives~$O(\tau^{-1/3})$ with these derivatives, since~$\tau^{1/3}\tau^{-2/3}=\tau^{-1/3}$.

We use a smooth partition in~$\tau^{2/3}\zeta_0$ with one cutoff equal to one on~$[-1,\infty)$ and zero on~$(-\infty,-2]$. On the support of the other cutoff we use a smooth dyadic partition in~$-\zeta_0$, with bounded derivatives in~$\zeta_0/R$ on each interval~$-\zeta_0\sim R\ge\tau^{-2/3}$. There we include the Airy phase in the exponential. The derivative of the full phase is
\begin{equation*}
 \partial_{\zeta_0}\!\left(\tau E-\tfrac23\tau(-\zeta_0)^{3/2}\right)
 =\tau\left(c(M)s+\sqrt{-\zeta_0}+O(s^2+R)\right).
\end{equation*}
On the support of the remaining cutoffs, where~$R\gg s^2$ or~$R\ll s^2$, the modulus of this derivative is comparable to~$\tau\max(|s|,\sqrt R)$ on a small chart. Its derivatives of positive order in~$\zeta_0/R$ are~$O(\tau\sqrt R)$. The Airy coefficient is~$O((\tau^{2/3}R)^{1/4})$ with the same scaled derivatives. Before integration by parts the bound, apart from the polynomial factors above, is~$\tau^{-1/3}(\tau^{2/3}R)^{5/4}$. Each integration by parts gives a factor
\begin{equation*}
 \frac1{\tau R\max(|s|,\sqrt R)}
 =\frac1{\tau^{2/3}R\max(S,(\tau^{2/3}R)^{1/2})}\,.
\end{equation*}
Summing after sufficiently many integrations gives~$O_N(\tau^{-1/3}(1+S)^{-N})$ for every~$N$.

For~$S\gg1$ we return to~$\tau^{2/3}\zeta_0\ge-2$. We keep~$1/A_-(\tau^{2/3}\zeta_0)$ in the amplitude and use a smooth cutoff in~$\zeta_0/s^2$, equal to one for~$\zeta_0\le cs^2/2$ and zero for~$\zeta_0\ge cs^2$, with~$c>0$ small. There~$\tau^{-2/3}|\partial_{\zeta_0}(\tau E)|\gtrsim S$, since~$\partial_{\zeta_0}E=c(M)s+O(s^2+|\zeta_0|)$. Higher derivatives of~$\tau E$ in~$\tau^{2/3}\zeta_0$ are bounded. The function~$1/A_-$ and its derivatives in the same variable decrease exponentially as~$\tau^{2/3}\zeta_0\to+\infty$. Integration by parts thus gives arbitrary decay in~$S$ with the factor~$\tau^{-1/3}$. For~$\zeta_0\ge cs^2/2$ the exponential decay alone suffices.

On~$-\zeta_0\sim s^2$ for~$S\gg1$, the normalized phase is
\begin{equation*}
 \frac{E(P,\zeta_0)-\tfrac23(-\zeta_0)^{3/2}}{|s|^3}
 =\frac{E(P,0)}{|s|^3}
 +c(M)\operatorname{sgn}(s)\frac{\zeta_0}{s^2}
 -\frac23\left(\frac{-\zeta_0}{s^2}\right)^{3/2}+O(|s|)\,.
\end{equation*}
The expansion holds with all fixed derivatives in~$\zeta_0/s^2$, also under~$\partial_M$ and~$s\partial_s$ at fixed~$\zeta_0/s^2$. The second derivative in this ratio is bounded away from zero in modulus. By Lemma~\ref{lem:reduced-phase} the only critical point occurs for~$s<0$ and its critical value is zero. For~$s>0$ the first derivative in~$\zeta_0/s^2$ is~$c(M)+\sqrt{-\zeta_0/s^2}+O(|s|)$. Thus for~$s>0$, and outside a fixed neighbourhood of the critical point for~$s<0$, integration by parts gives arbitrary powers of~$(\tau|s|^3)^{-1}$.

The factor~$\tau^{1/3}$, the interval length and the Airy coefficient together give
\begin{equation*}
 \tau^{1/3}s^2(\tau^{2/3}s^2)^{1/4}
 =|s|(\tau|s|^3)^{1/2}\,.
\end{equation*}
Stationary phase gives~$(\tau|s|^3)^{-1/2}$. The resulting bound~$O(|s|)$ holds after fixed~$D_\tau,\partial_M,s\partial_s$ derivatives by Section~\ref{sec:radial}, since the critical exponential is one and the reduced Airy symbol has the same bounds after these derivatives. For bounded~$S$ we obtained~$O(\tau^{(k-1)/3})$ after~$k$ ordinary derivatives in~$s$. For large~$S$ we use that~$s^k\partial_s^k$ is a polynomial in~$s\partial_s$. This proves both estimates.
\end{proof}

\subsection{Both points away from the boundary}\label{sch:far}

We estimate the surface integral together with the integral in~$\tau$. For the Dirichlet problem the amplitude contains the normalized trace of Lemma~\ref{sch:trace}. For the Neumann problem the double layer contributes a normal component of the direction from~$Q$ to~$P$. We give the estimate for both amplitudes.

\begin{lemma}[The two layer potentials]\label{lem:two-layers}
We assume~$c_0\le r\le a$ and set~$\delta=(1+r)^{-1}$ and~$\Lambda=\delta/h$. We denote by~$\Phi$ the length in~\eqref{sch:far-int} and by~$A(P,\tau)$ an amplitude supported in~$b<h\tau<b^{-1}$. We assume either that~$A$ satisfies the estimates of Lemma~\ref{sch:trace} for~$p=0,1$ or that
\begin{equation*}
 A(P,\tau)=d_N(P) A_N(P,\tau),\qquad d_N(P)=\omega(P,Q)\cdot\nu_P,
\end{equation*}
where, for~$p=0,1$ and fixed~$j,N\ge0$, the following bounds hold uniformly in~$\tau$,
\begin{equation*}
 |\partial_M^j D_\tau^p A_N|\lesssim (1+\max(s,0)/h^{1/3})^{-N},\quad 
 \int\sup_M|\partial_s\partial_M^j D_\tau^p A_N|\,ds\lesssim1\,.
\end{equation*}
Away from the contour the same frequency derivatives of~$A_N$, also after fixed spatial derivatives, are bounded on the side facing~$Q_0$ and~$O(h^\infty)$ in the shadow. Then for either sign
\begin{equation}\label{eq:two-layers}
 \left|h\int\!\!\int_{\partial\Omega}e^{-it\tau^2\pm i\tau\Phi}
 A(P,\tau)\,dP\,d\tau\right|
 \lesssim\frac h{\sqrt t}\min(1,\Lambda^{-1})\,.
\end{equation}
Smooth factors with uniformly bounded derivatives, including~$D_\tau$, may be included in the amplitude.
\end{lemma}
Two cases near the apparent contour require separate estimates. In both we use the hypotheses of Lemma~\ref{lem:two-layers} with~$\Lambda>1$ and localize the integral in~\eqref{eq:two-layers} by a smooth cutoff on the surface, independent of~$\tau$, with uniformly bounded derivatives. We choose the origin inside the obstacle and write
\begin{equation*}
 \Phi_0=\Phi-|Q|-|Q_0|\,,\quad \Psi=(1+r)\Phi_0\,,\qquad
 \nabla\Psi=(1+r)\bigl(\omega(P,Q_0)-\omega(Q,P)\bigr)\,.
\end{equation*}
Here~$\nabla$ denotes the gradient in~$\R^3$ before restriction to the surface. We keep the factor~$e^{\pm i\tau(|Q|+|Q_0|)}$ in the frequency integral.

In the proofs we leave the common factor~$h/\sqrt t$ implicit when estimating the spatial integrals. Every partition used below is fixed as~$\tau$ varies. We use~\eqref{eq:sch-radial} on the resulting coefficients before absolute spatial integration. In particular for an integrable derivative of an amplitude we use the last integral inequality in the proof of Lemma~\ref{lem:joint}, with the frequency cutoff included.

The first case occurs when the line through~$Q_0$ and~$Q$ is close to the tangent ray. After stationary phase in one variable the remaining phase can have a critical point of order four. The size of the amplitude near this point is essential.

\begin{lemma}[A line close to tangency]\label{lem:surface-tangency}
Under the hypotheses of Lemma~\ref{lem:two-layers} with~$\Lambda>1$, there exists~$\epsilon>0$ depending only on~$c_0$ and~$\Theta$ with the following property. If~$M\in\mathcal C_{Q_0}$ and~$|\nabla\Psi(M)|\le\epsilon$, the contribution to~\eqref{eq:two-layers} from a sufficiently small fixed neighbourhood of~$M$ is bounded for either sign by~$C(h/\sqrt t)\Lambda^{-1}$.
\end{lemma}
\begin{proof}
At~$M$ we have~$|\omega(Q,M)-\vec t_M|=|\nabla\Psi(M)|/(1+r)$. The distance from~$M$ to the line through~$Q_0$ and~$Q$ is at most~$|Q-M|\,|\omega(Q,M)-\vec t_M|$ by the area formula for a triangle with obtuse angle at~$M$. We choose the first axis along this line towards~$Q$, the origin at the projection of~$M$, and the second axis along the normalized orthogonal projection of~$\vec n_M$ onto the plane perpendicular to the first axis. The third axis is perpendicular to the first two. Thus~$Q_0,Q$ lie on the~$x_1$ axis, whereas a boundary point has coordinates~$(x_1,S(x_1,x_3),x_3)$. We denote by~$l_0,l$ the positive longitudinal distances from~$x_1$ to the projections of~$Q_0,Q$, respectively. Rationalizing the two square roots gives
\begin{align*}
 (1+r)(\Phi-|Q-Q_0|)&=W(S^2+x_3^2),\\
 W&=\frac{1+r}{\sqrt{l_0^2+S^2+x_3^2}+l_0}
 +\frac{1+r}{\sqrt{l^2+S^2+x_3^2}+l}\,.
\end{align*}
Thus~$W$ is smooth with uniform derivatives and positive upper and lower bounds, since~$l_0\sim1+a$, $l\sim1+r$. By transversality at the central tangency, we can use~$(s,x_3)$ as surface coordinates. We still write~$S$ for the graph function in these coordinates. When the line through~$Q_0$ and~$Q$ is tangent to
$\partial\Omega$ at~$M$, we have
\begin{equation*}
 S(0,0)=0\,,\qquad dS(0,0)=0\,,\qquad
 \partial_s^2 S(0,0)=\rho_M>0\,.
\end{equation*}

At fixed~$s$ the phase~$(1+r)(\Phi-|Q-Q_0|)$ has uniformly positive second derivative in~$x_3$ on a small chart. Its critical point is of the form~$x_3=c(s)S(s,0)$ with smooth bounded~$c$. Indeed the first derivative at zero is divisible by~$S(s,0)$ and the averaged second derivative to the critical point is bounded below. Substitution gives the critical value~$U(s)^2$, where~$U(s)$ is~$S(s,0)$ times a smooth positive factor bounded below. To see the lower bound we write~$S(s,x_3)=S(s,0)+x_3 B$, so the factor squared is~$W((1+cB)^2+c^2)$. Hence~$U''>c'>0$ near the central tangency. Since~$U'(0)=0$ at exact tangency, for small~$\epsilon$ the minimum~$U_{\min}$ lies in the interior of a slightly larger interval. Taylor expansion about the minimum gives~$U=U_{\min}+\sigma^2$ in a smooth coordinate~$\sigma$ whose derivative is bounded above and below by positive constants.

At~$\sigma=0$, $S(s,0)$ and~$\partial_s S(s,0)$ are~$O(|U_{\min}|)$. At the corresponding point on the critical curve in~$x_3$ we have~$x_3,S,\partial_s S=O(|U_{\min}|)$, and~$|\partial_s x_1|$ is bounded below. The line direction thus has normal component~$O(|U_{\min}|)$, and both segment directions differ from it by~$O(|U_{\min}|)$. Recalling that~$d_N=\omega(P,Q)\cdot\nu_P$, we obtain $|s|+|d_N|\lesssim |U_{\min}|$ at~$\sigma=0$.

We apply one-dimensional stationary phase in~$x_3$ at fixed~$s$. Only derivatives along the levels of~$s$ are needed at this step. Section~\ref{sec:radial} gives a remainder~$O(\Lambda^{-3/2})$ with its frequency derivative after we factor out the exponential of the critical value. The leading term contains the factor~$\Lambda^{-1/2}$. Its remaining coefficient, including~$d s/d\sigma$ and the Hessian factor, has supremum and variation~$O(L+|U_{\min}|+h^{1/3})$ on~$|\sigma|\le L$, also after~$D_\tau$. For the Dirichlet amplitude this follows from the first derivative bounds. In the second case the curve~$M=M_c(s)$ has bounded derivatives, so~$A_N$ has bounded variation along it by the two assumptions. The other factor~$d_N$ has size~$O(L+|U_{\min}|)$ and variation~$O(L)$.

Since~$h^{1/3}\le\Lambda^{-1/4}$, if~$|U_{\min}|\le\Lambda^{-1/2}$ absolute integration on~$|\sigma|\le3\Lambda^{-1/4}$ gives a second factor~$\Lambda^{-1/2}$. Otherwise we set~$\sigma=\sqrt{|U_{\min}|}\,v$ on~$|v|\le3$. The amplitude with its Jacobian has supremum and variation~$O(|U_{\min}|)$, and~$(\operatorname{sgn}(U_{\min})+v^2)^2$ has only nondegenerate critical points. We apply~\eqref{eq:joint} near these points. Elsewhere we split at the zeros of the second derivative, if any, and use the first derivative estimate on each interval of monotonicity. This gives~$O(|U_{\min}|(\Lambda U_{\min}^2)^{-1/2})$. On the remaining dyadic intervals~$|\sigma|\sim L$ the derivative of~$(U_{\min}+\sigma^2)^2$ has size comparable to~$L^3$ and is monotone. The bound~$O(\Lambda^{-1}L^{-2})$ sums to~$O(\Lambda^{-1/2})$.
\end{proof}

In the second case the phase has a strictly negative second derivative along the geodesics~$\gamma_M$. We estimate the integral along each geodesic, allowing the first derivative at~$s=0$ to tend to zero.

\begin{lemma}[Integration along the geodesics~$\gamma_M$]\label{lem:surface-geodesics}
Under the hypotheses of Lemma~\ref{lem:two-layers}, we assume that~$\Lambda>1$, that the first three~$s$ derivatives of~$\Psi$ are uniformly bounded on a contour chart and that, for fixed~$0<c_1<c_2$,
\begin{equation*}
 c_1\delta\le\partial_s \Psi(M,0)\le c_2\delta\,,\qquad
 \partial^2_s \Psi(M,s)\le-c_1\,,\qquad |d_N(M,s)|\le c_2(\delta+|s|)\,.
\end{equation*}
For either sign the contribution of this chart to~\eqref{eq:two-layers} is bounded by~$C(h/\sqrt t)\Lambda^{-1}$.
\end{lemma}
\begin{proof}
At fixed~$M$ we have~$\partial_s\Psi\gtrsim\delta+|s|$ for~$s\le0$. If~$\delta\ge h^{1/3}$, on~$|s|\le c'\delta$ with~$c'$ small both amplitudes and their frequency derivatives have supremum and variation~$O(\delta)$. Here~$\partial_s\Psi$ is monotone and bounded below by a positive multiple of~$\delta$, so the first derivative estimate gives~$O(\Lambda^{-1})$. On~$s\ge c'\delta$ the shadow bounds give~$O_N(h^{2/3}(1+\delta/h^{1/3})^{-N})$ by integration, which is~$O(h/\delta)$. If~$\delta<h^{1/3}$, absolute integration on~$s\ge-h^{1/3}$ gives~$O(h^{2/3})\le O(h/\delta)$.

On the remaining negative interval the quotient~$d_N/\partial_s\Psi$ has bounded supremum and variation. Indeed its derivative is bounded by~$C(1+\delta/(\delta+|s|)^2)$, since the numerator in the quotient rule is~$O(\delta)$ at zero and its derivative is~$O(\delta+|s|)$. Thus one integration by parts suffices for~$d_N A_N$.

For the Dirichlet amplitude we use a smooth dyadic partition~$|s|\sim L\gtrsim\max(\delta,h^{1/3})$, with smooth transitions in the preceding cutoffs. In the variable~$s/L$ the amplitude with the Jacobian has~$C^2$ norm~$O(L^2)$ and the phase derivative is comparable to~$L^2$, with the next two derivatives~$O(L^2)$. Two integrations by parts and the bound by absolute integration give~$O(\min(L^2,\Lambda^{-2}L^{-2}))$. Summation on the two sides of~$L=\Lambda^{-1/2}$ gives~$O(\Lambda^{-1})$, as required.
\end{proof}

\begin{proof}[Proof of Lemma~\ref{lem:two-layers}]
For~$\Lambda\le1$ it suffices to apply~\eqref{eq:sch-radial} and then integrate absolute values over the surface. For~$\Lambda>1$ we identify the configurations covered by the two preceding lemmas and estimate the remaining integrals.

\paragraph{\textit{The critical points of the length.}}
For bounded~$r$ we use the phase~$\Psi$. At a critical point of~$\Phi$ on the surface the vector~$\omega(P,Q_0)-\omega(Q,P)$ is parallel to~$\vec n_P$. Since both directions are unit vectors,
\begin{equation*}
 \omega(P,Q_0)-\omega(Q,P)=0
 \quad\text{or}\quad
 \omega(P,Q_0)-\omega(Q,P)=2(\omega(P,Q_0)\cdot\vec n_P)\vec n_P\,.
\end{equation*}
At a critical point where~$\omega(P,Q_0)\cdot\nu_P<0$ the surface Hessian of~$\Phi$ is positive definite. Indeed, the Hessian in~$\R^3$ is
\begin{equation*}
 \frac{I-\omega(P,Q_0)\omega(P,Q_0)^T}{|P-Q_0|}
 +\frac{I-\omega(Q,P)\omega(Q,P)^T}{|P-Q|}\,,
\end{equation*}
and the restriction to the surface adds the positive second fundamental form multiplied by~$(\omega(P,Q_0)-\omega(Q,P))\cdot\vec n_P\ge0$. At a critical point on the contour, $\omega(P,Q_0)=\omega(Q,P)$, so Lemma~\ref{lem:surface-tangency} applies in a neighbourhood of this configuration. These statements also hold in the limit as the source tends to infinity.

For~$r\to\infty$ we set~$e=\omega(Q,0)+\omega(Q_0,0)$. When~$(1+r)|e|$ is large, we use~$\Phi_0/|e|$ with spatial parameter~$|e|/h\ge\Lambda$. Taylor expansion in~$P$ gives the linear function~$-e\cdot P/|e|$ up to~$O(((1+r)|e|)^{-1})$ in each fixed smooth norm. Its surface Hessian is definite close to critical points, by strict curvature. When~$(1+r)|e|$ is bounded, we use~$\Psi=(1+r)\Phi_0$.
Passing to a subsequence as~$r\to\infty$, we may assume that
\begin{equation*}
 (1+r)e\to u\,,\qquad
 -\frac{Q_0}{|Q_0|}\to v_\infty\,,\qquad
 (1+r)\left(\frac1{|Q|}+\frac1{|Q_0|}\right)\to q\in[1,2]\,.
\end{equation*}
Since~$e\to0$, we also have~$Q/|Q|\to v_\infty$.
Moreover~$u\cdot v_\infty=0$ since
$e\cdot\omega(Q_0,0)=|e|^2/2$.
Taylor expansion of the two distances gives
\begin{equation*}
 \Psi(P)\longrightarrow
 -u\cdot P+\frac q2\bigl(|P|^2-(v_\infty\cdot P)^2\bigr)
\end{equation*}
uniformly with all derivatives on compact sets.
The limiting gradient in~$\R^3$ is perpendicular to~$v_\infty$. At a critical point where~$v_\infty\cdot\nu_P<0$ this forces it to vanish, so the surface Hessian is positive definite. At a contour critical point this gradient is parallel to~$\vec n_M$. A positive inward component again gives a definite surface Hessian. If the gradient vanishes, Lemma~\ref{lem:surface-tangency} applies.

We next consider the case where~$\nabla\Psi(M)\cdot\vec n_M$ tends to a strictly negative limit. At~$s=0$ we have~$|\omega(Q,M)-\vec t_M|\lesssim\delta$ and~$\omega(Q,M)\cdot\vec n_M\gtrsim\delta$ on a sufficiently small neighbourhood. Hence
\begin{align*}
 \partial_s\Psi(M,0)&=(1+r)(1-\omega(Q,M)\cdot\vec t_M)=\tfrac{1+r}2|\omega(Q,M)-\vec t_M|^2\sim\delta\,,\\
 \partial^2_s\Psi(M,s)&\le-c<0\,,\qquad |d_N(M,s)|\lesssim\delta+|s|\,.
\end{align*}
For the second inequality the Hessian of~$\Psi$ in~$\R^3$ along~$\vec t_M$ is~$O(\delta^2)$ at zero and the curvature term is strictly negative. The smooth convergence also bounds the first three~$s$ derivatives of~$\Psi$. Thus Lemma~\ref{lem:surface-geodesics} applies.

These alternatives give uniform estimates. We first fix a large threshold for~$(1+r)|e|$ when~$r$ is large. The remaining families with their limits have compact closure by the displayed expansions, also for the direction fields and contour coordinates. The local estimates hold in open neighbourhoods of each limiting configuration. A finite subcover therefore gives uniformly many cutoffs with bounded spatial derivatives. On closed subsets of the shadow away from the contour the amplitude is~$O(h^\infty)$.

\paragraph{\textit{The remaining surface integrals.}}
Where the surface gradient of the normalized phase is bounded away from zero, one integration by parts gives~$O(\Lambda^{-1})$, since the first surface derivatives are integrable uniformly for both amplitudes and their frequency derivatives.

Near a critical point with definite surface Hessian, we enlarge the chart slightly to include critical points approaching the edge of the support. We set~$\mu=\Lambda$ for~$\Psi$ and~$\mu=|e|/h$ for~$\Phi_0/|e|$, so~$\mu\ge\Lambda$ is independent of~$\tau$. In Morse coordinates the quadratic part of the exponent is~$\pm i(h\tau)\mu|X|^2/2$, $X\in\R^2$. The disk~$|X|\le\mu^{-1/2}$ has area~$O(\mu^{-1})$. Outside this disk we integrate by parts with the vector field~$X/|X|^2$, whose divergence is zero. The circular boundary term is~$O(\mu^{-1})$, as is the integral involving bounded first derivatives since~$|X|^{-1}$ is locally integrable.

For the term involving~$\partial_s A_N$ we use coordinates~$(M,s)$ on the surface. Along any level of~$s$, after a rotation we write~$X=(X_1,g(X_1))$ with uniformly bounded derivatives, extending the graph to zero in a slightly larger chart. Since~$\nabla_X s$ is normal to this graph,
\begin{equation*}
 \int\frac{|X\cdot\nabla_X s|}{|X|^2}\,dM
 \lesssim\int\frac{|g(0)|+X_1^2}{g(0)^2+X_1^2}\,dX_1\lesssim1
\end{equation*}
on the fixed chart. Here~$g(X_1)-X_1g'(X_1)=g(0)+O(X_1^2)$ and~$|g(0)|\lesssim |g(X_1)|+|X_1|$. Integration against~$\sup_M|\partial_sD_\tau^p A_N|$ proves the bound.
\end{proof}

In~\eqref{sch:far-int}, after removing~$\tau/((1+a)(1+r))$ the factors~$(1+a)/|P-Q_0|$ and~$(1+r)/|P-Q|$ are smooth with bounded derivatives. Including the frequency cutoff and the powers of~$h\tau$ from~\eqref{formvSchroddiez}, Lemmas~\ref{sch:trace}~and~\ref{lem:two-layers} give for both signs
\begin{equation}\label{eq:far-end}
 |v_h^\#(Q,Q_0,t)|\lesssim
 \frac{h^{-3}\min\{1,h(1+r)\}}{(1+a)(1+r)}\,\frac h{\sqrt t}
 \le\frac{1}{h(1+a)\sqrt t}\lesssim t^{-3/2}
 \qquad(t/h\sim1+a)\,.
\end{equation}

\subsection{Only the observation point close to the boundary}\label{sch:mixed}
For each fixed~$c_0>0$ we choose~$c_{\rm obs}=c_{\rm obs}(c_0)\in(0,c_0/4)$ so small that Lemma~\ref{lem:paired-field} and the phase estimates below hold whenever~$a\ge c_0$ and the distance~$r$ from the observation point to~$\partial\Omega$ is less than~$c_{\rm obs}$. This constant depends only on~$c_0$ and the obstacle. The intermediate range~$c_{\rm obs}\le r\le a$ is covered by Section~\ref{sch:far} with the smaller lower bound.

For~$r<c_{\rm obs}$, applying~\eqref{VB} to~$G_D-G_0$ gives~$-v_h^\#$. Conjugation in the imaginary part reverses the spatial phases and conjugates the coefficients, leaving~$e^{-it\tau^2}$ unchanged. Since~$|Q-Q_0|\ge3a/4$, the free term also admits a separate estimate. For it and the transverse terms of Lemma~\ref{lem:paired-field}, removing the optical exponentials leaves symbols bounded by~$C/(1+a)$ with their frequency derivatives. Hence~\eqref{eq:sch-radial} gives~$Ch^{-2}(1+a)^{-1}h/\sqrt t\lesssim t^{-3/2}$. The remainder in Lemma~\ref{lem:paired-field} satisfies the same bound once we factor out~$e^{i\tau|Q_0|}$.

Near tangency we first apply stationary phase in~$Y=(\beta,\gamma,\eta)$. Where the Airy function at the boundary is oscillatory, this leaves two integrals in~$\zeta_0$. The second derivatives of their phases have opposite signs and sizes comparable to~$(r-\zeta_0)^{-1/2}$ and~$(-\zeta_0)^{-1/2}$, respectively. We treat both by taking~$r_*=r$ or~$r_*=0$ in the following lemma.

\begin{lemma}[Summation in the Airy variable]\label{lem:mixed-airy-sum}
We fix~$r_*\ge0$ and a compact interval~$J$ on which~$r_*-\zeta_0\ge h^{2/3}$. We assume that~$F\in C^2(J;\R)$ satisfies
\begin{equation*}
 \frac{c_1}{\sqrt{r_*-\zeta_0}}\le |F''(\zeta_0)|\le
 \frac{c_2}{\sqrt{r_*-\zeta_0}}\,,\qquad 0<c_1\le c_2\,.
\end{equation*}
We take~$a_{\rm Ai}(\zeta_0,\tau)$ smooth and supported in~$b<h\tau<b^{-1}$. For~$j\ge0$ we set
\begin{equation*}
 R_j=2^jh^{2/3}\,,\qquad
 J_j=\{\zeta_0\in J:R_j\le r_*-\zeta_0\le 2R_j\}\,.
\end{equation*}
We assume that there exists a constant~$K_{\rm Ai}>0$ such that, for~$p=0,1$ and every integer~$j\ge0$ for which~$J_j$ has positive length,
\begin{equation*}
 \sup_\tau\left(\|D_\tau^p a_{\rm Ai}(\cdot,\tau)\|_{L^\infty(J_j)}
 +\|\partial_{\zeta_0}D_\tau^p a_{\rm Ai}(\cdot,\tau)\|_{L^1(J_j)}\right)
 \le K_{\rm Ai}\,2^{-j/4}\,.
\end{equation*}
Then for either sign,
\begin{equation*}
 \left|h\int\!\!\int_J e^{-it\tau^2\pm i\tau F(\zeta_0)}
 a_{\rm Ai}(\zeta_0,\tau)\,\frac{d\zeta_0}{h^{2/3}}\,d\tau\right|
 \le C_{b,c_1,c_2}\,K_{\rm Ai}\,\frac h{\sqrt t}\,.
\end{equation*}
\end{lemma}
\begin{proof}
We choose~$\zeta_*$ minimizing~$|F'|$ on~$J$. When~$(r_*-\zeta_*)/4\le R_j\le4(r_*-\zeta_*)$, we apply~\eqref{eq:joint} with~$m=c_1(2R_j)^{-1/2}$. Including the factor from the measure gives
\begin{equation*}
 h^{-2/3}\sqrt{h/m}\lesssim h^{-1/6}R_j^{1/4}=2^{j/4}\,,
\end{equation*}
which cancels~$2^{-j/4}$ in the amplitude bound. There are at most five such indices.

On the other intervals the constant sign of~$F''$ gives
\begin{equation*}
 |F'(\zeta_0)|\ge 2c_1\left|\sqrt{r_*-\zeta_0}-\sqrt{r_*-\zeta_*}\right|
 \gtrsim\sqrt{R_j}\,.
\end{equation*}
Indeed~$F'$ is monotone, so integration from~$\zeta_*$ gives this bound even when the minimum occurs at an endpoint. The first derivative estimate following~\eqref{eq:joint} gives the factor~$h^{-2/3}h/\sqrt{R_j}=2^{-j/2}$. Thus the contribution of~$J_j$ is at most~$C K_{\rm Ai}\,2^{-3j/4}h/\sqrt t$. These bounds are summable.
\end{proof}

\begin{lemma}[The contribution near tangency]\label{lem:mixed-glancing}
We assume~$a\ge c_0$, $r<c_{\rm obs}(c_0)$, $t\ge h^2$ and~$t/h\sim1+a$. For~$L=|M-Q_0|\sim1+a$, each term obtained by inserting~$L^{-1}$ times~\eqref{eq:correction} or its complex conjugate in place of~$\operatorname{Im}G_D$ in~\eqref{VB} is bounded by
\begin{equation*}
 C h^{-2}L^{-1}\frac h{\sqrt t}\lesssim t^{-3/2}\,.
\end{equation*}
\end{lemma}
\begin{proof}
We first integrate in~$Y=(\beta,\gamma,\eta)$. The Airy arguments in~\eqref{eq:correction} are~$\tau^{2/3}\zeta_0$ and~$\tau^{2/3}\zeta$, with~$\zeta=\zeta_0-rm$. To keep the partition independent of~$\tau$, we split the interval of integration at~$\zeta_0=-h^{2/3}$, without a smooth cutoff at this point.

We add the outgoing phase~$2(-\zeta)^{3/2}/3$ to~$\Phi$ when~$-\zeta_0\ge h^{2/3}$, and also when~$-\zeta_0<h^{2/3}$ and~$r\ge C(h^{2/3}+|\zeta_0|)$ for a sufficiently large fixed~$C$. In both cases~$-\zeta\gtrsim r+h^{2/3}$. The bounds for reduced Airy symbols extend by smoothness to any fixed positive lower bound on the modulus of the arguments. Since~$\partial_\eta^k\zeta=O(r)$ for~$k\ge1$, the angular derivatives of the outgoing phase are~$O((-\zeta)^{3/2})$. Those of the Airy factor at~$Q$ after removal of the exponential are~$O((h^{-2/3}|\zeta|)^{-1/4})$, including one~$D_\tau$, since~$\tau^{-1/3}(\tau^{2/3}|\zeta|)^{1/2}=\sqrt{|\zeta|}$ is bounded.

The Hessian bound stated before Lemma~\ref{lem:reduced-phase} applies to~$\widetilde\Phi$ on this set and to~$\Phi$ otherwise. On a smaller fixed observation neighbourhood the critical point exists in an enlarged chart by uniform invertibility and proximity in the first two~$Y$ derivatives to the central phase.

For~$-\zeta_0<h^{2/3}$ where the Airy factors at~$Q$ remain in the amplitude, the arguments and fixed angular derivatives are~$O(1+h^{-2/3}|\zeta_0|)$. For~$\zeta_0>h^{2/3}$ the boundary quotient has exponential factor~$e^{-4\tau\zeta_0^{3/2}/3}$, whereas possible exponential growth at the observation point is at most~$e^{2\tau\zeta_0^{3/2}/3}$. Thus on~$\zeta_0>-h^{2/3}$ the coefficient is bounded by
\begin{equation*}
 C_N(1+h^{-2/3}|\zeta_0|)^{-N}
\end{equation*}
for every~$N$, with fixed~$Y$ derivatives and one frequency derivative. Indeed the exponential decay absorbs the polynomial factors from differentiation.

On~$-\zeta_0\ge h^{2/3}$ the Airy connection formula gives
\begin{equation*}
 \frac{\Ai(\tau^{2/3}\zeta_0)}{A_-(\tau^{2/3}\zeta_0)}
 =e^{-i\pi/3}+e^{i\pi/3}q(\tau^{2/3}\zeta_0)e^{-4i\tau(-\zeta_0)^{3/2}/3}\,,
 \qquad q(w)=e^{4i(-w)^{3/2}/3}\frac{A_+(w)}{A_-(w)}\,.
\end{equation*}
Here~$q$ is a symbol of order zero for~$w\le-b^{2/3}$. We keep both resulting phases separate.

Stationary phase in~$Y$ yields the measure
\begin{equation*}
 \tau^{13/6}\tau^{-3/2}\,d\zeta_0
 =(h\tau)^{2/3}\,\frac{d\zeta_0}{h^{2/3}}\,.
\end{equation*}
For the leading term on~$\zeta_0>-h^{2/3}$, we apply~\eqref{eq:sch-radial} with the spatial critical value and integrate the preceding majorant against~$d\zeta_0/h^{2/3}$.

On the full fixed~$\zeta_0$ interval the first remainder, before multiplication by~$\tau^{13/6}$ in~\eqref{eq:correction}, is~$O(h^{5/2})$ with its frequency derivative after extraction of each critical exponential and the possible boundary exponential. Indeed all required~$Y$ derivatives of the reduced amplitudes are bounded, so the Morse formula in Section~\ref{sec:radial} applies. Away from the critical point we factor out~$e^{i\tau L}$, or~$e^{-i\tau L}$ for the conjugate term, and integrate by parts in~$Y$ to arbitrary order. The remaining phases are bounded, so this also absorbs the extra power from a frequency derivative. After~\eqref{eq:sch-radial} the remainders are bounded by
\begin{equation*}
 C\frac{h^{-2}}{L}h^{-13/6}h^{5/2}\frac h{\sqrt t}
 \lesssim h^{1/3}t^{-3/2}\,.
\end{equation*}

\paragraph{\textit{The second derivatives in~$\zeta_0$.}}
For~$-\zeta_0\ge h^{2/3}$ we denote by~$\Phi_{\rm crit}(\zeta_0)$ the critical value of~$\widetilde\Phi$ in~$Y$. The two spatial phases multiplying~$\tau$ are
\begin{equation*}
 \Phi_{\rm crit}(\zeta_0)\,,\qquad
 \Phi_{\rm crit}(\zeta_0)-\tfrac43(-\zeta_0)^{3/2}\,.
\end{equation*}
Differentiating~$\widetilde\Phi_Y=0$ in~$\zeta_0$ gives the derivative of the critical point,
$-(\widetilde\Phi_{YY})^{-1}\widetilde\Phi_{Y\zeta_0}$.
This vector is uniformly bounded since~$\partial_\eta\zeta=O(r)$ and~$-\zeta\gtrsim r$.
At the critical point we therefore obtain
\begin{equation*}
 \Phi_{\rm crit}''=\widetilde\Phi_{\zeta_0\zeta_0}-(\widetilde\Phi_{Y\zeta_0})^T(\widetilde\Phi_{YY})^{-1}\widetilde\Phi_{Y\zeta_0}
 =\frac{(\partial_{\zeta_0}\zeta)^2}{2\sqrt{-\zeta}}+O(1)\,.
\end{equation*}
Here~$\partial_{\zeta_0}\zeta=1+O(r)$ and~$-\zeta=|\zeta_0|+rm$. After choosing~$d$ we decrease~$c_{\rm obs}$ and the size of the fixed~$\zeta_0$ interval. This gives
\begin{equation*}
 \Phi_{\rm crit}''\sim(r-\zeta_0)^{-1/2}\,,\qquad
 \Phi_{\rm crit}''\le\tfrac34(-\zeta_0)^{-1/2}\,,\qquad
 (-\zeta_0)^{-1/2}-\Phi_{\rm crit}''\sim(-\zeta_0)^{-1/2}\,.
\end{equation*}
We denote by~$Y_c=Y_c(\zeta_0)$ the critical point of~$\widetilde\Phi$ in~$Y=(\beta,\gamma,\eta)$ and by~$H_c=\partial_Y^2\widetilde\Phi(Y_c,\zeta_0)$ its Hessian. We apply Lemma~\ref{lem:mixed-airy-sum} with~$F$ equal to the first phase and~$r_*=r$, then with~$F$ equal to the second phase and~$r_*=0$. Writing~$\chi_1(h\tau)\tau\,d\tau=h^{-2}(h\tau)\chi_1(h\tau)\,h\,d\tau$ in~\eqref{VB}, we factor out~$2/(\pi Lh^2)$. For~$G_D-G_0$, before we take the imaginary part,~\eqref{eq:correction} and the connection formula give the two leading amplitudes
\begin{align*}
 a_{\rm Ai}^{(1)}(\zeta_0,\tau)
 &=(h\tau)^{5/3}\chi_1(h\tau)
 \frac{(2\pi)^{3/2}e^{i\pi\operatorname{sgn}(H_c)/4}}
 {\sqrt{|\det H_c|}}\,e^{-i\pi/3}\\
 &\quad\times\left[
 e^{-2i\tau(-\zeta)^{3/2}/3}
 \left(b_0 A_-(\tau^{2/3}\zeta)
 +\tau^{-1/3}b_1 A_-'(\tau^{2/3}\zeta)\right)
 \right]_{Y=Y_c}\,,\\
 a_{\rm Ai}^{(2)}(\zeta_0,\tau)
 &=e^{2i\pi/3}q(\tau^{2/3}\zeta_0)
 a_{\rm Ai}^{(1)}(\zeta_0,\tau)\,.
\end{align*}
Here~$b_0,b_1$ are those of~\eqref{eq:correction}. For the conjugate contribution we take the complex conjugates of these amplitudes and reverse the signs of the spatial phases.
For~$p=0,1$ the first amplitude satisfies
\begin{equation*}
 |D_\tau^p a_{\rm Ai}^{(1)}|
 +(r-\zeta_0)|\partial_{\zeta_0}D_\tau^p a_{\rm Ai}^{(1)}|
 \lesssim \left(\frac{h^{2/3}}{r-\zeta_0}\right)^{1/4}\,.
\end{equation*}
Indeed one~$\zeta_0$ derivative of the angular symbols introduces a factor of at most~$C/(r-\zeta_0)$, also for the Hessian determinant by the mixed derivative bounds and invertibility. For the second term the additional multiplier~$q(\tau^{2/3}\zeta_0)$ and its frequency derivative are bounded and their~$\zeta_0$ derivatives are~$O(|\zeta_0|^{-1})$. Thus the same estimate holds with~$r-\zeta_0$ replaced by~$-\zeta_0$. Since~$|J_j|\le R_j$, the supremum and total variation on~$J_j$ are~$O(2^{-j/4})$ in both cases. We can therefore take~$K_{\rm Ai}$ independent of~$h,Q,Q_0$. The lemma gives~$Ch/\sqrt t$ for each integral. Restoring the factor from~\eqref{VB} gives
\begin{equation*}
 Ch^{-2}L^{-1}\frac{h}{\sqrt t}\lesssim t^{-3/2}\qquad(t/h\sim 1+a)\,.
\end{equation*}
\end{proof}

Together with the transverse estimates above, Lemmas~\ref{lem:paired-field} and~\ref{lem:mixed-glancing} give~$|v_h^\#|\lesssim t^{-3/2}$ when~$a\ge c_0$, $r<c_{\rm obs}(c_0)$ and~$t/h\sim1+a$.

\section{Both points close to the boundary}\label{sch:near}
Here~$a$ can tend to zero. The interval~$a\lesssim t/h\lesssim1$ may contain arbitrarily many dyadic frequencies. We show that the boundary term can be summed directly except when~$t/h$ is comparable to~$a+r+|Q-Q_0|$.

\subsection{Which frequencies have to be summed?}
We write~$x(X)=\dist(X,\partial\Omega)$ for the height of~$X$. We use the following geometric bound from~\cite[Lemma~B.1]{doi26wave}. For our smooth strictly convex obstacle with positive principal curvatures there is~$c_\Theta>0$ such that a unit-speed ray of length~$S$, direct, reflected or tangent, with both endpoint heights at most~$d$ satisfies
\begin{equation*}
 S^2\le 8(d+d^2/2)/c_\Theta\qquad(d>0)\,.
\end{equation*}
We keep~$0<b<1/4$ with~$\chi_1$ compactly supported in~$(b,b^{-1})$. We compose two half-waves with propagation times~$T_0+T$ and~$T_0$. We fix~$T_0>0$ small enough for the local representations at tangency in~\cite[pp.~146--148]{ss}. We choose~$d>0$ so that the last upper bound is strictly less than~$(T_0/2)^2$. We use finitely many slightly enlarged charts for these representations. We choose~$t_*>0$ so small that~$4t_*/b<T_0/2$ and the charts apply for~$T$ in a neighbourhood of~$[0,4t_*/b]$. Finally we take~$\rho<d/8$ small enough for the charts and such that
\begin{equation*}
 3\rho+(3\rho)^2/2<c_\Theta b^2t_*^2/32\,.
\end{equation*}
Thus every ray with both endpoint heights at most~$3\rho$ has length smaller than~$bt_*/2$. All these choices are independent of~$h$. Whenever a smaller angular or spatial chart is required below, we make the restriction before choosing~$t_*,\rho$ and then the upper bound on~$h$, taken smaller than~$t_*$.

We assume~$r\le a\le\rho$. If~$t/h\ge t_*$, the cosine kernel in~\eqref{eq:localized-kannai} is bounded by~$C_m(1+t/h)^{-m}$ on~$[bt/h,4t/(bh)]$ for either boundary condition. For large wave times this follows from~\eqref{eq:late}. On compact time intervals in~$(bt_*/2,\infty)$ no ray has both endpoints in~$x\le2\rho$, so~\eqref{eq:no-ray-local} applies. The resulting bounds on the kernel of~\eqref{eq:localized-kannai} sum by the same geometric series as in~\eqref{eq:late-sum}, since~$t/h\gtrsim 1+t$ in this range.

The subtracted free cosine need not be smooth on the same interval. We use its Schr\"odinger kernel directly. In the free Fourier integral with rescaled variable~$\xi$ the phase is~$(Q-Q_0)\cdot\xi/h-t|\xi|^2/h^2$. Outside~$t/h\sim|Q-Q_0|$ its gradient on the support of~$\chi_1(|\xi|)$ has modulus at least~$c(t/h^2+|Q-Q_0|/h)$. Two integrations by parts give~$Ch^{-3}(1+t/h^2)^{-2}$ when~$t\ge h^2$. For~$t/h\sim|Q-Q_0|$ there are only a bounded number of indices. Each free kernel is~$O(t^{-3/2})$ by convolution with the frequency cutoff, whose inverse transform has uniform~$L^1$ norm.

\subsection{The estimate at short times}
\begin{lemma}[The boundary term at short times]\label{lem:near-sch-sum}
We assume~$r\le a\le\rho$ and~$h^2\le t<ht_*$. The difference of the Dirichlet and free kernels localized by~$\chi_1$ at frequency~$1/h$ is bounded by~$Ct^{-3/2}$. If~$t/h$ lies outside a fixed interval of positive multiples of~$a+r+|Q-Q_0|$, the difference is bounded by~$Ch^{-3}(h^2/t)^2$.
\end{lemma}

We prove Lemma~\ref{lem:near-sch-sum} at the end of this section, before summing over the frequencies. We assume throughout the proof that~$r\le a\le\rho$ and~$h^2\le t<ht_*$.
If~$4t/(bh)<T_\partial$, finite propagation speed and Lemma~\ref{lem:sch-wave-time} give the second bound. We may therefore assume~$T_\partial\le4t/(bh)$. Then~$|Q-Q_0|\le4t/(bh)$ and the endpoints are in a common chart for small~$t_*$. We write~$\ell=|y-y_0|$ in local boundary coordinates orthonormal at~$y_0$. Since normal coordinates and Euclidean coordinates have comparable distances on this chart,
\begin{equation}\label{eq:sch-close-scales}
 \ell\lesssim a+r+|Q-Q_0|\lesssim t/h\,,\qquad h\le t/h<t_*\,.
\end{equation}

For the part near tangency, we distinguish two cases. We fix~$\gamma>0$ sufficiently small, depending on~$b$ and uniform upper bounds for the phases in the enlarged charts. When~$\ell\ge\gamma t/h$, the spatial oscillation gives a factor~$h/\ell$ and we use the quadratic phase in~$\tau$. When~$\ell<\gamma t/h$, a term common to the Dirichlet phases at the two points cancels. We can then integrate twice in~$\tau$. Some of the free terms will require two integrations in the normal variable instead.

\subsection{Composition of the two half-waves}
We use~$\chi_1$ in the definition of~$g_{h,t}$. We write~$U(T)=e^{-iT\sqrt{-\Delta_D}}$. By Fourier inversion we may replace~$2u$ in~\eqref{eq:localized-kannai} by the kernel of~$U(T)$. We choose~$\chi,\widetilde\chi$ to be real smooth cutoffs compactly supported in~$(b,b^{-1})$, with~$\chi=1$ near~$\operatorname{supp}\chi_1$ and~$\widetilde\chi=1$ near~$\operatorname{supp}\chi$. In this integral we may replace the kernel of~$U(T)$ at~$(Q,Q_0)$ by
\begin{equation}\label{near:composition-at-T0}
 \int_\Omega
 \bigl[\chi(h\sqrt{-\Delta_D})U(T_0+T)\bigr](Q,Z)
 \overline{\bigl[\widetilde\chi(h\sqrt{-\Delta_D})U(T_0)\bigr](Q_0,Z)}
 \,dZ\,.
\end{equation}
The equality under the integral follows from the group law and~$\chi\widetilde\chi\chi_1=\chi_1$.
We insert a smooth cutoff in~$T$ independent of~$h,t$, supported where~$|T|<T_0/2$ and the construction applies, and equal to one on a neighbourhood of~$[0,4t_*/b]$. On its complement~$g_{h,t}$ has~$L^1$ norm~$O_N(h^N)$ for every~$N$, since~$|T-2t\tau|$ is bounded below by a fixed positive multiple of~$1+|T|$. The localized kernels are~$O(h^{-3})$ by~\eqref{eq:extension}.

\emph{The intermediate point.}
For either boundary condition we may restrict the integral in~$Z$ to a compact subset of~$\{x(Z)>d\}$ up to~$O(h^\infty)$. We write~$S$ for either propagation time. By our choice of~$d$, every ray joining two points of
height at most~$d$ has length strictly less than~$T_0/2$.
The same holds with~$d$ replaced by~$d+\epsilon$ for
some~$\epsilon>0$. Applying~\eqref{eq:no-ray-local} with
\begin{equation*}
 K_0=K_1=\{X\in\overline\Omega:x(X)\le d+\epsilon\}\,,
 \qquad J=[T_0/2,3T_0/2]\,,
\end{equation*}
we obtain, for every~$k\ge0$,
\begin{equation*}
 \sup_{\substack{x(Z)\le d+\epsilon\\ S\in J}}
 |\partial_S^k u(X,Z,S)|\le C_k\,,
 \qquad X\in \{Q,Q_0\}\,.
\end{equation*}
We consider a compact set of~$(Z,Q,Q_0,T)$ where no ray joins~$Z$ to~$Q$
in time~$T_0+T$ or no ray joins~$Z$ to~$Q_0$ in time~$T_0$.
Since the ray relation is closed, finitely many neighbourhoods cover this set
on each of which~\eqref{eq:no-ray-local} applies to one fixed factor.
Thus the product in~\eqref{near:composition-at-T0} is~$O(h^\infty)$ there.

Indeed the operator at time~$S$ is~$2\chi(ih\partial_S)\cos(S\sqrt{-\Delta_B})$ or its analogue with~$\widetilde\chi$. Its convolution kernel in time is a dilation by~$h$ of a Schwartz function with all moments zero. Convolution on the region of smoothness is~$O(h^\infty)$ by Taylor's formula. On the complement we multiply the time kernel by a smooth cutoff vanishing a fixed distance around~$S$. Its derivatives of each fixed order have~$L^1$ norm~$O_N(h^N)$ for every~$N$. Thus the resulting cosine multiplier at~$\lambda$ is bounded by~$C_Nh^N(1+h\lambda)^{-4}$ by integration by parts. By~\eqref{eq:extension} and dyadic summation this gives~$O(h^\infty)$ both pointwise and in~$L^2(dZ)$. Outside a sufficiently large ball about the obstacle, finite propagation makes the local part of the cosine zero. Each full localized kernel is~$O(h^{-3/2})$ in~$L^2(dZ)$ by~\eqref{eq:extension} and unitarity, so Cauchy--Schwarz controls all the discarded products.

On the remaining compact set we insert a smooth partition~$\sum_j\psi_j(Z)^2=1$ with real~$\psi_j$. At a tangent ray of length~$T_0$ ending on the boundary, both factors can be taken in a common glancing chart. In fact, if~$X$ is either endpoint and~$\omega$ the initial ray direction, projection on the chord gives
\begin{equation*}
 S-|X-Z|\ge \min(d,S)\left(1-\omega\cdot\frac{X-Z}{|X-Z|}\right)\,,
\end{equation*}
since the first segment has length at least~$\min(d,S)$. At the central tangent ray the left hand side vanishes. The inequality confines all initial directions to the enlarged chart on sufficiently small supports. On the complement all contacts are uniformly transverse by compactness, since a sequence with incidence tending to tangency has a tangent limit. A ray with one endpoint on the boundary and the other at~$Z$ must be a straight segment up to contact, by the supporting plane and strict convexity. Thus on a transverse chart all relevant directions for each factor are near a single incident direction, after restricting the supports. These choices may be made first for both endpoints at the same boundary point and~$T=0$, then for the small neighbourhoods in~\eqref{eq:sch-close-scales} by compactness.

\emph{The incident coefficient at tangency.}
For the Dirichlet and free half-waves we use the same cutoff~$\psi_j^2$ in~$Z$.
We recall how the formula of~\cite[Lemma~4.2]{doi26wave} follows by integrating the two incident coefficients in~$Z$.
We conjugate the representation of~\cite[pp.~141--148]{ss} to obtain the sign~$-S\tau$ with~$\tau>0$.
As in~\eqref{near:eik}, we write~$\xi=(\zeta_0,\eta)$,
where~$\zeta_0$ is the Airy variable at the boundary
and~$\eta\in\R$ parametrizes the unit tangent directions
at~$\zeta_0=0$. We denote the three integration variables for the wave from~$Z$ to~$Q$ by~$\lambda$, and those for the wave from~$Z$ to~$Q_0$ by~$\lambda'$.
We interchange the last two homogeneous coordinates of Smith and Sogge and write
\begin{equation*}
 \lambda=(\tau,-\tau\zeta_0,\tau\eta)\,,\qquad
 \lambda'=(\tau',-\tau'\zeta'_0,\tau'\eta')=\lambda+\delta\,,\qquad
 d\lambda=\tau^2\,d\tau\,d\xi\,,\quad d\lambda'=d\delta\quad(\lambda\ \text{fixed})\,.
\end{equation*}
The smooth functions~$\theta(X,\xi),\zeta(X,\xi)$ are the spatial phase and Airy variable at unit frequency. In exterior normal coordinates~$X=(x,y)$ they satisfy
\begin{equation}\label{near:phase-data}
 \zeta=\zeta_0-xm(X,\xi)\,,\qquad
 |\nabla_X\theta|^2-\zeta|\nabla_X\zeta|^2=1\,,\qquad
 \nabla_X\theta\cdot\nabla_X\zeta=0\,.
\end{equation}
Here~$m$ is smooth and positive, bounded away from zero. The eikonal equations hold for~$\zeta\le0$, and, on the boundary, to infinite order as~$\zeta_0\downarrow0$. The tangent vector~$V(\eta)=d_y\theta(0,y_0,0,\eta)$ has~$|\partial_\eta V|>0$ by~\cite[Lemma~A.1]{ss}, since the frequency and angular derivatives of the homogeneous tangential covector are independent. In~\eqref{near:phase-data} the gradient is Euclidean, and in the definition of~$V$ we identify covectors and vectors in the coordinates orthonormal at~$y_0$.

The Airy factor for the Dirichlet wave is
\begin{equation}\label{eq:profile}
\begin{aligned}
 b_D(X,\lambda)={}&a_0\left[\Ai(\tau^{2/3}\zeta)
       -\frac{\Ai(\tau^{2/3}\zeta_0)}{A_-(\tau^{2/3}\zeta_0)}
                  A_-(\tau^{2/3}\zeta)\right]\\
 &+\tau^{-1/3}a_1\left[\Ai'(\tau^{2/3}\zeta)
       -\frac{\Ai(\tau^{2/3}\zeta_0)}{A_-(\tau^{2/3}\zeta_0)}
                  A_-'(\tau^{2/3}\zeta)\right]\,,
\end{aligned}
\end{equation}
where~$\zeta=\zeta(X,\xi)$ and~$a_0,a_1$ are order-zero transport symbols with~$a_1=0$ at the boundary. The free factor~$b_F$ consists of the first term in each bracket with its coefficient.
In this formula~$A_\pm(w)=\Ai(e^{\mp2\pi i/3}w)$ and the primes denote derivatives in~$w$. The transport symbols and all their fixed derivatives in~$X,\xi$ and under~$D_\tau=\tau\partial_\tau$ are bounded.

We localize the initial directions by a smooth cutoff equal to one near all directions allowed by the chord inequality above. By propagation of singularities the complementary kernel is smooth on the smaller supports~\cite[p.~148]{ss}. We include this cutoff in the operator~$K$ giving the incident coefficient before translation by~$T_0$. With the frequency measure~$d\lambda$ above, the representation of~\cite[pp.~146--148]{ss} for data~$f$ supported in the intermediate chart is, modulo a smooth kernel,
\begin{equation}\label{near:incident}
 \int e^{-iS\tau+i\tau\theta(X,\xi)}b_D(X,\lambda)\widehat{Kf}(\lambda)\,d\lambda\,,
 \qquad \widehat{Kf}(\lambda)=\int k(\lambda,Z)f(Z)\,dZ\,.
\end{equation}
For the free wave we replace~$b_D$ by~$b_F$ in~\eqref{near:incident}.
Conjugating the formula of Smith and Sogge changes their outgoing Airy function~$A_+$ to~$A_-$ and reverses the sign of the smooth phase. The same operator~$K$ occurs for both waves. For~$Z$ in the support of~$\psi_j$, we have~$k=e^{-i\varphi(Z,\lambda)}p(Z,\lambda)$, where~$\varphi$ is the homogeneous incident phase of degree one and~$p$ a symbol of order~$1/6$. The two phases at~$Z$ are distinct since~$x(Z)>d$ and we take~$|\zeta_0|<d\inf m/2$. More explicitly, on the incident branch
\begin{equation*}
 \varphi(Z,\lambda)=\tau\left(\theta(Z,\xi)-\tfrac23(-\zeta(Z,\xi))^{3/2}\right)\,,
 \qquad
 |\partial_Z^\alpha\partial_\lambda^\beta p|\le C_{\alpha\beta}\tau^{1/6-|\beta|}\,.
\end{equation*}
At~$Z$, $-\zeta\gtrsim x$ and~$\partial_x\theta=O(x)$ by orthogonality as in Lemma~\ref{lem:paired-field}. Thus~$\tau^{-1}\partial_x\varphi=\partial_x\theta+\sqrt{-\zeta}\,\partial_x\zeta<0$ for small~$T_0$. The root~$\varrho=\sqrt{-\zeta}$ is simple. Hence~$\varphi$ is smooth and~$\partial_Z\partial_\lambda\varphi$ is invertible by the map after~\eqref{eq:incident-section} and the change of variables~$(\tau,\xi)\mapsto\lambda$.
Multiplying the two kernels and integrating in~$Z$ gives
\begin{equation*}
 \tau^{1/3}q(\lambda,\lambda')=
 e^{iT_0(\tau'-\tau)}\int k(\lambda,Z)\overline{k(\lambda',Z)}\psi_j(Z)^2\,dZ\,.
\end{equation*}

The two wave frequencies need not agree. The coefficient~$q$ decreases rapidly in their difference and in the differences of the other homogeneous coordinates. Only~$\tau$ occurs in the quadratic phase.

\begin{lemma}[Composition at tangency]\label{lem:near-composition}
For~$h\tau\in\operatorname{supp}\chi$, $h\tau'\in\operatorname{supp}\widetilde\chi$ and all fixed~$\alpha,j',N$, differentiation at fixed~$\delta=\lambda'-\lambda$ gives
\begin{equation}\label{near:q}
 |\partial_\xi^\alpha D_\tau^{j'}q|\le C_{\alpha j'N}(1+|\delta|)^{-N}\,.
\end{equation}
On a glancing chart, we integrate~\eqref{near:composition-at-T0} against~$g_{h,t}$ with the fixed time cutoff and the intermediate cutoff~$\psi_j^2$. The Dirichlet product minus the free product with the same cutoffs is, up to~$O(h^\infty)$,
\begin{equation}\label{near:product}
\begin{aligned}
 &\int_0^\infty e^{-it\tau^2}\chi_1(h\tau)\tau^2
 \iint e^{i\tau\theta(Q,\xi)-i\tau'\theta(Q_0,\xi')}\tau^{1/3}q(\lambda,\lambda')\widetilde\chi(h\tau')\\
 &\qquad{}\times\left[b_D(Q,\lambda)\overline{b_D(Q_0,\lambda')}
       -b_F(Q,\lambda)\overline{b_F(Q_0,\lambda')}\right]\,d\xi\,d\delta\,d\tau\,.
\end{aligned}
\end{equation}
\end{lemma}
\begin{proof}
We shrink the cone so that~$\partial_Z\partial_\lambda\varphi$ stays close to a fixed invertible matrix. The gradient in~$Z$ of the phase difference then has modulus at least~$c|\delta|$. All fixed~$Z$ derivatives of this phase difference are~$O(|\delta|)$ by homogeneity. The same upper bounds hold after any fixed number of derivatives
in~$\xi$ and~$D_\tau$, with~$\delta$ fixed. Indeed,
\begin{equation}\label{near:shift}
 \varphi(Z,\lambda')-\varphi(Z,\lambda)
 =\int_0^1\delta\cdot
 \nabla_\lambda\varphi(Z,\lambda+s\delta)\,ds\,,
\end{equation}
and~$\nabla_\lambda\varphi$ is homogeneous of degree zero
in~$\lambda$. We shall also use this identity for other
smooth phases homogeneous of degree one. The product~$\tau^{-1/3}p(Z,\lambda)\overline{p(Z,\lambda^{\prime})}$ has bounded derivatives under~$\partial_Z,\partial_\xi,D_\tau$, and the factor involving~$T_0$ is constant under these differentiations. Integrating by parts in~$Z$ with the phase gradient divided by~$i$ times its squared norm arbitrarily often for~$|\delta|\ge1$ absorbs every polynomial in~$|\delta|$. For smaller differences we estimate the integral directly.

The two time localizations insert~$\chi(h\tau)\widetilde\chi(h\tau')$. Indeed, on the smaller time interval we convolve each representation in~$S$ as above. The contributions of smooth kernels are~$O(h^\infty)$ by the vanishing moments. For the oscillatory representation outside this interval the omitted time convolution has Fourier transform~$O_N(h^N(1+\tau)^{-N})$ by integration by parts. The factors in~\eqref{near:incident} have at most polynomial growth since each outgoing Airy function is paired with its own boundary quotient and~$\zeta\le\zeta_0$. The exact kernel outside this interval was estimated using~\eqref{eq:extension}.
The two time factors multiply to
\begin{equation*}
 e^{-i(T_0+T)\tau}e^{iT_0\tau'}=e^{-iT\tau}e^{iT_0(\tau'-\tau)}\,.
\end{equation*}
On the supports of the two frequency cutoffs the resulting integrals of absolute values grow at most polynomially in~$1/h$, independently of~$T$. Thus we can remove the fixed time cutoff from these integrals up to~$O(h^\infty)$ by the estimate of~$g_{h,t}$ outside the fixed interval. Fourier inversion gives
\begin{equation}\label{eq:time-factor}
 \chi(h\tau)\int_{\R}g_{h,t}(T)e^{-iT\tau}\,dT
 =\chi_1(h\tau)e^{-it\tau^2}\,.
\end{equation}
Subtracting the free product formed with the same incident operator gives~\eqref{near:product}.
\end{proof}

The sign in~\eqref{near:product} is opposite to the one in~$v_h^\#$. We add back this localized free product and subtract the full free kernel at the end.

By~\eqref{near:q} we may use a smooth cutoff to~$|\delta|\le h^{-1/8}$ up to~$O(h^\infty)$. Here~$\widetilde\chi(h\tau')=1$ and~$\xi'-\xi$ and each of its fixed frequency derivatives have size~$O(h|\delta|)$, since~$\tau'-\tau$ is fixed. At~$Q_0$ we replace~$\tau'\theta(Q_0,\xi')$ by~$\tau\theta(Q_0,\xi)$ and include the exponential of the difference in the amplitude, using~\eqref{near:shift}. We take out~$h^{-3}$, leaving the measure~$h\,d\tau$ and the cutoff~$(h\tau)^2\chi_1(h\tau)$.

\subsection{The Airy factors at the two points}
We divide~\eqref{near:product} into two parts according to the size of the boundary Airy variable. In the transition region we estimate the difference of the two products. In the oscillatory region we can estimate the individual terms once we have identified their phases.

\emph{The transition region.}
We use a smooth cutoff to~$\zeta_0\ge-2h^{2/3}$. At each endpoint of height~$x$ we extract the phases~$\pm2(-\zeta)^{3/2}/3$ present where~$x\gg h^{2/3}+|\zeta_0|$, so~$-\zeta\sim x$. We take smooth cutoffs in~$x/(h^{4/3}+\zeta_0^2)^{1/2}$ and leave the Airy functions unchanged elsewhere. In the phases at~$Q_0$ we use the same parameter as at~$Q$ and include the exponential of the difference in the amplitude. The estimate of~\cite[Lemma~4.3]{doi26wave} applies to the difference in~\eqref{near:product}. For~$0\le r\le a\le\rho$ on a glancing chart, with this splitting and~$\tau\sim h^{-1}$, it bounds each coefficient after integration in~$\delta$, with respect to~$h^{-2/3}\,d\zeta_0\,d\eta$ and including~$\tau^{1/3}h^{2/3}$, by
\begin{equation}\label{eq:sch-transition}
 C_N(1+h^{-2/3}|\zeta_0|)^{-N}
 \frac{h^{2/3}}{((h^{2/3}+r)(h^{2/3}+a))^{1/4}}\,,
\end{equation}
for every~$N$, also after fixed~$h^{2/3}\partial_{\zeta_0},\partial_\eta,D_\tau$ derivatives, with~$h,\zeta_0,\eta$ fixed for~$D_\tau$. Indeed the derivative in the scaled variable of that lemma is~$-h^{2/3}\partial_{\zeta_0}$ and its measure is~$h^{-2/3}\,d\zeta_0$ after reversal of the limits. The change from the wave to the Schr\"odinger integral leaves these coefficients unchanged by~\eqref{eq:time-factor}. In particular the weight has integral~$O(h^{1/3})$, and we can discard~$|\zeta_0|>h^{2/3-1/10}$ up to~$O(h^\infty)$. The subtraction is essential here. For~$\zeta_0>h^{2/3}$ every remaining product contains an outgoing Airy function multiplied by its boundary quotient. The decay of the quotient more than compensates for the growth of that Airy function, leaving exponential decay.

\emph{The oscillatory region.}
Here~$\zeta_0\le-h^{2/3}$, with a smooth overlap for~$h^{2/3}\le-\zeta_0\le2h^{2/3}$. We write~$\zeta_X=\zeta(X,\xi)=\zeta_0-xm(X,\xi)$ at an endpoint~$X$ of height~$x$, and~$\mathcal A(w)=2(-w)^{3/2}/3$ for~$w<0$. The connection formula
\begin{equation*}
 \Ai(w)=e^{i\pi/3}A_+(w)+e^{-i\pi/3}A_-(w)
\end{equation*}
and its derivative follow from~\cite[\S9.2(v)]{dlmf}. In~\eqref{eq:profile} the term with coefficient~$e^{-i\pi/3}$ cancels in each bracket. For~$k=0,1$ the respective brackets reduce to
\begin{equation*}
 e^{i\pi/3}\left[
 A_+^{(k)}(\tau^{2/3}\zeta_X)
 -\frac{A_+(\tau^{2/3}\zeta_0)}{A_-(\tau^{2/3}\zeta_0)} A_-^{(k)}(\tau^{2/3}\zeta_X)
 \right]\,.
\end{equation*}
The oscillatory factors in~$A_\pm(\tau^{2/3}w)$ are~$e^{\mp i\tau\mathcal A(w)}$. Thus the coefficients of~$\tau$ in the two Dirichlet phases are~$-\mathcal A(\zeta_0)\pm(\mathcal A(\zeta_X)-\mathcal A(\zeta_0))$. At equal parameters the common term~$-\mathcal A(\zeta_0)$ cancels when we conjugate the second factor. For the free terms the coefficients are~$\pm\mathcal A(\zeta_X)$. Hence for~$\sigma,\sigma'\in\{-1,1\}$ the spatial phases are
\begin{align}
 \Phi&=\theta(Q,\xi)-\theta(Q_0,\xi)+\sigma L(Q,\xi)-\sigma'L(Q_0,\xi)\,,\notag\\
 L(X,\xi)&=
 \begin{cases}
  \frac23\bigl((-\zeta(X,\xi))^{3/2}-(-\zeta_0)^{3/2}\bigr)&\text{for the Dirichlet product}\,,\\
  \frac23(-\zeta(X,\xi))^{3/2}&\text{for the free product}\,.
 \end{cases}\label{common:actions}
\end{align}
We fix~$\zeta_{\max}$, a small upper bound for~$|\zeta_0|$ on the chart. In the oscillatory region~$-\zeta_{\max}\le\zeta_0\le-h^{2/3}$, we set
\begin{equation*}
 W(\zeta_0)=\frac{1}{(r-\zeta_0)^{1/4}(a-\zeta_0)^{1/4}}
 \le |\zeta_0|^{-1/2}\,.
\end{equation*}

We work with either the Dirichlet or the free product in~\eqref{near:product}. In the preceding expansion of~$b_D(X,\lambda)$ or~$b_F(X,\lambda)$, we denote by~$\beta_{-1}(X,\lambda)$ and~$\beta_{+1}(X,\lambda)$ the sums of the terms involving~$A_+^{(k)}(\tau^{2/3}\zeta_X)$ and~$A_-^{(k)}(\tau^{2/3}\zeta_X)$, respectively, with their coefficients for~$k=0,1$.

For each pair~$(\sigma,\sigma')\in\{-1,1\}^2$, we denote by~$\Phi_{\sigma,\sigma'}(\zeta_0,\eta)$ the corresponding phase in~\eqref{common:actions}. We denote by~$\chi_{\rm osc}(\zeta_0,\delta;h)$ the product of the smooth cutoffs to~$\zeta_0\le-h^{2/3}$ and~$|\delta|\le h^{-1/8}$ introduced above. With~$\lambda'=\lambda+\delta$, we define
\begin{equation*}
\begin{aligned}
 c_{\sigma,\sigma'}(\zeta_0,\eta,\tau)
 &={}\pm\frac{(h\tau)^2\chi_1(h\tau)\tau^{1/3}}{W(\zeta_0)}
 \int_{\R^3}
 e^{i\tau\theta(Q,\xi)-i\tau'\theta(Q_0,\xi')
 -i\tau\Phi_{\sigma,\sigma'}(\zeta_0,\eta)}\\
 &\quad\times\beta_\sigma(Q,\lambda)
 \overline{\beta_{\sigma'}(Q_0,\lambda')}
 q(\lambda,\lambda')\widetilde\chi(h\tau')
 \chi_{\rm osc}(\zeta_0,\delta;h)\,d\delta\,,
\end{aligned}
\end{equation*}
where the plus sign corresponds to the Dirichlet product and the minus sign to the free product in~\eqref{near:product}. The corresponding contribution to~\eqref{near:product} is therefore
\begin{equation*}
 h^{-3}\int e^{-it\tau^2+i\tau\Phi_{\sigma,\sigma'}(\zeta_0,\eta)}
 W(\zeta_0)c_{\sigma,\sigma'}(\zeta_0,\eta,\tau)
 \,h\,d\tau\,d\zeta_0\,d\eta\,.
\end{equation*}

In what follows we omit the subscripts~$\sigma,\sigma'$ from~$\Phi$ and~$c$, keeping the choice of product and signs fixed.

\begin{lemma}[Variation of the amplitudes]\label{lem:near-variation}
We assume~$0\le r\le a\le\rho$ and~$\tau\sim h^{-1}$. For either product and every choice of signs, we have
\begin{equation}\label{eq:variation}
 \sup_{\zeta_0,\eta}|c(\zeta_0,\eta,\tau)|
 +\int_{-\zeta_{\max}}^{-h^{2/3}}
 \sup_\eta|\partial_{\zeta_0}c(\zeta_0,\eta,\tau)|
 \,d\zeta_0\le C\,,
\end{equation}
uniformly in~$h,\tau,Q,Q_0$. The same estimate holds for~$\partial_\eta^jD_\tau^p c(\zeta_0,\eta,\tau)$. Moreover, for all fixed nonnegative integers~$k,j,p$,
\begin{equation*}
 \sup_{\zeta_0,\eta}
 |(\zeta_0\partial_{\zeta_0})^k
 \partial_\eta^jD_\tau^p c(\zeta_0,\eta,\tau)|
 \le C_{k,j,p}\,.
\end{equation*}
\end{lemma}
\begin{proof}
At a point~$X$ of height~$x$, we have~$\zeta_X=\zeta_0-xm(X,\xi)$ and
\begin{equation*}
 \mathcal A(\zeta_X)=\frac23(-\zeta_X)^{3/2}
 =\frac23\bigl(xm(X,\xi)-\zeta_0\bigr)^{3/2}\,,\qquad
 \mathcal A(\zeta_0)=\frac23(-\zeta_0)^{3/2}\,.
\end{equation*}
Since~$\tau^{2/3}|\zeta_X|\ge\tau^{2/3}|\zeta_0|\gtrsim1$, the Airy expansions in~\cite[\S9.7(ii)]{dlmf} give, for~$k=0,1$,
\begin{equation*}
 \tau^{-k/3}A_\pm^{(k)}(\tau^{2/3}\zeta_X)
 =e^{\mp i\tau\mathcal A(\zeta_X)}
 \tau^{-1/6}|\zeta_X|^{k/2-1/4}
 \bigl(d_{\pm,k}+E_{\pm,k}(\tau^{2/3}|\zeta_X|)\bigr)\,,
\end{equation*}
where~$d_{\pm,k}\ne0$ and, for every~$j\ge0$,
\begin{equation*}
 |E_{\pm,k}^{(j)}(\tau^{2/3}|\zeta_X|)|
 \le C_j(\tau^{2/3}|\zeta_X|)^{-3/2-j}\,.
\end{equation*}
The rotated arguments lie on the rays~$e^{\pm i\pi/3}(0,\infty)$, inside the sectors of uniformity of the expansions. Cauchy's formula on circles of radius a small fixed multiple of~$\tau^{2/3}|\zeta_X|$ gives the derivative bounds for large arguments, and smoothness gives them on compact subintervals of~$(0,\infty)$. In the quotient~$A_+(\tau^{2/3}\zeta_0)/A_-(\tau^{2/3}\zeta_0)$ the common factor~$\tau^{-1/6}|\zeta_0|^{-1/4}$ cancels. The factors~$d_{\pm,k}+E_{\pm,k}$ are bounded away from zero since~$A_+$ and~$A_-$ are conjugate on the real axis and have nonzero Wronskian~\cite[(9.2.9)]{dlmf}. The same remainder estimates therefore hold for~$1/(d_{\pm,k}+E_{\pm,k})$, with leading constants~$d_{\pm,k}^{-1}$.

Since~$\lambda'=\lambda+\delta$, the parameters at~$Q_0$ are
\begin{equation*}
 \tau'=\tau+\delta_1\,,\qquad \zeta'_0=\frac{\tau\zeta_0-\delta_2}{\tau'}\,,\qquad
 \eta'=\frac{\tau\eta+\delta_3}{\tau'}\,.
\end{equation*}
On~$|\delta|\le h^{-1/8}$ we have~$h|\delta|/|\zeta_0|\lesssim h^{5/24}$. In particular~$-\zeta'_0\sim-\zeta_0$, also along the segment from~$\lambda$ to~$\lambda'$.

In~\eqref{near:product} the frequency factors give~$\tau^{1/3}\tau^{-1/6}(\tau')^{-1/6}=(\tau/\tau')^{1/6}$. To obtain~$W$, we write
\begin{equation*}
 |\zeta_X|^{-1/4}=(x-\zeta_0)^{-1/4}
 \left(\frac{x-\zeta_0}{|\zeta_X|}\right)^{1/4}
\end{equation*}
at~$Q$ and use the primed parameters at~$Q_0$. The product of the first factors is
\begin{equation*}
 (r-\zeta_0)^{-1/4}(a-\zeta'_0)^{-1/4}
 =W(\zeta_0)\left(\frac{a-\zeta_0}{a-\zeta'_0}\right)^{1/4}\,.
\end{equation*}
After extracting~$W$ and the phase in~\eqref{common:actions}, we integrate the remaining factors, including~$(h\tau)^2\chi_1(h\tau)$, in~$\delta$ to obtain~$c$.
Since~$|\zeta_X|\sim x-\zeta_0$ and~$(x-\zeta_0)/|\zeta_X|=1+x(1-m)/|\zeta_X|$, differentiation gives
\begin{equation*}
 \left|\partial_{\zeta_0}\left(\frac{x-\zeta_0}{|\zeta_X|}\right)^{1/4}\right|
 \lesssim\frac{x}{(x-\zeta_0)^2}\,,\quad
 \left|\partial_{\zeta_0}\sqrt{|\zeta_X|}\right|\lesssim|\zeta_0|^{-1/2}\,,
 \left|\partial_{\zeta_0}E_{\pm,k}(\tau^{2/3}|\zeta_X|)\right|
 \lesssim h(x-\zeta_0)^{-5/2}\,.
\end{equation*}
The same bounds hold at~$Q_0$ since~$\partial_{\zeta_0}\zeta'_0=\tau/\tau'$. For the remaining fourth root we have
\begin{equation*}
 \frac{a-\zeta_0}{a-\zeta'_0}
 =\frac{1+\delta_1/\tau}{1+(a\delta_1+\delta_2)/(\tau(a-\zeta_0))}\,,\qquad
 \left|\partial_{\zeta_0}\left(\frac{a-\zeta_0}{a-\zeta'_0}\right)^{1/4}\right|
 \lesssim\frac{h|\delta|}{(a-\zeta_0)^2}\,.
\end{equation*}

We now compute the change of phase at~$Q_0$. For Dirichlet data the phase before conjugation is
\begin{equation*}
 P_{\sigma'}(\lambda)=\tau\bigl(\theta(Q_0,\xi)+\sigma'L(Q_0,\xi)-\mathcal A(\zeta_0)\bigr)\,.
\end{equation*}
For the free wave we take the second expression for~$L$ in~\eqref{common:actions} and omit~$-\mathcal A(\zeta_0)$. Including the change in~$\theta$ made above, the resulting factor in the integral defining~$c$ is~$e^{i(P_{\sigma'}(\lambda)-P_{\sigma'}(\lambda'))}$. Since~$\partial_{\zeta_0}\mathcal A(\zeta_0)=-\sqrt{-\zeta_0}$ and~$\partial_\eta^j\zeta_X=O_j(x)$ for~$j\ge1$, differentiation gives
\begin{equation*}
 |\partial_{\zeta_0}^k\partial_\eta^j\nabla_\lambda P_{\sigma'}|
 \lesssim_{k,j}1+|\zeta_0|^{1/2-k}\,.
\end{equation*}
Applying~\eqref{near:shift} to~$P_{\sigma'}$ shows that the derivative of the exponential in~$\zeta_0$ is~$O(|\delta|\,|\zeta_0|^{-1/2})$.

These estimates persist under~$\partial_\eta^jD_\tau^p$ up to powers of~$1+|\delta|$. Indeed, angular derivatives of~$\zeta_X$ are~$O(x)$ and~$|\zeta_X|\sim x-\zeta_0$. At fixed~$\delta$, $D_\tau$ preserves the orders of~$\tau^{2/3}$ and~$(\tau')^{2/3}$. For~$p\ge1$ we have~$D_\tau^p\xi'=O_p(h|\delta|)$ all along the segment. Hence the factor~$|\zeta_0|^{-1}$ from each additional derivative in the Airy variable is multiplied by~$O(h|\delta|)$ when differentiating~$\xi'$ and by~$\zeta_0$ when applying~$\zeta_0\partial_{\zeta_0}$.

By~\eqref{near:q} the derivatives of~$q$ decay faster than any power of~$1+|\delta|$. Integration in~$\delta$ now gives the asserted supremum bounds and
\begin{equation*}
 |\partial_{\zeta_0}\partial_\eta^jD_\tau^p c|
 \lesssim_{j,p}|\zeta_0|^{-1/2}
 +\frac{r}{(r-\zeta_0)^2}+\frac{a}{(a-\zeta_0)^2}
 +h|\zeta_0|^{-5/2}\,.
\end{equation*}
The last term absorbs both~$h/(a-\zeta_0)^2$ and the derivative of the cutoff on~$-\zeta_0\sim h^{2/3}$. For~$x=r,a$ we have
\begin{equation*}
 \int_{-\zeta_{\max}}^{-h^{2/3}}\frac{x\,d\zeta_0}{(x-\zeta_0)^2}
 \le\frac{x}{x+h^{2/3}}\le1\,,\qquad
 h\int_{-\zeta_{\max}}^{-h^{2/3}}|\zeta_0|^{-5/2}\,d\zeta_0\le\frac23\,.
\end{equation*}
This proves~\eqref{eq:variation}.
\end{proof}

\subsection{Integration in the tangential and normal variables}
We first compare the smooth part of the spatial phase with its value on the boundary. This will locate the angular critical points when~$\ell\ge\gamma t/h$ and estimate the size of the phase when~$\ell<\gamma t/h$.
At the boundary~$d_y\zeta=0$ and~$\partial_x\zeta=-m$. By the boundary normalization stated after~\eqref{near:eik}, we have~$\partial_x\theta=0$ there. For~$\zeta_0\le0$ this also follows from the second equation in~\eqref{near:phase-data}. At~$y_0$ the squared length of~$d_y\theta$ is~$1+\zeta_0m^2$ for~$\zeta_0\le0$. Setting~$V(\eta)=d_y\theta(0,y_0,0,\eta)$, we obtain at~$\zeta_0=0$
\begin{equation*}
 |V|=1\,,\qquad V\cdot \partial_\eta^2 V=-|\partial_\eta V|^2\,,\qquad
 2V\cdot\partial_{\zeta_0}d_y\theta=m^2\,.
\end{equation*}
We denote the phase difference on the boundary by~$\Phi_{\partial}(\zeta_0,\eta)=\theta(0,y,\xi)-\theta(0,y_0,\xi)$. Taylor expansion in the spatial coordinates gives
\begin{align*}
 \Phi_{\partial}&=(y-y_0)\cdot d_y\theta(0,y_0,\xi)+O(\ell^2)\,,\\
 \theta(Q,\xi)-\theta(Q_0,\xi)-\Phi_{\partial}&=O(a^2)
\end{align*}
with the same bounds after any fixed number of derivatives
in~$\xi$, since~$\partial_x\partial_\xi^\alpha
\theta(0,y,\xi)=0$ for every~$\alpha$ and~$r\le a$.

\emph{The case~$\ell\ge\gamma t/h$.}
We show that~\eqref{near:product} is bounded by~$Ch^{-3}(h/\ell)(h/\sqrt t)$. Away from the two directions~$\pm(y-y_0)/\ell$ the angular integral gives the full factor~$h/\ell$. Near these directions we also use the oscillation in the normal variable.

In this case~$a\lesssim\ell$ by~\eqref{eq:sch-close-scales}. The directions with~$V$ parallel or antiparallel to~$y-y_0$ are the only zeros of~$(y-y_0)\cdot \partial_\eta V$. We work with angular cutoffs compactly supported in a slightly larger parameter interval. Thus every such direction close to the support lies in the enlarged chart. On small intervals about these directions the displayed identities give~$|\partial_\eta^2\Phi_{\partial}|,|\partial_{\zeta_0}\Phi_{\partial}|\gtrsim\ell$. Off those intervals~$|\partial_\eta\Phi_{\partial}|\gtrsim\ell$. For~$\zeta_0<0$ the angular derivatives of positive order of~$\mathcal A(\zeta_X)$ have size~$O_j(x\sqrt{x-\zeta_0})$ by smoothness of~$m$. In the transition they have size~$O_j(x^{3/2})$ where we have extracted an Airy phase. Hence the angular lower bounds persist for the full spatial phase~$\Phi$ after fixing the chart and~$\rho$ sufficiently small. All angular derivatives of positive order are~$O_j(\ell)$.

As in Section~\ref{sec:radial} we apply~\eqref{eq:sch-radial} before taking absolute values in the spatial integrals. We omit the common factor~$h/\sqrt t$ in the spatial estimates. If~$\ell/h$ is bounded, the integral of each weight is bounded, which suffices. Otherwise one integration by parts in~$\eta$ outside the two intervals gives~$Ch/\ell$ by~\eqref{eq:sch-transition} and Lemma~\ref{lem:near-variation}. It remains to estimate the integral over each of these intervals.

\emph{The Airy transition near the critical directions.}
Here~$\Phi$ is the difference of the smooth phases at the two points plus the signed Airy phases extracted in the transition region. The integral of~\eqref{eq:sch-transition} is bounded by~$C\min(h^{1/3},h^{1/2}(a+h^{2/3})^{-1/4})$. If~$\ell\lesssim\sqrt{a+h^{2/3}}$, estimate~\eqref{eq:joint} in~$\eta$ gives the spatial factor
\begin{equation*}
 h^{1/2}(a+h^{2/3})^{-1/4}(h/\ell)^{1/2}\lesssim h/\ell\,.
\end{equation*}
When~$\ell\gg\sqrt{a+h^{2/3}}$ the contribution of the Airy phases to~$\partial_{\zeta_0}\Phi$ is~$O(\sqrt{a+h^{2/3}})$, so~$|\partial_{\zeta_0}\Phi|\gtrsim\ell$. Indeed each extracted power has~$-\zeta\sim x\gtrsim h^{2/3}$ and its first two~$\zeta_0$ derivatives are~$O(\sqrt x)$ and~$O(1/\sqrt x)$, also after one angular derivative. Thus~$\partial_{\zeta_0}\Phi$ and its first derivatives under~$h^{2/3}\partial_{\zeta_0}$ and~$\partial_\eta$, including the mixed one, are~$O(\ell)$, since~$h^{2/3}/\sqrt x\lesssim\sqrt{a+h^{2/3}}$. The same derivatives of~$1/\partial_{\zeta_0}\Phi$ are~$O(\ell^{-1})$. Integration by parts in~$\zeta_0$ therefore gives~$O(h^{1/3}/\ell)$, since~$\tau^{-1}h^{-2/3}\lesssim h^{1/3}$. The resulting amplitudes still have the angular and frequency derivatives needed for~\eqref{eq:joint}. Applying it in~$\eta$ gives
\begin{equation*}
 h^{1/3}(h^{1/3}/\ell)(h/\ell)^{1/2}\lesssim h/\ell
 \qquad(\ell\gtrsim h^{1/3})\,.
\end{equation*}

\emph{Angular stationary phase for~$\zeta_0\le-h^{2/3}$.}
On the slightly enlarged interval about either critical direction,~$\partial_\eta\Phi/\ell$ is close in~$C^1$ to~$(y-y_0)\cdot \partial_\eta V/\ell$. It changes sign between the two ends and its derivative is bounded away from zero. Thus it has a unique simple zero~$\eta_*(\zeta_0)$, even if this point falls outside the support of the amplitude. We write~$F(\zeta_0)=\Phi(\zeta_0,\eta_*(\zeta_0))$. These quantities are independent of~$\tau$. After subtracting~$F(\zeta_0)$, we apply the stationary phase formula of Section~\ref{sec:radial} in~$\eta$ with parameter~$\tau\ell$. Since the normalized phase has uniformly bounded derivatives
in~$\eta$ and its second derivative is bounded away from zero,
the stationary phase estimate of Section~\ref{sec:radial}
is uniform in~$\zeta_0$. After extracting~$e^{i\tau F(\zeta_0)}$ the remainder and its frequency derivative are bounded by~$C(h/\ell)^{3/2}W(\zeta_0)$. Integrating~$W$ after~\eqref{eq:sch-radial} suffices for this remainder.
The leading coefficient is~$(\tau\ell)^{-1/2}W(\zeta_0)c_*(\zeta_0,\tau)$, with~$c_*$ a constant times~$c\,|\partial_\eta^2\Phi/\ell|^{-1/2}$ at~$\eta_*$. As in~\eqref{eq:variation}, $c$ includes the frequency cutoff. For~$j\ge1$ we have~$|\partial_{\zeta_0}\partial_\eta^j \mathcal A(\zeta_X)|\lesssim_j x/\sqrt{x-\zeta_0}$. Differentiating the identity~$\partial_\eta\Phi(\zeta_0,\eta_*(\zeta_0))=0$
with respect to~$\zeta_0$, we obtain
\begin{equation*}
 |\eta_*'(\zeta_0)|+\left|\frac{d}{d\zeta_0}\frac{\partial_\eta^2\Phi(\zeta_0,\eta_*(\zeta_0))}{\ell}\right|
 \lesssim 1+\frac1\ell\sum_{x=r,a}\frac{x}{\sqrt{x-\zeta_0}}\,.
\end{equation*}
The right hand side has integral~$O(1+a/\ell)=O(1)$. By~\eqref{eq:variation} and the angular bounds,~$c_*$ and~$D_\tau c_*$ have bounded supremum and total variation in~$\zeta_0$.

The angular integral has given one factor~$(h/\ell)^{1/2}$. The following estimate gives the second one, even when the two heights coincide.

\begin{lemma}[Integration in the normal variable]\label{lem:near-normal}
We assume that~\eqref{eq:sch-close-scales} holds with~$\ell\ge\gamma t/h$ and~$\ell/h$ sufficiently large. For each phase in~\eqref{common:actions}, the critical value~$F$ and coefficient~$c_*$ at~$\eta_*(\zeta_0)$ satisfy
\begin{equation*}
 \left|h\int_0^\infty\!\int_{-\zeta_{\max}}^{-h^{2/3}}
 e^{-it\tau^2+i\tau F(\zeta_0)}(\tau\ell)^{-1/2} W(\zeta_0)c_*(\zeta_0,\tau)\,d\zeta_0\,d\tau\right|
 \le C_\gamma\frac h\ell\frac h{\sqrt t}\,.
\end{equation*}
\end{lemma}
\begin{proof}
We compare the normal derivatives at the two heights before taking their absolute values. This retains the cancellation when~$a-r$ is small. We denote by~$m_c>0$ the value of~$m$ at the central boundary point and direction of the glancing chart with~$\zeta_0=0$, and set~$R_x=\sqrt{m_c x-\zeta_0}$. According to the signs in~\eqref{common:actions}, we set
\begin{equation*}
 N=
 \begin{cases}
 R_a-R_r&\text{for equal signs}\,,\\
 R_a+R_r-2\sqrt{-\zeta_0}&\text{for opposite Dirichlet signs}\,,\\
 R_a+R_r&\text{for opposite free signs}\,.
 \end{cases}
\end{equation*}
In each case~$N\ge0$ is monotone, and~$|N'|\gtrsim NW^2$. In fact the derivative of a sum or difference of two roots is, up to sign, that sum or difference divided by twice their product. In the middle case we apply the difference formula separately to~$R_x-\sqrt{-\zeta_0}$ for~$x=a,r$, using~$R_x\sqrt{-\zeta_0}\le R_a R_r$. Primes in this calculation denote~$\zeta_0$ derivatives.
At fixed~$\eta$ we shall prove the following estimates, with~$e=\sigma'$ as in~\eqref{common:actions},
\begin{align*}
 |\partial_{\zeta_0}\Phi-\partial_{\zeta_0}\Phi_{\partial}-eN|&\le\epsilon(\ell+N)\,,\\
 |\partial_{\zeta_0}^2\Phi-eN'|&\le\epsilon |N'|+C\ell(1+(r-\zeta_0)^{-1/2})\,,\\
 |\partial_\eta\partial_{\zeta_0}\Phi|&\le C(\ell+N)\,,
\end{align*}
where~$\epsilon$ can be made arbitrarily small. For~$X=(x,Y)$ we write~$E_x=-\partial_{\zeta_0}\mathcal A(\zeta_X)$, with~$\zeta_X=\zeta_0-xm(x,Y,\zeta_0,\eta)$. Then
\begin{equation*}
 E_x=\sqrt{-\zeta_X}(1-xm')\,,\qquad
 E_x'=-\frac{(1-xm')^2}{2\sqrt{-\zeta_X}}-xm''\sqrt{-\zeta_X}\,.
\end{equation*}
Here~$m'=\partial_{\zeta_0}m$. In~\eqref{common:actions}, $\partial_{\zeta_0}L=-E_x+R_0$ for Dirichlet and~$-E_x$ for the free product. The Airy contribution to~$\partial_{\zeta_0}\Phi$ is therefore~$\sigma'(E_a-E_r)$, $\sigma'(E_a+E_r-2R_0)$ or~$\sigma'(E_a+E_r)$, respectively. We set~$\delta_*=\sup|m-m_c|+\rho+\zeta_{\max}$. For~$j=0,1$ these formulas imply
\begin{align*}
 |\partial_{\zeta_0}^j(E_x-R_x)|&\le C\delta_* R_x^{1-2j}\,,\\
 |\partial_{\zeta_0}^j\partial_x(E_x-R_x)|&\le C\delta_* R_x^{-1-2j}\,.
\end{align*}
Indeed~$-\zeta_X/R_x^2=1+O(\delta_*)$ and~$-\partial_x\zeta_X=m_c+O(\delta_*)$. The leading terms in~$\partial_x E_x,\partial_x E_x'$ are respectively~$-\partial_x\zeta_X(1-xm')/(2\sqrt{-\zeta_X})$ and~$-\partial_x\zeta_X(1-xm')^2/(4(-\zeta_X)^{3/2})$. All other terms are~$O(\sqrt{-\zeta_X})$ and~$O(1/\sqrt{-\zeta_X})$, respectively, and~$-\zeta_X\lesssim\delta_*$.

For the free terms with opposite signs we use the first estimate. For Dirichlet terms with opposite signs we integrate the second from~$0$ to each height, since~$E_0=R_0$. For equal signs we integrate it from~$r$ to~$a$ above the same point~$y_0$. The integral of~$R_x^{-1-2j}$ is a fixed multiple of the corresponding root difference for~$j=0$, or the absolute value of its derivative for~$j=1$. Changing the boundary point at height~$r$ gives a difference bounded by~$C\ell r R_r^{-1-2j}$ since every~$Y$ derivative of~$\zeta_X$ contains~$r$ there. For~$j=0$ this is~$O(\ell\sqrt{\rho})$. For the mixed derivative we use~$|\partial_\eta E_x|\lesssim x/R_x$,~$|\partial_\eta\partial_x E_x|\lesssim 1/R_x$ and~$|\partial_Y\partial_\eta E_r|\lesssim r/R_r$ from the same formulas. The smooth terms contribute~$O(\ell+a^2)$ with~$a^2\lesssim\rho\ell$, proving the claim.

The critical angle gives
\begin{equation*}
 F'=\partial_{\zeta_0}\Phi\big|_{\eta_*}\,,\qquad
 F''=\left(\partial_{\zeta_0}^2\Phi-\frac{(\partial_\eta\partial_{\zeta_0}\Phi)^2}{\partial_\eta^2\Phi}\right)\bigg|_{\eta_*}\,.
\end{equation*}
We choose a small fixed~$c_1>0$. On~$J=\{|F'|\le c_1\ell\}$ the estimates~$|\partial_{\zeta_0}\Phi_{\partial}|\sim\ell$ and~$|\partial_{\zeta_0}\Phi-\partial_{\zeta_0}\Phi_{\partial}-eN|\le\epsilon(\ell+N)$ imply~$N\sim\ell$. The quotient above is then~$O(\ell)$, while~$|N'|\gtrsim\ell W^2$. The bound~$C\ell(1+(r-\zeta_0)^{-1/2})$ divided by~$\ell W^2$ is~$O(\sqrt{a-\zeta_0})$. Consequently~$F''$ has the fixed sign of~$eN'$ and~$|F''|\gtrsim\ell W^2$ on~$J$. Thus~$F'$ crosses each of the levels~$\pm c_1\ell$ in only one direction, so~$J$ is an interval or empty. If~$N\equiv0$, in particular for equal signs with~$a=r$, the first comparison gives~$|F'|>c_1\ell$ throughout.

On~$J^c$ we have~$|F'|\gtrsim\ell+N$, using the first comparison when~$N\gg\ell$ and the definition of~$J$ otherwise. Therefore
\begin{equation*}
 \int_{J^c}\frac{|F''|}{|F'|^2}\,d\zeta_0
 \lesssim\int_{-\zeta_{\max}}^{-h^{2/3}}\left(\frac{|N'|}{(\ell+N)^2}
 +\frac{1+(r-\zeta_0)^{-1/2}}{\ell}\right)\,d\zeta_0\lesssim\ell^{-1}\,.
\end{equation*}
Here the quotient in~$F''$ contributes at most~$C/\ell$ to the integrand, and monotonicity of~$N$ bounds the variation of~$(\ell+N)^{-1}$. On~$J^c$ we integrate absolutely where~$|\zeta_0|\le h/\ell$, using~$W\le|\zeta_0|^{-1/2}$. Elsewhere~$W$ is monotone and bounded by~$\sqrt{\ell/h}$. By the variation bounds on~$c_*,D_\tau c_*$ and~$1/F'$, one integration by parts on each of at most two intervals gives the same spatial factor~$(h/\ell)^{1/2}$.

If~$J$ is nonempty, we choose~$\zeta_*$ minimizing~$|F'|$ on~$J$. On~$J\cap[2\zeta_*,\zeta_*/2]$ we apply~\eqref{eq:joint} with~$m$ comparable to~$\ell W(\zeta_*)^2$. The factor~$W(\zeta_*)$ in the amplitude cancels~$W(\zeta_*)^{-1}$ in the resulting estimate. Elsewhere in~$J$ we integrate the curvature from~$\zeta_0$ towards~$\zeta_*$ up to~$2\zeta_0$ or~$\zeta_0/2$. The fixed sign of~$F''$ gives~$|F'(\zeta_0)|\gtrsim\ell|\zeta_0|W(\zeta_0)^2$, even when the minimum is attained at an endpoint. On each dyadic interval~$s_j\le-\zeta_0<2s_j$,
where~$s_j=2^jh^{2/3}$, $j\ge0$, we obtain
\begin{equation*}
 C\min\left(s_j W(-s_j),
 \frac{h}{\ell s_j W(-s_j)}\right)\,.
\end{equation*}
Since~$s_{j+1}=2s_j$, we have
\begin{equation*}
 \sqrt{2}\le\frac{s_{j+1}W(-s_{j+1})}{s_jW(-s_j)}\le2\,.
\end{equation*}
We sum the first bound over the indices~$j$ such that
$s_jW(-s_j)\le(h/\ell)^{1/2}$ and the second over the remaining
indices. By the preceding inequality, both geometric sums are
bounded by~$C(h/\ell)^{1/2}$. Since~$\tau\sim h^{-1}$,
both~$(\tau\ell)^{-1/2}$ and~$D_\tau((\tau\ell)^{-1/2})$
are~$O((h/\ell)^{1/2})$. Together with the factor~$h/\sqrt t$
from the integration in~$\tau$, this gives the desired bound
$C(h/\ell)(h/\sqrt t)$.
\end{proof}

Together with the estimates for the transition region and the remainder in angular stationary phase, Lemma~\ref{lem:near-normal} gives the following bound for~\eqref{near:product} when~$\ell\ge\gamma t/h$,
\begin{equation*}
 Ch^{-3}\frac h\ell\frac h{\sqrt t}\lesssim t^{-3/2}\,.
\end{equation*}

\subsection{Small tangential separation}
One integration by parts in the wave frequency, sufficient for the wave estimate, gives only~$h^2/t$ here. To obtain a second factor of this size we integrate twice in~$\tau$ or, for some free terms, twice in~$\zeta_0$.

\begin{lemma}[Small tangential separation]\label{lem:near-small}
For~$r\le a\le\rho$, $h^2\le t<ht_*$, $T_\partial\le4t/(bh)$ and~$\ell<\gamma t/h$, the integral in~\eqref{near:product} is bounded by~$Ch^{-3}(h^2/t)^2$.
\end{lemma}
\begin{proof}

At the transition,~\eqref{eq:sch-transition} allows us to discard~$|\zeta_0|>h^{2/3-1/10}$ up to~$O(h^\infty)$. The smooth phase difference is~$O(\ell+a^2)$
by Taylor expansion at the boundary. Each extracted Airy phase has size~$O(a^{3/2})$. In the oscillatory region the Dirichlet terms and the free terms with equal signs satisfy
\begin{equation}\label{eq:small-action}
 |\Phi|\lesssim \ell+a^2+a\sqrt{a-\zeta_0}\,.
\end{equation}
Indeed, in the free terms with equal signs we can subtract~$2|\zeta_0|^{3/2}/3$ at both endpoints. The differences in~\eqref{common:actions} are bounded by~$Cx\sqrt{x-\zeta_0}$ at height~$x$. In both ranges we obtain~$|\Phi|\le bt/(2h)$ by~\eqref{eq:sch-close-scales}, first choosing~$\gamma$ small and then shrinking~$\rho$ and the chart. The estimates~\eqref{eq:sch-transition} and~\eqref{eq:variation} hold for the two frequency derivatives in~\eqref{eq:radial-twice}. Their weights have bounded integrals, giving~$C(h^2/t)^2$.

The free terms with opposite signs have an additional term~$\pm4|\zeta_0|^{3/2}/3$ in the phase. We use the same radial estimate with a smooth cutoff supported where~$4|\zeta_0|^{3/2}/3\le bt/(2h)$ and equal to one where~$4|\zeta_0|^{3/2}/3\le bt/(4h)$. On the remaining support~$a\lesssim t/h\lesssim |\zeta_0|^{3/2}\ll |\zeta_0|$. Differentiating~\eqref{common:actions} gives
\begin{equation*}
 |\partial_{\zeta_0}\Phi|\gtrsim\sqrt{-\zeta_0}\,,\qquad
 |\partial_{\zeta_0}^j\Phi|\lesssim |\zeta_0|^{3/2-j}\quad(j=2,3)\,,
\end{equation*}
since the two square roots are multiplied by~$1-x\partial_{\zeta_0}m$ and add with the same sign, whereas the smooth phase difference has derivatives~$O(\ell+a)=O(|\zeta_0|^{3/2})$.

We use a smooth dyadic partition with~$-\zeta_0\sim s_j$,
where~$s_j=2^jh^{2/3}$, $j\ge0$, as in the preceding lemma.
On each such interval we integrate twice by parts in~$\zeta_0/s_j$.
The cutoffs in~$h|\zeta_0|^{3/2}/t$ have bounded derivatives
with respect to~$\zeta_0/s_j$. By Lemma~\ref{lem:near-variation},
the first two derivatives of the amplitude in this variable
are bounded by~$CW(-s_j)$. Moreover,
\begin{equation*}
 |s_j\partial_{\zeta_0}\Phi|\gtrsim s_j^{3/2}\,,\qquad
 |s_j^k\partial_{\zeta_0}^k\Phi|\lesssim s_j^{3/2}
 \quad(k=2,3)\,.
\end{equation*}
Summing over~$j$ gives
\begin{equation*}
 C\sum_{\substack{j:\,s_j\lesssim\zeta_{\max}\\ s_j^{3/2}\gtrsim t/h}}
 s_j W(-s_j)\left(\frac{h}{s_j^{3/2}}\right)^2
 \lesssim (h^2/t)^2\,,
\end{equation*}
since~$h/s_j^{3/2}\lesssim h^2/t$ and
$\sum_{j:\,s_j\lesssim\zeta_{\max}}s_jW(-s_j)
\le\sum_{j:\,s_j\lesssim\zeta_{\max}}\sqrt{s_j}\lesssim1$.
Restoring the factor~$h^{-3}$ proves the estimate.
\end{proof}

\subsection{Free propagation and transverse reflection}
We still have to add back the localized free products subtracted in~\eqref{near:product}, estimate the terms from the transverse charts and subtract the full free kernel. All these terms can be written using plane waves and their reflections.

\begin{lemma}[Free and transverse terms]\label{lem:near-transverse}
We assume~$r\le a\le\rho$, $h^2\le t<ht_*$ and~$T_\partial\le4t/(bh)$. For either boundary condition, each transverse contribution to the time integral of~\eqref{near:composition-at-T0}, each localized free product on a glancing chart and the full free kernel localized by~$\chi_1$ are bounded by~$Ct^{-3/2}$. If~$t/h$ is a sufficiently large multiple of~$a+r+|Q-Q_0|$, each is bounded by~$Ch^{-3}(h^2/t)^2$.
\end{lemma}
\begin{proof}
For the free term in~\eqref{near:product}, we keep the cutoff
$\psi_j(Z)^2$ and use the usual Fourier representation of the
free wave at~$Q$ and~$Q_0$. We denote the spatial Fourier variable
by~$p=\tau\omega$, with~$\tau>0$ and~$\omega\in\mathbb S^2$.
For~$(X,S)=(Q,T_0+T)$ or~$(Q_0,T_0)$, the phase
$(X-Z)\cdot p-S|p|$ is stationary in~$p$ only if~$X-Z=S\omega$.
The angular cutoff in~\eqref{near:incident} equals one near
all such directions. We may therefore remove it, since repeated
integrations by parts in~$p$ give a contribution of order~$O(h^\infty)$
after localization to~$|p|\sim h^{-1}$.

On a transverse chart a plane wave is paired with its reflection. We denote by~$P$ the central contact point and by~$\omega$ a unit incident direction near the central one, so~$\nu_Y\cdot\omega<-c<0$ for boundary points~$Y$ near~$P$. We write
\begin{equation*}
 \omega_R(Y)=\omega-2(\omega\cdot\nu_Y)\nu_Y\,,\qquad
 X=Y+s\omega_R(Y)\,,\qquad \phi_R(X,\omega)=Y\cdot\omega+s\,.
\end{equation*}
These coordinates are smooth up to~$s=0$ since~$\omega_R\cdot\nu_Y>c$. Differentiation gives~$d_X\phi_R=\omega_R$, because~$\omega_R$ and~$\omega$ agree on tangent vectors and~$\omega_R\cdot d\omega_R=0$. Thus the phase solves the eikonal equation, agrees with~$\phi_I(X,\omega)=X\cdot\omega$ on the boundary and has the opposite normal derivative.

We consider the branch~$e^{-iS\tau}$ of twice the cosine and write~$p=\tau\omega$. With the free normalization~$(2\pi)^{-3}dp$, the incident term has phase~$\tau(\phi_I-Z\cdot\omega-S)$ and amplitude one. For the reflected wave we replace~$\phi_I$ by~$\phi_R$ and seek an amplitude with asymptotic expansion~$\sum_{j\ge0}(i\tau)^{-j}b_j$. For~$b_{-1}=0$ the equations obtained by applying~$\partial_S^2-\Delta$ are
\begin{equation*}
 (2\partial_s+\Delta\phi_R)b_j=-\Delta b_{j-1}\,.
\end{equation*}
Here~$\nabla$ and~$\Delta$ act on the spatial variable~$X$.
For Dirichlet we take~$b_0=-1$ on the boundary and~$b_j=0$ there for~$j\ge1$. For Neumann the boundary values are~$b_0=1$ and~$b_j=-\partial_\nu b_{j-1}/\partial_\nu\phi_R$ for~$j\ge1$. The transport equations are solved by integration along~$s$, giving smooth coefficients with bounded derivatives on compact subcharts. Multiplying the terms of positive index by smooth cutoffs to sufficiently large~$\tau$ gives a symbol with this expansion. Indeed we can make each term of index~$j$ and its first~$j$ derivatives in~$X,\omega,D_\tau$ at most~$2^{-j}\tau^{-j/2}$ by taking the threshold large. The sum over~$j\ge2M$ is then of order at most~$-M$ with any prescribed finite number of derivatives, omitting finitely many terms if necessary. Thus the equation and the boundary condition hold modulo smooth kernels. The other branch is the complex conjugate, with the same real angular cutoff in this parametrization.

To justify the cutoffs, we use the fact that twice the difference of the exterior and free cosines has zero initial data and boundary data cancelling that of twice the free cosine. For the central segment from~$Z$ to~$P$, of length~$T_0$, the only possible boundary source at positive time~$S'$ with~$|Y-Z|\le S'$ and~$S'+|P-Y|\le T_0$ is~$(T_0,P)$. Indeed equality in the triangle inequality forces~$Y$ onto the segment, which first meets the boundary at~$P$. By compactness, for nearby~$Z,X,S$ every possible influence from a boundary source lies inside an arbitrarily small space-time neighbourhood of this contact. We use a cutoff equal to one there. At the boundary the omitted incident directions give smooth kernels by integration by parts in~$p$, because the directions~$(Y-Z)/|Y-Z|$ in this neighbourhood lie strictly inside the cone on which the angular cutoff equals one.

The reflected integral can be singular only if~$Y-Z=(S-s)\omega$. In fact~$d_\omega\phi_R=Y\cdot d\omega$ at fixed~$X$, by differentiating~$X=Y+s\omega_R$ and pairing with~$\omega_R$. The angular and radial critical equations therefore give the asserted identity. Here~$S>s$ by the choice of neighbourhood. Thus at a singularity the propagation time is~$|Y-Z|+s$. If a derivative of a space-time cutoff produced a singularity capable of reaching~$P$ at time~$T_0$, we would have~$|Y-Z|+s+|P-X|\le T_0$, forcing~$Y=X=P$, $s=0$, where the cutoff is constant. The same compactness argument excludes this for the smaller supports. Outside the critical set a partition into radial and angular nonstationary regions and repeated integrations by parts give smoothness, also after fixed derivatives in~$Z$. These arguments allow the reflected integral to be cut off away from time zero and outside the chart.

Thus the terms left in the wave equation and in the boundary condition are smooth in the backward domain of dependence. By finite propagation speed we can extend them as smooth compactly supported functions vanishing near the initial time. We subtract a smooth extension of the boundary data, constant in the normal variable near zero for Dirichlet, or multiplied by that variable for Neumann. With homogeneous boundary condition the energy inequality applied to each time derivative bounds the solution in~$H^1$ locally in time. The equation and local elliptic regularity then give all spatial Sobolev orders by induction. The argument applies to every~$Z$ derivative, so the difference of the two kernels is smooth jointly. The time localization removes the conjugate branch and makes this difference~$O(h^\infty)$.

In the resulting product we set~$p'=p+\delta$ at the second endpoint, here using Cartesian frequency differences. The factor~$e^{iZ\cdot\delta}$ gives~$\widehat{\psi_j^2}(-\delta)$ upon integration in~$Z$, rapidly decreasing with all derivatives. The time factor left besides~$e^{-iT\tau}$ is~$e^{iT_0(|p'|-|p|)}$. For~$|\delta|\le h^{-1/8}$ we absorb this factor and the change in the second spatial phase into the amplitude by~\eqref{near:shift}, applied in Cartesian variables. The complementary part is~$O(h^\infty)$. We again obtain~\eqref{eq:time-factor}, now with a bounded smooth angular symbol, including all fixed angular and frequency derivatives, and measure~$\tau^2\,d\tau\,d\omega$. Here~$d\omega$ is surface area on the unit sphere.

We now evaluate both spatial phases at the same frequency
$p=\tau\omega$. Since the second wave is conjugated, its phase
is subtracted from that of the first wave.

We write~$Q=Y+r\nu_Y$ and~$Q_0=Y_0+a\nu_{Y_0}$, where
$Y,Y_0\in\partial\Omega$. At the boundary the incident and
reflected phases coincide, while their normal derivatives
have opposite signs. Hence
\begin{equation*}
 \phi_I(Q,\omega)=Y\cdot\omega+r\nu_Y\cdot\omega\,,\quad
 \phi_R(Q,\omega)=Y\cdot\omega-r\nu_Y\cdot\omega+O(r^2)\,.
\end{equation*}
The same formulas hold at~$Q_0$. Since~$r\le a$, the spatial
phase at unit frequency is therefore
\begin{equation*}
 \Phi(\omega)=
 \big((Y\pm r\nu_Y)-(Y_0\pm a\nu_{Y_0})\big)\cdot\omega
 +O(a^2)\,,
\end{equation*}
where at each point the plus sign corresponds to the incident
wave and the minus sign to the reflected wave. The remainder
is~$O(a^2)$ with all fixed angular derivatives. 
We multiply this remainder by a smooth cutoff equal to one on the support of the amplitude and extend it by zero to~$\mathbb S^2$.

We denote by~$L$ the length of the vector in parentheses.
If~$L\le bt/(2h)$, then~$|\Phi|\le bt/h$, since
$ha^2/t\lesssim a\le\rho$ and~$\rho$ is sufficiently small.
We can thus integrate twice by parts in~$\tau$ using
\eqref{eq:radial-twice}. If~$L>bt/(2h)$, we have~$a^2/L\lesssim a$. Thus
$\Phi(\omega)/L$ differs by~$O(a)$, with all fixed angular
derivatives, from the cosine of the angle between~$\omega$
and the vector in parentheses. This cosine has exactly two
critical points on~$\mathbb S^2$, both nondegenerate.
Outside fixed small neighbourhoods of these two points the angular gradient of the cosine is bounded away from zero. By the implicit function theorem and the uniform bound on the second derivatives of the perturbation, for~$\rho$ small the extended phase~$\Phi/L$ has exactly one critical point in each neighbourhood. Both are uniformly nondegenerate, even if they lie just outside the support of the amplitude.

Near these two points we apply stationary phase in~$\omega$
with parameter~$\tau L$. Keeping the exponential of the
critical value in the integral in~$\tau$, we obtain a
coefficient bounded, together with its~$D_\tau$ derivative,
by~$Ch/L\lesssim h^2/t$. Away from these neighbourhoods we integrate by parts once in~$\omega$, keeping~$e^{i\tau\Phi(\omega)}$ in the integral. The new amplitude and its~$D_\tau$ derivative are~$O(h/L)$. We apply~\eqref{eq:sch-radial} at each fixed angle before integrating in~$\omega$. Near the two critical points we apply the same estimate with the corresponding critical value. For bounded~$t/h^2$,
absolute integration suffices.
For the free kernel the phase is simply
$(Q-Q_0)\cdot\omega$, and the same argument applies with
$L=|Q-Q_0|$.
Since~$\tau^2\,d\tau=h^{-3}(h\tau)^2\,h\,d\tau$, the resulting
bound for the kernel is
\begin{equation*}
 Ch^{-3}\frac{h^2}{t}\frac h{\sqrt t}=Ct^{-3/2}\,.
\end{equation*}
In the first case we obtain the stronger bound
$Ch^{-3}(h^2/t)^2\le Ct^{-3/2}$ since~$h^2\le t$.
Each of the four vectors has length at most~$|Q-Q_0|+2(a+r)$ by the triangle inequality. If~$t/h$ is a sufficiently large multiple of~$a+r+|Q-Q_0|$, we can therefore use~\eqref{eq:radial-twice} for every term.
\end{proof}

\begin{proof}[Proof of Lemma~\ref{lem:near-sch-sum}] We use~$T_\partial=\inf_{P\in\partial\Omega}
(|P-Q_0|+|P-Q|)$ as in~\eqref{eq:first-time}.

When~$4t/(bh)<T_\partial$, the second estimate follows from finite propagation speed and Lemma~\ref{lem:sch-wave-time}. By~\eqref{eq:first-time} this includes the case where~$t/h$ is a sufficiently small multiple of~$a+r+|Q-Q_0|$.

For~$T_\partial\le4t/(bh)$ we use the decomposition above. At tangency, Lemma~\ref{lem:near-composition} gives the difference~\eqref{near:product}. For~$\ell\ge\gamma t/h$ we obtained the bound~$Ct^{-3/2}$ after Lemma~\ref{lem:near-normal}. For~$\ell<\gamma t/h$ Lemma~\ref{lem:near-small} gives~$Ch^{-3}(h^2/t)^2\le Ct^{-3/2}$. Lemma~\ref{lem:near-transverse} treats the remaining terms. When~$t/h$ is a sufficiently large multiple of~$a+r+|Q-Q_0|$, we have~$\ell<\gamma t/h$ by~\eqref{eq:sch-close-scales} and both of these last lemmas give the summable bound. The terms of order~$O(h^\infty)$ are absorbed since~$h^2\le t<ht_*$.
\end{proof}

\subsection{Conclusion for Dirichlet}\label{sect3DH}
For~$a\le\rho$ the middle interval~$t/h\sim a+r+|Q-Q_0|$ selects a bounded number of dyadic indices. The other contributions sum by Lemma~\ref{lem:near-sch-sum}, \eqref{eq:sch-sum} and the large time estimate above. For~$a\ge\rho$ we choose~$c_{\rm obs}(\rho)<\rho/4$ in Section~\ref{sch:mixed}. When~$r\ge c_{\rm obs}(\rho)$ we use Section~\ref{sch:far} with~$c_0=c_{\rm obs}(\rho)$. In both cases the remaining indices satisfy~$t/h\sim1+a$. We fix~$j_0$ after choosing these constants.

The estimate at bounded frequencies is~\eqref{eq:neumann-bounded-frequencies} with~$B=D$ and~$\chi_0(\tau)=\kappa(h_{j_0}\tau)$.
For each pair of endpoints the sum of the absolute values of the dyadic boundary contributions is bounded by~$Ct^{-3/2}$, uniformly in the pair. For fixed~$t>0$ the convergence is locally uniform on~$\overline\Omega^2$. Indeed, on each compact set all sufficiently large~$j$ satisfy the time condition for~\eqref{eq:late-sum}, and the remaining bounds sum by~\eqref{eq:sch-sum}. By the local~$H^2$ estimate and Sobolev embedding, each projection onto a bounded frequency interval maps the~$L^2$ unit ball into a locally equicontinuous family on~$\overline\Omega$. Inserting such a projection on both sides of each localized multiplier gives joint continuity of its kernel. This argument also applies to Neumann data. The free sum was evaluated after~\eqref{eq:sch-sum}. On~$L^2$ the same finite sums converge strongly by~\eqref{eq:dyadic} and the spectral theorem. This identifies the bounded kernel with that of~$e^{it\Delta_D}$ and proves~\eqref{dispschrodomega3} for Dirichlet.

\section{The Neumann boundary condition}\label{sec:neumann-sch}

We now prove Theorem~\ref{thmdisp3D} for~$\Delta_N$. In Section~\ref{sec:neumann-low} we
treated the bounded frequencies. With~$\kappa,\chi_1,h_j$ as in~\eqref{eq:dyadic}, it
remains to show that for~$j_0$ sufficiently large,
\begin{equation}\label{eq:neumann-sch-high}
 \|(1-\kappa(h_{j_0}\sqrt{-\Delta_N}))e^{it\Delta_N}\|_{L^1(\Omega)\to L^\infty(\Omega)}
 \le C_\Theta |t|^{-3/2}\qquad(t\ne0)\,.
\end{equation}
For~$t>0$ and~$h=h_j$ we compare the Neumann and free kernels at frequency~$1/h$, with the
cutoff~$\chi_1$ of Section~\ref{sec:boundary-term}. The restrictions on wave time in
Sections~\ref{sec:wave} and~\ref{sch:near} apply to the Neumann cosine as well.

When a ray meets the boundary transversely, the incident and
reflected phases have opposite normal derivatives, both bounded
away from zero. The leading Neumann reflection coefficient is
therefore~$+1$. The transport equations are the same as for
Dirichlet data. At each subsequent order in~$(i\tau)^{-1}$ we
determine the boundary value of the amplitude by division
by~$\partial_\nu\phi_R$, as in Lemma~\ref{lem:near-transverse}.
Where the free ray crosses the boundary transversely into~$\Omega$,
the free wave is already outgoing. We subtract it to cancel the normal
derivative to all orders.

At glancing, the leading term in the outgoing wave is obtained
from the Dirichlet formula by replacing~$\Ai/A_-$ with~$\Ai'/A_-'$.
The oscillatory phases remain unchanged. The main difficulty
comes from the lower-order terms arising when the normal
derivative falls on the amplitude. These terms couple different
values of~$\xi=(\zeta_0,\eta)$ at fixed wave frequency~$\tau$.
We show that the resulting phase differences can be absorbed
into the amplitudes while preserving the bounds on their
frequency derivatives needed for the Schr\"odinger integral.

\subsection{The Neumann condition and differentiation in frequency}\label{sec:neumann-sch-high}
We write the incident wave as~$T_{\Ai}\widehat F$, with~$T_A$ as in
Section~\ref{lem:contour-coordinates}. We seek~$\widehat F_{\rm out}$ such
that~$T_{\Ai}\widehat F+T_{A_-}\widehat F_{\rm out}$ has zero normal derivative at the
boundary. Both coefficients depend on~$(\tau,\xi)$, where~$\xi=(\zeta_0,\eta)$. We
use~$\zeta=\zeta_0-xm$ as in~\eqref{near:eik} and~$D_\tau=\tau\partial_\tau$ as in
Section~\ref{sec:radial}.

\paragraph{\textit{The outgoing wave and the boundary value.}}
With the normalization of Melrose and Taylor~\cite[(8.1.7)--(8.1.10)]{meta87} used
in~\eqref{near:incident}, we have~$a_1=0$, $\partial_\nu\theta=0$ and~$\partial_\nu\zeta=-m$
at~$x=0$, with~$m$ bounded away from zero. In the boundary formulas below we omit the common
argument~$\tau^{2/3}\zeta_0$ of the Airy functions and their derivatives.
Differentiating~$T_A f$ gives
\begin{equation*}
 (T_A f)|_{x=0}=J(Af)\,,\qquad
 (\partial_\nu T_A f)|_{x=0}=J_0(Af)+J_1(A'f)\,.
\end{equation*}
The three operators have the same phase~$\tau\theta(0,y,\xi)$ and the same
factor~$\tau^{7/6}$. At~$x=0$ their amplitudes are
\begin{equation*}
 J:\ a_0\,,\qquad J_0:\ \partial_\nu a_0\,,\qquad
 J_1:\ \tau^{2/3}(\partial_\nu\zeta)a_0+\tau^{-1/3}\partial_\nu a_1\,.
\end{equation*}
Since~$a_0$ is elliptic and~$\partial_y\partial_\xi\theta$ is invertible, we can construct a local inverse of~$J_1$ for large~$\tau$. We write~$J_1^{-1}$ for this parametrix. On a smaller chart both compositions agree with the identity up to terms decreasing faster than any power of~$\tau^{-1}$, with all fixed derivatives. We use smooth cutoffs supported in the larger chart to define~$\mathcal P$ below. We first solve
\begin{equation*}
 \Ai'\widehat F+A_-'\widehat F_{\rm out}
 +\mathcal P\bigl(\Ai\widehat F+A_-\widehat F_{\rm out}\bigr)=0\,,
 \qquad \mathcal P=J_1^{-1}J_0\,.
\end{equation*}
We verify the Neumann condition itself in Lemmas~\ref{lem:N-outgoing} and~\ref{lem:N-incident}. Since the cutoffs and symbols are independent of time, $\mathcal P$ acts on~$\xi$ at
fixed~$\tau$. Its order~$-2/3$ comes from the factor~$\tau^{2/3}$ in~$J_1$.

We denote the constant Wronskian~$\Ai A_-'-\Ai'A_-$ by~$c_{\rm Wr}$ and the identity by~$I$.
For large~$\tau$ we obtain, up to a smooth remainder on the smaller chart~\cite[Lemma~5.1]{doi26wave},
\begin{align}
 \widehat F_{\rm out}
 &=-\frac{\Ai'}{A_-'}\widehat F
   -\frac{c_{\rm Wr}}{A_-'}\bigl(I+\mathcal P \frac{A_-}{A_-'}\bigr)^{-1}
         \mathcal P\frac{\widehat F}{A_-'}\,,\label{neumann:coefficient}\\
 \Ai\widehat F+A_-\widehat F_{\rm out}
 &=c_{\rm Wr}\bigl(I+\frac{A_-}{A_-'}\mathcal P\bigr)^{-1}
                 \frac{\widehat F}{A_-'}\,.\label{neumann:boundary-trace}
\end{align}
To see why the factors occur in this order, we solve the equation above for~$A_-'\widehat
F_{\rm out}$ and substitute in~$\Ai\widehat F+A_-\widehat F_{\rm out}$. This gives
\begin{equation*}
 \bigl(I+\tfrac{A_-}{A_-'}\mathcal P\bigr)
 \bigl(\Ai\widehat F+A_-\widehat F_{\rm out}\bigr)
 =c_{\rm Wr}\frac{\widehat F}{A_-'}\,.
\end{equation*}
We obtain the boundary value by applying~$J$ to~\eqref{neumann:boundary-trace}. To
recover~\eqref{neumann:coefficient}, we substitute~\eqref{neumann:boundary-trace} in the
same equation and use
\begin{equation*}
 \mathcal P\bigl(I+\tfrac{A_-}{A_-'}\mathcal P\bigr)^{-1}
 =\bigl(I+\mathcal P\tfrac{A_-}{A_-'}\bigr)^{-1}\mathcal P\,.
\end{equation*}

\begin{lemma}[The two inverses]\label{lem:N-inverses}
For~$b<h\tau<b^{-1}$ and~$h$ sufficiently small, we write
\begin{equation*}
 (\mathcal P f)(\xi)=\int p_\tau(\xi,\widetilde\xi)
f(\widetilde\xi)\,d\widetilde\xi\,.
\end{equation*}
For all fixed multi-indices~$\alpha,\beta$ and integers~$j,N\ge0$, the kernel satisfies
\begin{equation}\label{eq:spatial-P}
 \begin{aligned}
 p_\tau(\xi,\widetilde\xi)&=\tau^{2-2/3}p(\xi,u,\tau)\,,\qquad u=\tau(\widetilde\xi-\xi)\,,\\
 |\partial_\xi^\alpha\partial_u^\beta D_\tau^j p(\xi,u,\tau)|
 &\le C_{\alpha,\beta,j,N}(1+|u|)^{-N}\,.
 \end{aligned}
\end{equation}
We differentiate~$p$ with respect to the independent variables~$\xi,u,\tau$. For either
choice~$\mathcal H_\tau=\mathcal P(A_-/A_-')$ or~$\mathcal H_\tau=(A_-/A_-')\mathcal P$, we
have, in operator norm on~$L^2(d\xi)$ and for all fixed integers~$n\ge1$ and~$j\ge0$,
\begin{equation*}
 \|D_\tau^j \mathcal H_\tau\|\le C_j h^{2/3}\,,\qquad
 \|D_\tau^j[(-\mathcal H_\tau)^n(I+\mathcal H_\tau)^{-1}]\|
 \le C_{n,j}h^{2n/3}\,.
\end{equation*}
The expression in brackets is the remainder when we keep the first~$n$ terms of the Neumann
series for~$(I+\mathcal H_\tau)^{-1}$.
\end{lemma}
\begin{proof}
To prove~\eqref{eq:spatial-P}, we first write
\begin{equation*}
 \widetilde J_0=\tau^{-1/6}J_0\,,\qquad \widetilde J_1=\tau^{-5/6}J_1\,,\qquad
 \mathcal P=\tau^{-2/3}\widetilde J_1^{-1}\widetilde J_0\,.
\end{equation*}
With these powers of~$\tau$, both~$\widetilde J_0$ and~$\widetilde J_1$ have a factor~$\tau$
and an amplitude of order zero. The kernels of~$\widetilde J_1^*\widetilde J_0$
and~$\widetilde J_1^*\widetilde J_1$ have the same phase,
\begin{equation*}
 \tau\big(\theta(0,y,\widetilde\xi)-\theta(0,y,\xi)\big)=u\cdot Y\,,
 \qquad
 Y=\int_0^1\partial_\xi\theta(0,y,\xi+v(\widetilde\xi-\xi))\,dv\,.
\end{equation*}
Since~$\partial_y\partial_\xi\theta$ is invertible, we can use~$Y$ instead of~$y$ on a small
chart. Each kernel is then~$\tau^2$ times the Fourier transform in~$Y$ of a smooth symbol
with compact support in~$Y$.

We first invert~$\widetilde J_1^*\widetilde J_1$. Its principal symbol is the squared
modulus of the principal amplitude of~$\widetilde J_1$ times~$|\det(\partial y/\partial
Y)|$, up to a positive constant. It is bounded away from zero on the smaller chart. We
expand the amplitude at~$\widetilde\xi=\xi$. Each factor of~$\widetilde\xi-\xi$ gives a
derivative in~$Y$ and a factor~$\tau^{-1}$ by integration by parts. The same integrations
bound the integral remainder. By Fourier inversion the principal symbols multiply under
composition. We thus obtain the leading term of the inverse by dividing~$1$ by the principal
symbol of~$\widetilde J_1^*\widetilde J_1$. At each subsequent order we subtract from the
symbol of the inverse the corresponding term of the composition divided by the same
principal symbol.

We compose this inverse with~$\widetilde J_1^*$ on the right. This gives a left inverse
of~$\widetilde J_1$ to arbitrary order, also after differentiation by~$D_\tau$. For a right
inverse we start with~$\widetilde J_1\widetilde J_1^*$. We now replace~$\xi$ by the average
of~$\partial_y\theta$ along the segment joining the two boundary coordinates. The two
inverses agree up to a smooth remainder by associativity.

The factor~$\tau^{-2/3}$ in~$\mathcal P$ accounts for the power~$\tau^{2-2/3}$
in~\eqref{eq:spatial-P}. We substitute~$\widetilde\xi=\xi+u/\tau$. A derivative in~$u$
either brings down a component of~$iY$ or differentiates the amplitude with a
factor~$\tau^{-1}$. Repeated integration by parts in~$Y$ gives rapid decay in~$u$.
This decay persists under composition. Indeed, if the two kernels are~$\tau^2 g(\xi,u,\tau)$ and~$\tau^2 b(\xi,u,\tau)$, their composition has kernel
\begin{equation*}
 \tau^2\int_{\R^2}g(\xi,v,\tau)b(\xi+v/\tau,u-v,\tau)\,dv\,.
\end{equation*}
At fixed~$u$ the derivative~$D_\tau$ of the translated argument gives~$-(v/\tau)\cdot\partial_\xi b$.
The decay of~$g$ in~$v$ absorbs any fixed power of~$|v|$, and~$1+|u|\le(1+|v|)(1+|u-v|)$.
If we
differentiate the kernel at fixed~$\xi,\widetilde\xi$, then~$D_\tau$ acts on~$p$
as~$D_\tau+u\cdot\partial_u$, which preserves this decay.

For real~$w$, Section~\ref{sec:construction} gives
\begin{equation*}
 |\partial_w^k(A_-/A_-')(w)|\le C_k(1+|w|)^{-1/2-k}\,.
\end{equation*}
The exponentials in~$A_-$ and~$A_-'$ cancel as~$w\to\pm\infty$, and~$A_-'$ has no real
zeros. Hence~$A_-/A_-'$ and its~$D_\tau$ derivatives are bounded at~$\tau^{2/3}\zeta_0$. For
either choice of~$\mathcal H_\tau$ we integrate the absolute value of the kernel
of~$D_\tau^j\mathcal H_\tau$ in~$\widetilde\xi$. By~\eqref{eq:spatial-P}
and~$d\widetilde\xi=\tau^{-2}\,du$ we obtain~$O(h^{2/3})$ uniformly in~$\xi$.
Interchanging~$\xi$ and~$\widetilde\xi$ gives the same bound. The first norm estimate
follows by Cauchy--Schwarz with the absolute value of the kernel as weight.

For small~$h$, $\|\mathcal H_\tau\|\le1/2$ and hence~$\|(I+\mathcal H_\tau)^{-1}\|\le2$. By
differentiating~$(I+\mathcal H_\tau)(I+\mathcal H_\tau)^{-1}=I$ we obtain bounds for all
fixed frequency derivatives of the inverse. Each of the~$n$ factors in~$(-\mathcal
H_\tau)^n$ is~$O(h^{2/3})$ even after differentiation, which gives the second estimate.
\end{proof}

\paragraph{\textit{The arguments of the Airy functions.}}
We now substitute~\eqref{neumann:coefficient} in~$T_{A_-}\widehat F_{\rm out}$. In both
terms we divide the two Airy factors in~$T_{A_-}$ by~$A_-'$ evaluated at the same~$\xi$. At
height~$x$ this gives
\begin{equation*}
 \frac{A_-(\tau^{2/3}\zeta)}{A_-'(\tau^{2/3}\zeta_0)}\,,\qquad
 \frac{\tau^{-1/3} A_-'(\tau^{2/3}\zeta)}{A_-'(\tau^{2/3}\zeta_0)}\,.
\end{equation*}
Both are bounded since~$\zeta\le\zeta_0$ and~$\tau^{-1/3}(1+\tau^{2/3}|\zeta|)^{1/4}\le C$.
The factor multiplying~$\widehat F$ is then~$\Ai'$ in the first term
of~\eqref{neumann:coefficient} and~$1/A_-'$ in the second. The first grows at most
polynomially in~$\tau$ and the second is bounded. All fixed derivatives of these expressions
grow at most polynomially in~$\tau$. The same bounds on the two quotients apply to the
remainders in the transport equations.

We keep the first~$n$ terms of each Neumann series. We count the occurrences of~$\mathcal P$ in each term. In~\eqref{neumann:boundary-trace} the term of degree~$k$ contains~$k$ such operators. In the second term of~\eqref{neumann:coefficient} we already have~$\mathcal P(\widehat F/A_-')$, so we obtain~$k$ operators from the term of degree~$k-1$ in the series.

For~$k\ge1$ the integral thus contains the product of the
kernels~$p_\tau(\xi_{j-1},\xi_j)$, $1\le j\le k$. We evaluate~$\widehat F$ at~$\xi_k$, and
use~$\xi_0$ in~$T_{A_-}$ for the outgoing wave or in~$J$ for the boundary value. We keep
either~$\xi_0$ or~$\xi_k$, denote it by~$\xi=(\zeta_0,\eta)$ and replace the other variables
by
\begin{equation*}
 u_j=\tau(\xi_j-\xi_{j-1})\,,\qquad 1\le j\le k\,.
\end{equation*}
In each case~$\zeta_0$ is the first coordinate of the variable we keep. The measure in the
other~$k$ variables becomes~$\tau^{-2k}\,du_1\cdots du_k$. By~\eqref{eq:spatial-P},
multiplying the product of the kernels by~$\tau^{-2k}$ gives~$\tau^{-2k/3}$ times a function
that decreases rapidly in all the~$u_j$.

In both factors of~\eqref{near:product}, we keep the variable that appears in~$\widehat F$.
We denote it by~$\xi$ at~$Q$ and by~$\xi'$ at~$Q_0$. At~$Q_0$ we
write~$u'_j=\tau'(\xi'_j-\xi'_{j-1})$. As in Section~\ref{sch:near}, we write
\begin{equation*}
 \lambda=(\tau,-\tau\zeta_0,\tau\eta)\,,\qquad
 \lambda'=(\tau',-\tau'\zeta'_0,\tau'\eta')=\lambda+\delta\,.
\end{equation*}
When we differentiate in~$\tau$, we keep~$\xi$, the differences~$u_j,u'_j$ and~$\delta$
fixed. For one wave we write~$U=\sum_j|u_j|$, and for the
product~$U=\sum_j|u_j|+\sum_j|u'_j|+|\delta|$. We restrict each difference to have modulus
at most~$h^{-1/8}$. The rest is~$O(h^\infty)$ by~\eqref{eq:spatial-P} and~\eqref{near:q},
since the other factors grow at most polynomially.

\begin{lemma}[Changes in the Airy arguments]\label{lem:N-shifts}
We consider each term of the finite expansion of the outgoing wave at height~$x$, with the
differences restricted as above. For a distant source we first factor out~$e^{i\tau|Q_0|}$. For~$\zeta_0\le-h^{2/3}$ we write each Airy function as a
sum of oscillatory terms. We evaluate all phases at the same~$(\tau,\xi)$, including those
at~$Q_0$ in~\eqref{near:product}. This changes each phase, including its frequency factor,
by at most a power of~$1+U$. The bound also holds after any fixed number of applications
of~$\zeta_0\partial_{\zeta_0},\partial_\eta,D_\tau$. The amplitudes satisfy the same bounds
as when all the parameters coincide, up to powers of~$1+U$.

For~$\zeta_0\ge-2h^{2/3}$ we split the integral in two by a smooth partition of unity
in~$x/(h^{4/3}+\zeta_0^2)^{1/2}$. In the part supported in~$x\ge C(h^{4/3}+\zeta_0^2)^{1/2}$
we include~$2(-\zeta)^{3/2}/3$ in the outgoing phase. In the part supported
in~$x\le2C(h^{4/3}+\zeta_0^2)^{1/2}$ we keep the Airy functions in the amplitude. For~$C$
sufficiently large and every~$N$, the product of the Airy factors in the amplitude,
including~$\tau^{-1/3}$ in front of~$A_-'$ at height~$x$, is bounded by
\begin{equation*}
 C_N(1+U)^{m_N}(1+h^{-2/3}|\zeta_0|)^{-N}(1+x/h^{2/3})^{-1/4}\,.
\end{equation*}
The same estimate holds after any fixed number of applications
of~$h^{2/3}\partial_{\zeta_0},\partial_\eta,D_\tau$. The exponent~$m_N$ may depend on~$N$
and on the number of derivatives.
\end{lemma}
\begin{proof}
At a given frequency, each difference between two of the variables~$\xi_j$ is a sum of
the~$u_j/\tau$, up to a sign. At~$Q_0$ we have the same formula with~$u'_j/\tau'$. To
compare the variables at the two points we use~$\lambda'=\lambda+\delta$, which gives
\begin{equation*}
 \tau'=\tau+\delta_1\,,\qquad
 \xi'-\xi=\frac1{\tau'}(-\delta_2-\delta_1\zeta_0,\delta_3-\delta_1\eta)\,.
\end{equation*}
Thus~$\xi'-\xi$ and the differences at each point are~$O(hU)$, also after differentiation
by~$D_\tau$. For a smooth phase~$\psi$ we write
\begin{equation*}
 \tau'\psi(\xi')-\tau\psi(\xi)
 =\delta_1\psi(\xi')+\tau(\xi'-\xi)\cdot
 \int_0^1\partial_\xi\psi(\xi+v(\xi'-\xi))\,dv\,.
\end{equation*}
For two consecutive variables at the same frequency, the first term vanishes and the vector
in front of the integral is~$u_j$ or~$u'_j$. Once we factor out any large constant part of
the phase, the formula gives the required bounds for smooth phases and their derivatives.

For~$\zeta_0\le-h^{2/3}$ the relative change in~$\zeta_0$ is at most
\begin{equation*}
 C hU/|\zeta_0|\le C_n h^{1-1/8-2/3}=C_n h^{5/24}\,.
\end{equation*}
We can therefore apply the same formula to~$(xm-\zeta_0)^{3/2}$, since~$xm-\zeta_0$ stays
comparable to~$x-\zeta_0$ along each segment. The gradient in~$\xi$
is~$O(\sqrt{x-\zeta_0})$. Each further derivative in~$\zeta_0$ introduces at most a
factor~$C/(x-\zeta_0)$, while angular derivatives preserve the bound
since~$\partial_\eta^j(xm)=O_j(x)$. This proves the estimates for the phase differences. For
the amplitudes we use the Airy expansions of Section~\ref{sec:construction}.

For~$\zeta_0\ge-2h^{2/3}$ the change in~$h^{-2/3}\zeta_0$ is~$O_n(h^{5/24})$. If~$x\ge
C(h^{4/3}+\zeta_0^2)^{1/2}$, we have~$-\zeta\gtrsim x$ for every variable in the product.
Since~$h^{2/3}\lesssim x$, we can now use~$h^{2/3}\partial_{\zeta_0}$ in the preceding
estimates for the phase of the outgoing wave and for both phases of the free wave. The Airy
amplitude is bounded by~$C(1+x/h^{2/3})^{-1/4}$. For~$\tau^{-1/3}A_-'$ the additional factor
is~$O(\sqrt x)$.

At smaller heights the Airy arguments and their derivatives are bounded by polynomials
in~$1+h^{-2/3}|\zeta_0|+U$. Both Airy functions in each quotient depend on~$\xi_0$, even
when we integrate in~$\xi_k$. At any given~$\xi$ we have~$\zeta=\zeta_0-xm\le\zeta_0$, so
the exponential factor satisfies
\begin{equation*}
 \exp\bigl(-\tfrac23\tau\big((\zeta_0)_+^{3/2}-(\zeta)_+^{3/2}\big)\bigr)\le1\,,
 \qquad (w)_+=\max(w,0)\,.
\end{equation*}
This inequality holds at every~$\xi_j$. We differentiate the Airy expansions for large
arguments and the functions themselves for bounded arguments. This introduces only
polynomial factors. For~$\zeta_0>2h^{2/3}$, both~$\Ai'$ in the first term
of~\eqref{neumann:coefficient} and~$1/A_-'$ multiplying~$\widehat F$ in the second
are~$O(e^{-c_1\zeta_0^{3/2}/h})$ for some~$c_1>0$. This exponential decay absorbs any power
of~$h^{-2/3}\zeta_0$, including the one needed to obtain~$(1+x/h^{2/3})^{-1/4}$ at smaller
heights.
\end{proof}

\paragraph{\textit{A source away from the boundary.}}
We now compare the sum of the outgoing waves with~$G_N-G_0$. Since the distance~$a$ of the
source to the boundary can be arbitrarily large when~$t/h\sim1+a$, we factor
out~$e^{i\tau|Q_0|}$ before differentiating in~$\tau$.

\begin{lemma}[Comparison with the Neumann Green function]\label{lem:N-outgoing}
For~$a\ge c_0>0$ and~$b<h\tau<b^{-1}$, we subtract from~$G_N-G_0$ the transverse waves
described at the beginning of this section and the outgoing waves given
by~\eqref{neumann:coefficient}. In a sufficiently small fixed neighbourhood of the boundary,
the difference multiplied by~$e^{-i\tau|Q_0|}$ is~$O_N(h^N/(1+a))$ for every~$N$. The same
bound holds after one frequency derivative and any fixed number of derivatives in~$Q$.
\end{lemma}
\begin{proof}
We verify the hypotheses of Lemma~\ref{lem:paired-field}. In each chart we denote by~$M_*$
the fixed point of tangency used to define the plane in~\eqref{eq:incident-section}. We
write~$L_*=|M_*-Q_0|\sim1+a$ for the distance denoted there by~$L$. Since~$Z$ remains in a
fixed bounded set, we have~$\bigl||Z-Q_0|-|Q_0|\bigr|\le |Z|\le C$ uniformly in~$Q_0$. We
differentiate under the integral in~\eqref{eq:incident-section} and take absolute values to
obtain
\begin{equation*}
 \|D_\tau^j(e^{-i\tau|Q_0|}\widehat F)\|_{L^2(d\xi)}
 \le C_j\tau^{1+j}/L_*\,.
\end{equation*}
To estimate the wave due to the remainder in~\eqref{neumann:coefficient}, we use the bounds
on the two Airy quotients preceding Lemma~\ref{lem:N-shifts}. After factoring
out~$e^{i\tau|Q_0|}$ we apply~$D_\tau^j$ and take up to~$k$ derivatives in~$Q$.
Lemma~\ref{lem:N-inverses} and the Cauchy--Schwarz inequality in~$\xi$ then give the
bound~$C_{k,j,n}h^{2n/3-C_{k,j}}/L_*$ uniformly for~$Q$ in a fixed compact subset of the
chart. The exponent~$C_{k,j}$ is independent of~$n$.

We next check the Neumann condition in the form given just
before~\eqref{neumann:coefficient}. If we take~$\widehat F_{\rm out}=-(\Ai'/A_-')\widehat
F$, the left-hand side reduces to~$f_0=c_{\rm Wr}\mathcal P(\widehat F/A_-')$. We
write~$\mathcal H_\tau=\mathcal P(A_-/A_-')$. When we include the first~$n$ terms of the
series for~$(I+\mathcal H_\tau)^{-1}$ in~\eqref{neumann:coefficient}, the same left-hand
side becomes
\begin{equation*}
 f_0-(I+\mathcal H_\tau)\sum_{j=0}^{n-1}(-\mathcal H_\tau)^j f_0
 =(-\mathcal H_\tau)^n f_0\,.
\end{equation*}
We denote by~$B_n$ the corresponding coefficient~$\Ai\widehat F+A_-\widehat F_{\rm out}$ of the boundary value. By the Wronskian identity,
\begin{equation*}
 B_n=c_{\rm Wr}\sum_{j=0}^n\bigl(-\tfrac{A_-}{A_-'}\mathcal P\bigr)^j
             \frac{\widehat F}{A_-'}\,.
\end{equation*}
In the normal derivative the term containing~$B_n$ is~$J_0 B_n$. When we apply~$J_1$ to~$(-\mathcal H_\tau)^nf_0$, the contribution of~$B_n$ is~$J_1J_1^{-1}J_0 B_n$. Thus the normal derivative of the sum of the two waves is
\begin{equation*}
 J_1(-\mathcal H_\tau)^n f_0+(I-J_1J_1^{-1})J_0 B_n\,.
\end{equation*}
For any prescribed number of derivatives, $J_1$ introduces at most a fixed power of~$\tau$.
By Lemma~\ref{lem:N-inverses} the first term is therefore~$O_N(h^N/L_*)$ for any prescribed~$N$ if~$n$ is large enough.

For the second term we choose a pseudodifferential cutoff~$C$ in the~$\xi$ variables, with phase~$\tau(\widetilde\xi-\xi)\cdot Y$ as in Lemma~\ref{lem:N-inverses}. We take its support inside the region where both~$J$ and~$J_1$ have local inverses. Since~$J_0$ has the same phase, the image of this support under the canonical transformation of~$J_0$ lies where~$J_1J_1^{-1}$ agrees with the identity to all orders. Thus~$(I-J_1J_1^{-1})J_0 C$ has a kernel which is~$O_N(h^N)$ with all fixed derivatives for every~$N$. The polynomial bounds on~$L_* B_n$ suffice for this part. It remains to estimate~$(I-C)B_n$.

We denote by~$\xi_*$ the
parameter of the tangent ray through~$M_*$ and by~$Z_*=M_*-d\vec t_{M_*}$ its intersection
with the plane in~\eqref{eq:incident-section}. We take the symbol of~$C$ in~$(\widetilde\xi,Y)$
equal to one near~$(\xi_*,\partial_\xi\theta(M_*,\xi_*))$. The part of the incident phase
that depends on~$\widetilde\xi$ is~$-\tau\varphi(Z,\widetilde\xi)$, and
\begin{equation*}
 \partial_\xi\varphi(Z_*,\xi_*)=\partial_\xi\theta(M_*,\xi_*)\,.
\end{equation*}
By restricting~$Z$ and~$\widetilde\xi$ to small neighbourhoods of~$Z_*$ and~$\xi_*$, we thus
have~$|Y-\partial_\xi\varphi(Z,\widetilde\xi)|\ge c(1+|Y|)$ wherever this symbol differs from
one on the support in~$\widetilde\xi$. For fixed~$n$ we stay in this neighbourhood since the successive displacements are~$O_n(h^{7/8})$ by Lemma~\ref{lem:N-shifts}, up to rapidly decreasing terms. When all the variables~$\xi_j$ coincide, the boundary Airy phases change this gradient
by at most~$C\sqrt{|\zeta_0|}$.

In the wave equation the spatial derivatives act only on the outgoing wave. Near a
height~$x_*>0$ where we differentiate the cutoff in~$x$ in Lemma~\ref{lem:paired-field}, we
keep~$\xi=\xi_0$ and choose~$0<2c_2<\inf m$. For~$\zeta_0>c_2x_*$, the factor~$\Ai'$
or~$1/A_-'$ multiplying~$\widehat F$ gives rapid decay with all fixed derivatives by
Lemma~\ref{lem:N-shifts}. For~$\zeta_0\le c_2x_*$ we have~$-\zeta\gtrsim x_*$ near~$x_*$.
Once we factor out~$e^{i\tau(\theta+2(-\zeta)^{3/2}/3)}$, spatial derivatives of the
amplitude introduce no further powers of~$\tau$. Indeed the boundary factors are independent
of~$Q$. The same Airy bounds apply to the remainders in the transport equations and to their
frequency derivatives.

On the supports of the derivatives of the other cutoffs we use the lower bounds for the
phase gradient from Lemma~\ref{lem:paired-field} and the calculation above
for~$(I-C)B_n$. When the variables~$\xi_j$ coincide, the two factors~$1/A_-'$
in~\eqref{neumann:coefficient} give the same phase as the reflected wave. The differences
between the~$\xi_j$ are~$O_n(h^{7/8})$. They change the gradient of a smooth phase
by~$O_n(h^{7/8})$ and that of an Airy phase by~$O_n(h^{7/16})$, since~$w\mapsto\sqrt{(w)_+}$
is H\"older continuous of exponent~$1/2$. For bounded Airy arguments, keeping the Airy
function in the amplitude changes the gradient by at most~$O(h^{1/3})$. The lower bounds
therefore still hold.

We use smooth cutoffs at~$|\zeta|\sim h^{2/3}$ and~$|\zeta_0|\sim h^{2/3}$. For a
phase~$\tau\Phi$ we integrate by parts using~$\nabla\Phi/|\nabla\Phi|^2$, where we
differentiate in~$\xi$, or in~$\widetilde\xi$ for~$(I-C)B_n$, at fixed~$u_j$. Each
derivative of this vector or of the amplitude introduces at most a factor~$Ch^{-2/3}$ times
a power of~$1+U$. These powers are integrable against the kernels in~\eqref{eq:spatial-P}.
For negative arguments we differentiate the Airy expansions outside the transition region.
For positive arguments we use the exponential decay in the proof of
Lemma~\ref{lem:N-shifts}. Each integration by parts thus gives a
factor~$\tau^{-1}h^{-2/3}=O(h^{1/3})$. For~$(I-C)B_n$ we also gain~$(1+|Y|)^{-1}$ at each step, so the integral in~$Y$ converges after three steps. We can repeat the argument after any fixed number of
spatial and frequency derivatives. The comparison now follows from
Lemma~\ref{lem:paired-field}.
\end{proof}

\subsection{Both points away from the boundary}
We first consider~$c_0\le r\le a$. By Section~\ref{sec:wave} it suffices to treat~$t\ge h^2$
and~$t/h\sim1+a$. We extend~$G_N$ by zero across the boundary. Since~$\nu$ points
into~$\Omega$, we have~$\nabla\mathbf 1_\Omega=\nu\,dP$. The Neumann condition~$\partial_\nu
G_N=0$ therefore leaves just one boundary term, $-\operatorname{div}(\nu G_N\,dP)$, on the
right-hand side of the Helmholtz equation. We convolve with~$G_0$ and integrate by parts, so
the normal derivative falls on~$G_0$. With~$\omega(P,Q)=(P-Q)/|P-Q|$ we obtain
\begin{align}
 G_N(Q,Q_0;\tau)-G_0(Q,Q_0;\tau)
 &=\int_{\partial\Omega}\partial_{\nu_P}G_0(Q,P;\tau)\,G_N(P,Q_0;\tau)\,dP\,,\label{neumann:layer}\\
 \partial_{\nu_P}G_0(Q,P;\tau)
 &=\frac{e^{i\tau|Q-P|}}{4\pi|Q-P|}
 \left(i\tau-\frac1{|Q-P|}\right)\omega(P,Q)\cdot\nu_P\,.\notag
\end{align}
We first obtain these identities for~$\operatorname{Im}\tau>0$ and then pass to the outgoing
limit. In Stone's formula~\eqref{VB} we use the negative of~\eqref{neumann:layer} when we
subtract the Neumann kernel from the free kernel.

We write the boundary value in terms of
\begin{equation*}
 a^N_{Q_0}(\tau,P)=|P-Q_0|e^{-i\tau|P-Q_0|}G_N(P,Q_0;\tau)\,.
\end{equation*}
The factor~$\omega(P,Q)\cdot\nu_P$ in~\eqref{neumann:layer} is precisely~$d_N(P)$ in
Lemma~\ref{lem:two-layers}. To apply that lemma we need to estimate the variation
of~$a^N_{Q_0}$ as~$P$ crosses the apparent contour.

\begin{lemma}[Variation of the Neumann trace]\label{lem:N-trace}
For~$a\ge c_0>0$ and~$b<h\tau<b^{-1}$ we use the coordinates~$P=\gamma_M(s)$ near the
apparent contour. For~$p=0,1$ and every fixed integer~$j\ge0$ we have
\begin{equation}\label{eq:N-var}
 \sup_{M,s}|D_\tau^p\partial_M^j a^N_{Q_0}|
 +\int\sup_M|D_\tau^p\partial_M^j\partial_s a^N_{Q_0}|\,ds\le C_{j,p}\,.
\end{equation}
For~$s\ge0$ and every integer~$n\ge0$,
\begin{equation*}
 |D_\tau^p\partial_M^j a^N_{Q_0}(\tau,\gamma_M(s))|
 \le C_{j,p,n}(1+s/h^{1/3})^{-n}\,.
\end{equation*}
Away from the contour these derivatives and their spatial derivatives of any fixed order are
bounded on the side facing~$Q_0$ and decrease rapidly in the shadow.
\end{lemma}
\begin{proof}
Away from the contour we use the transverse waves described above. Near the contour we
apply~$J$ to~\eqref{neumann:boundary-trace}. In each term we keep~$\xi=\xi_k$, the variable
in~$\widehat F/A_-'$. We write the phase of~$J$ as~$\tau\theta(P,\xi)$ and
include~$e^{i\tau(\theta(P,\xi_0)-\theta(P,\xi))}$ in the amplitude.

As~$M$ varies along the contour, the plane through~$Z_*$ in~\eqref{eq:incident-section} and
the distance~$L_*=|M_*-Q_0|$ remain fixed. Stationary phase in~$(\beta,\gamma,\eta)$ gives
the same critical value~$G(P,\zeta_0)$ as in~\eqref{eq:reduced}, now with the
factor~$\tau^{7/6+1-3/2}=\tau^{2/3}$. The ratio~$|P-Q_0|/L_*$ has uniformly bounded
derivatives. By Lemma~\ref{lem:N-outgoing}, up to a rapidly decreasing remainder,
$a^N_{Q_0}$ is a sum of integrals of the form
\begin{equation*}
 \tau^{2/3}\int e^{i\tau(G(P,\zeta_0)-|P-Q_0|)}
 \frac{b_N(P,\zeta_0,\tau)}{A_-'(\tau^{2/3}\zeta_0)}\,d\zeta_0\,.
\end{equation*}
When~$k=0$, $b_N$ is a smooth symbol of order zero. With~$k\ge1$ factors~$\mathcal P$ we have
\begin{equation*}
 |\partial_{\zeta_0}^l b_N|\le
 C_{k,l}\tau^{-2k/3}(\tau^{-2/3}+|\zeta_0|)^{-l}\,,
\end{equation*}
also after any fixed number of applications of~$D_\tau,\partial_M,\partial_s$. Indeed the
argument of each quotient~$A_-/A_-'$ differs from~$\tau^{2/3}\zeta_0$ by~$O(\tau^{-1/3}U)$,
with the same bound after frequency differentiation. By the proof of
Lemma~\ref{lem:N-inverses}, each derivative in~$\zeta_0$ introduces at most a
factor~$C\tau^{2/3}/(1+\tau^{2/3}|\zeta_0|)$ times a power of~$1+U$. We can integrate all
these powers against the kernels in~\eqref{eq:spatial-P}. The critical point depends
smoothly on~$(P,\zeta_0)$. Once we factor out~$e^{i\tau G(P,\zeta_0)}$, the stationary phase
formula of Section~\ref{sec:radial} therefore gives the same bounds for the amplitude. Away
from the critical point we factor out~$e^{i\tau|P-Q_0|}$ and integrate by parts as many
times as needed.

As in Lemma~\ref{sch:trace}, we write~$E=G(P,\zeta_0)-|P-Q_0|$ and~$S=\tau^{1/3}|s|$. For
large~$S$, Lemma~\ref{lem:reduced-phase} shows that~$E-2(-\zeta_0)^{3/2}/3$ can be
stationary only where~$-\zeta_0\sim s^2$. We choose a smooth cutoff in~$-\zeta_0/s^2$ equal
to one throughout this range and treat this part last.

In the remaining integral we change variables to~$w=\tau^{2/3}\zeta_0$, so
that~$dw=\tau^{2/3}d\zeta_0$. At fixed~$w$, $D_\tau$ leaves~$1/A_-'(w)$ unchanged and acts
on functions of~$(\tau,\zeta_0)$ as~$D_\tau-\tfrac23\zeta_0\partial_{\zeta_0}$. As in the
proof of Lemma~\ref{sch:trace}, the Taylor estimates for~$E$ show that the factors
introduced by~$D_\tau,\partial_M,\tau^{-1/3}\partial_s$ grow at most polynomially
in~$1+S+|w|$.

We use the same smooth partition in~$w$ as in Lemma~\ref{sch:trace}. On~$w\ge-2$, the function~$1/A_-'(w)$ and its derivatives are bounded and decrease
exponentially as~$w\to+\infty$. This bounds the integral for bounded~$S$. For large~$S$ we
first consider~$-2\tau^{-2/3}\le\zeta_0\le cs^2$, using a smooth cutoff equal to one for~$\zeta_0\le cs^2/2$ and zero for~$\zeta_0\ge cs^2$, with~$c>0$ small. Here
\begin{equation*}
 |\partial_w(\tau E)|=\tau^{1/3}|\partial_{\zeta_0}E|\gtrsim S
\end{equation*}
by Lemma~\ref{lem:reduced-phase}. The higher derivatives of~$\tau E$ in~$w$ are bounded, so
repeated integration by parts gives rapid decay in~$S$. For~$\zeta_0\ge cs^2/2$ we have~$w\ge
cS^2/2$ and use the exponential decay directly.

We next use a smooth dyadic partition on the intervals~$-\zeta_0\sim R\ge\tau^{-2/3}$. We
factor~$e^{-2i\tau(-\zeta_0)^{3/2}/3}$ out of~$1/A_-'(w)$. The phase is
now~$\tau(E-2(-\zeta_0)^{3/2}/3)$ and the remaining amplitude is of order~$-1/4$ in~$|w|$.
Before differentiation the integral over each interval is bounded by
\begin{equation*}
 C\tau^{2/3}R(\tau^{2/3}R)^{-1/4}=C(\tau^{2/3}R)^{3/4}\,.
\end{equation*}
For~$R\ll s^2$ or~$R\gg s^2$ we
have~$|\partial_{\zeta_0}E+\sqrt{-\zeta_0}|\sim\max\{|s|,\sqrt R\}$. As in
Lemma~\ref{sch:trace}, each integration by parts in~$\zeta_0/R$ divides the bound by
\begin{equation*}
 \tau R\max\{|s|,\sqrt R\}=(\tau^{2/3}R)\max\{S,(\tau^{2/3}R)^{1/2}\}\,.
\end{equation*}
By repeating the integration by parts we absorb the polynomial factors from differentiation
and sum over~$R$. The resulting bound is~$C_n(1+S)^{-n}$ for every~$n$. When~$S$ is bounded,
$|w|$ is bounded on the remaining intervals.

It remains to consider~$-\zeta_0\sim s^2$ for large~$S$. We put~$v=\zeta_0/s^2$ and divide
the phase by~$\tau|s|^3=S^3$. Its first two derivatives in~$v$ are
then~$c(M)\operatorname{sgn}(s)+\sqrt{-v}+O(|s|)$ and~$-1/(2\sqrt{-v})+O(|s|)$,
respectively. For~$s>0$ we again obtain rapid decay by integration by parts. For~$s<0$ the
unique critical point is nondegenerate and the critical value is zero by
Lemma~\ref{lem:reduced-phase}. The change of variables and the Airy amplitude give the
factor
\begin{equation*}
 \tau^{2/3}s^2(\tau^{2/3}s^2)^{-1/4}=(\tau |s|^3)^{1/2}\,,
\end{equation*}
which cancels~$(\tau|s|^3)^{-1/2}$ from stationary phase. We now differentiate the
expansion. The remainders in both the stationary phase formula and the Airy expansion
are~$O((\tau|s|^3)^{-1})$ even after any fixed number of applications
of~$D_\tau,\partial_M,s\partial_s$. For~$k=0$ both the critical point in~$v$ and the second
derivative of the normalized phase there depend smoothly on~$s$ and stay away from zero. The
leading coefficient thus has bounded derivatives in~$s$ up to~$s=0$. For~$k\ge1$ we
obtain~$O(h^{2/3})$ with the same derivatives~$D_\tau,\partial_M,s\partial_s$.

This proves the uniform bound and the decay in the shadow. To estimate the variation
for~$s<-h^{1/3}$ we write~$\partial_s=s^{-1}(s\partial_s)$ in the remainders and in the
terms with~$k\ge1$. We obtain
\begin{equation*}
 |D_\tau^p\partial_M^j\partial_s a^N_{Q_0}|
 \le C_{j,p}(1+h|s|^{-4}+h^{2/3}|s|^{-1})\,.
\end{equation*}
If~$S$ is bounded and~$s<-h^{1/3}$, we use~$\tau^{1/3}\lesssim h|s|^{-4}$ to get the same
bound. The last two terms have integral~$O(1+h^{2/3}|\log h|)$ over~$h^{1/3}<|s|<1$.
For~$s\ge-h^{1/3}$ the estimates above bound the same derivative
by~$C_{j,p}h^{-1/3}(1+|s|/h^{1/3})^{-2}$ uniformly in~$M$. Integration in~$s$
proves~\eqref{eq:N-var}.
\end{proof}

We return to~\eqref{neumann:layer} and write~$\Phi=|P-Q_0|+|P-Q|$ as in~\eqref{sch:far-int}.
After factoring out~$\tau e^{i\tau\Phi}/((1+a)(1+r))$, we obtain~$\omega(P,Q)\cdot\nu_P$
times
\begin{equation*}
 \frac{(1+a)(1+r)}{4\pi|P-Q_0|\,|P-Q|}
 \left(i-\frac1{\tau|Q-P|}\right)a^N_{Q_0}(\tau,P)\,.
\end{equation*}
All factors here except~$a^N_{Q_0}$ have uniformly bounded derivatives. We
include~$\chi_1(h\tau)(h\tau)^2$ from~\eqref{VB} and~\eqref{neumann:layer} in the amplitude.
By~\eqref{eq:N-var} and the decay in the shadow in Lemma~\ref{lem:N-trace}, we can apply
Lemma~\ref{lem:two-layers} for either sign of~$\Phi$. As in~\eqref{eq:far-end}, we obtain
\begin{equation*}
 C\frac{h^{-3}\min\{1,h(1+r)\}}{(1+a)(1+r)}\,\frac h{\sqrt t}
 \le \frac C{h(1+a)\sqrt t}\lesssim t^{-3/2}\,.
\end{equation*}

\subsection{Only the observation point close to the boundary}
We now take~$a\ge c_0$, $r<c_{\rm obs}(c_0)<c_0/4$, $t\ge h^2$ and~$t/h\sim1+a$. We
choose~$c_{\rm obs}$ small enough for both boundary conditions. For the free and transverse
waves the phases and the orders of the amplitudes are the same as in
Section~\ref{sch:mixed}. Near tangency we first compare the wave given by the first term
of~\eqref{neumann:coefficient} with the corresponding Dirichlet wave.

When we substitute this term in~$T_{A_-}$ we obtain~$L_*^{-1}$ times~\eqref{eq:correction}
with~$\Ai'/A_-'$ in place of~$\Ai/A_-$. Here~$L_*=|M_*-Q_0|\sim1+a$
and~$\Phi=\theta(Q,\xi)-\varphi(Z,\xi)+|Z-Q_0|$ as in~\eqref{eq:correction}.
For~$\zeta_0>-h^{2/3}$ we include the outgoing phase at~$Q$ in the exponential on the part
specified in Lemma~\ref{lem:N-shifts}. The Airy factors that remain in the amplitude are
bounded by~$C_n(1+h^{-2/3}|\zeta_0|)^{-n}$, also after any fixed number of angular
derivatives and one application of~$D_\tau$. For~$n>1$ the integral of this bound
against~$h^{-2/3}\,d\zeta_0$ is uniformly bounded.

For~$\zeta_0\le-h^{2/3}$ we differentiate the Airy connection formula.
At~$w=\tau^{2/3}\zeta_0$ this gives
\begin{equation*}
 \frac{\Ai'(w)}{A_-'(w)}=e^{-i\pi/3}+e^{i\pi/3}\frac{A_+'(w)}{A_-'(w)}\,.
\end{equation*}
The phases are the same as for Dirichlet data. Only the coefficient of the reflected wave
changes. We multiply it by
\begin{equation*}
 \mathcal R(w)=\frac{A_+'(w)A_-(w)}{A_-'(w)A_+(w)}\,.
\end{equation*}
We will also need the variation of this factor at~$Q_0$ in~\eqref{near:product}.

\begin{lemma}[The reflected coefficient]\label{lem:N-reflection}
For~$-\zeta_{\max}\le\zeta_0\le-h^{2/3}$, $b<h\tau<b^{-1}$ and every fixed integer~$p\ge0$, we have
\begin{equation*}
 |D_\tau^p \mathcal R(w)|\le C_p\,,\qquad
 |\partial_{\zeta_0}D_\tau^p \mathcal R(w)|\le C_p h|\zeta_0|^{-5/2}\,.
\end{equation*}
In~\eqref{near:product} the same estimates hold for~$\mathcal R(w')$,
where~$w'=(\tau')^{2/3}\zeta'_0$, provided~$|\delta|\le h^{-1/8}$ and we keep~$\delta$ fixed
when differentiating.
\end{lemma}
\begin{proof}
As~$w\to-\infty$, the Airy expansions give~$A_\pm'/A_\pm=\pm i\sqrt{-w}+O(|w|^{-1})$.
The~$k$-th derivative of the remainder is~$O(|w|^{-1-k})$. Dividing the two logarithmic
derivatives, we obtain
\begin{equation*}
 |\partial_w^k(\mathcal R(w)+1)|\le C_k|w|^{-3/2-k}\qquad(w\le-1)\,.
\end{equation*}
Since the denominator in~$\mathcal R$ has no real zeros, we can extend this estimate to any
compact subinterval of~$(-\infty,0)$.

Since~$\lambda'=\lambda+\delta$, we have
\begin{equation*}
 w'=(\tau\zeta_0-\delta_2)(\tau')^{-1/3}\,,\qquad \tau'=\tau+\delta_1\,.
\end{equation*}
Since~$h|\delta|/|\zeta_0|\lesssim h^{5/24}$, both~$w$ and~$w'$ are negative and have
modulus comparable to~$h^{-2/3}|\zeta_0|$. At fixed~$\delta$, their derivatives
under~$D_\tau^p$ are~$O(h^{-2/3}|\zeta_0|)$. One further derivative in~$\zeta_0$
gives~$O(h^{-2/3})$. The chain rule gives the stated bounds,
since~$h^{-2/3}(h^{-2/3}|\zeta_0|)^{-5/2}=h|\zeta_0|^{-5/2}$.
\end{proof}

Since~$h\int_{h^{2/3}}^{\zeta_{\max}}v^{-5/2}\,dv\le2/3$, the second estimate gives a
uniform bound on the variation of~$\mathcal R$, even after frequency differentiation. For
the first term of~\eqref{neumann:coefficient} we can therefore use the estimates of
Section~\ref{sch:mixed}, including the estimate for the remainder in stationary phase.

In the terms containing~$\mathcal P$ we keep~$\xi=\xi_0$, the variable in~$T_{A_-}$ at~$Q$,
and fix the differences~$u_j$. For~$\zeta_0\le-h^{2/3}$ the two factors~$1/A_-'$
in~\eqref{neumann:coefficient} give~$e^{-4i\tau(-\zeta_0)^{3/2}/3}$ when all the~$\xi_j$
coincide. We use this phase for all~$u_j$ and include the exponential of the phase
difference in the amplitude, as in Lemma~\ref{lem:N-shifts}. For~$\zeta_0>-h^{2/3}$ we use
the second part of that lemma.

For fixed~$\zeta_0$ we integrate in the coordinates~$(\beta,\gamma)$ of~$Z$ on the plane
in~\eqref{eq:incident-section} and in the angle~$\eta$. The phase in these three variables
is the one studied in Section~\ref{sch:mixed}, with the same contribution from the outgoing
wave at~$Q$. We factor out the exponential of the critical value. Stationary phase
gives~$O(h^{3/2})$ for the remaining integral and its first~$D_\tau$ derivative, apart from
the powers of~$h$ due to~$\mathcal P$. Indeed the required derivatives of the amplitude are
bounded by powers of~$1+U$, which we can integrate against the kernels
in~\eqref{eq:spatial-P}. Away from the critical point we factor out~$e^{i\tau L_*}$ and
integrate by parts as many times as needed, since the phase at unit frequency differs
from~$L_*$ by a bounded quantity.

A single factor~$\mathcal P$ gives the remaining power of~$h$ needed in~\eqref{eq:correction},
\begin{equation*}
 h^{-13/6}h^{3/2}h^{2/3}=1\,.
\end{equation*}
We apply~\eqref{eq:sch-radial} before taking absolute values in~$\zeta_0$ and the~$u_j$. The
interval of integration in~$\zeta_0$ has bounded length. With the factor~$1/L_*$ and the
measure in~\eqref{VB} we obtain~$Ch^{-2}L_*^{-1}h/\sqrt t\lesssim t^{-3/2}$ since~$t/h\sim
L_*$. The remainder in Lemma~\ref{lem:N-outgoing} satisfies the same bound.

\subsection{Both points close to the boundary}
We now assume~$r\le a\le\rho$ and~$h^2\le t<ht_*$. We prove the analogue of
Lemma~\ref{lem:near-sch-sum} for Neumann data. In~\eqref{near:composition-at-T0} we
replace~$\Delta_D$ by~$\Delta_N$, keeping the cutoffs~$\chi,\widetilde\chi$ and the
function~$g_{h,t}$ defined with~$\chi_1$. The charts, time cutoffs and transverse estimates
of Section~\ref{sch:near} still apply. Near tangency we first show that the coefficient of
the incident wave is the same as for the free wave.

\begin{lemma}[The incident coefficient]\label{lem:N-incident}
We work near tangency in one of the charts of Section~\ref{sch:near}. The data~$f$ are
supported in a compact subset of the chart for~$Z$ in~$\{x>d\}$, with~$d>0$. For the term
with~$e^{-iS\tau}$ in twice the Neumann cosine, the coefficient~$\widehat F$
in~\eqref{neumann:coefficient} before translation by~$T_0$ is
\begin{equation*}
 \widehat F(\tau,\xi)=\tau^{5/6}\widehat{Kf}(\lambda)\,,\qquad
 \lambda=(\tau,-\tau\zeta_0,\tau\eta)\,,
\end{equation*}
where~$K$ gives the incident coefficient in~\eqref{near:incident}. On the smaller chart the
remainder has a kernel smooth jointly in the wave time~$S$, the observation point and~$Z$.
\end{lemma}
\begin{proof}
We extend~$f$ by zero to~$\R^3$. For wave times~$S\ge0$ we set
\begin{equation*}
 w_{\rm sc}(S)=\cos(S\sqrt{-\Delta_N})f-
       \left.\cos(S\sqrt{-\Delta_{\R^3}})f\right|_\Omega\,.
\end{equation*}
By finite propagation~$w_{\rm sc}$ vanishes for~$0\le S<d$. We can therefore extend it by
zero to negative times. It solves the homogeneous wave equation on~$\R\times\Omega$ with no
source at~$S=0$.

We will take~$f=\delta_Z$. We first justify the boundary traces for~$f\in H^{-k}(\R^3)$ with
the indicated support, for every integer~$k\ge0$. Since this support stays away from the
boundary, interior elliptic regularity and duality imply that~$f$ belongs to the spectral
Sobolev space of order~$-k$ for the Neumann Laplacian. For either Laplacian we choose an
integer~$m_0$ with~$2m_0-k\ge2$ and write
\begin{equation*}
 \cos(S\sqrt{-\Delta})f
 =(1-\partial_S^2)^{m_0}\cos(S\sqrt{-\Delta})(1-\Delta)^{-m_0}f\,.
\end{equation*}
Before differentiation in~$S$ the wave on the right belongs to~$H^2$ in space. We first take
its trace and its normal derivative at the boundary, then differentiate in~$S$ in the sense
of distributions. We can approximate~$f$ by smooth data supported in~$\{x>d\}$, so the same
interval of vanishing applies to every approximation.

We write~$g=w_{\rm sc}|_{\partial\Omega}$ and denote by~$E_+$ the forward Dirichlet Poisson
parametrix. By~\cite[Proposition~7.3.2]{meta87} we have~$w_{\rm sc}=E_+g$ up to a smooth
function. Along the tangent line the second derivative of the height is positive at the
point of tangency. By~\cite[Proposition~8.1.12 and (8.1.16)]{meta87} we can therefore
invert~$\mathcal N_+g=\partial_\nu(E_+g)|_{\partial\Omega}$ locally near this point and
direction. The normal derivative of the free wave vanishes at the boundary for~$|S|<d$. The
Neumann condition now gives, on the smaller chart,
\begin{equation*}
 w_{\rm sc}=-E_+\mathcal N_+^{-1}\left(\ind_{\{S\ge0\}}
   \left.\partial_\nu\cos(S\sqrt{-\Delta_{\R^3}})f\right|_{\partial\Omega}\right)
   \pmod{C^\infty}\,.
\end{equation*}

We multiply~$g$ and the prescribed normal derivative by a smooth compactly supported function of~$S$ equal to one on a neighbourhood of~$[0,3T_0/2]$. By uniqueness for the forward problem this leaves the wave unchanged for~$0\le S\le 3T_0/2$.
For~$T_0/2\le S\le 3T_0/2$, a ray reaching a point of height at most~$\rho$ after tangency has travelled a distance~$O(\sqrt\rho)$ since contact, by the geometric bound in Section~\ref{sch:near}. The same bound holds for a nearby reflected ray since its normal velocity at the boundary is nonnegative. By strict convexity it cannot meet the boundary again. We take~$\rho$ small enough that all these contacts occur at positive times.
By~\cite[(7.4.1)]{meta87}, only the boundary values near these times, points and directions can contribute a singularity on the smaller chart. The same holds for~$\mathcal N_+^{-1}$ by its microlocality. We may thus extend the free wave in time by its full Fourier representation. This changes the boundary data only away from the contacts in question and hence changes the wave by a smooth function there.

We now identify the outgoing wave. In the part of twice the free cosine with phase~$-S\tau$, the measures in~\eqref{near:incident} and in~$T_{\Ai}$ give
\begin{equation*}
 \tau^{7/6}\widehat F(\tau,\xi)=\tau^2\widehat{Kf}(\lambda)\,,
 \qquad d\lambda=\tau^2\,d\tau\,d\xi\,.
\end{equation*}
Here the subscript in~$E_+$ refers to forward propagation in time. With the time factor~$e^{-iS\tau}$ the outgoing Airy function is~$A_-$ in our notation. Indeed the normal derivative of~$\theta+2(-\zeta)^{3/2}/3$ at~$x=0$ is~$m\sqrt{-\zeta_0}>0$ for~$\zeta_0<0$.
For this~$\widehat F$ we define~$\widehat F_{\rm out}$ by~\eqref{neumann:coefficient}. The factor~$\tau^{5/6}$ commutes with all the operators in that formula. By~\cite[(7.1.8), (7.1.8A)--(7.1.8B)]{meta87}, the outgoing wave~$T_{A_-}\widehat F_{\rm out}$ is the Poisson extension by~$E_+$ of its trace~$J(A_-\widehat F_{\rm out})$, up to a smooth function. Here we understand both sides after integration against~$e^{-iS\tau}\,d\tau$ with the same Fourier normalization. By~\cite[(8.1.5)--(8.1.11)]{meta87} its normal derivative has coefficient
\begin{equation*}
 J_0(A_-\widehat F_{\rm out})+J_1(A_-'\widehat F_{\rm out})\,.
\end{equation*}
Adding the normal derivative of the free wave gives the two terms estimated in Lemma~\ref{lem:N-outgoing} for the sum through order~$n$. Indeed the phase in the kernel of~$K$ is~$-\varphi(Z,\lambda)=-\tau\varphi(Z,\xi)$ with the notation of Sections~\ref{sec:construction} and~\ref{sch:near}, and~$Z$ lies near the point of the incoming tangent line in this chart. Along this line~$\partial_\xi\varphi$ is constant. Thus the same cutoff~$C$ and the same integrations by parts apply to~$(I-C)B_n$. They also justify the use of~$J^{-1}J$ in the Poisson formula. Indeed, for the finite sum we have~$A_-\widehat F_{\rm out}=B_n-\Ai\widehat F$. In~$(I-C)\Ai\widehat F$ the two Airy phases for~$\zeta_0<0$ change the derivative in~$\zeta_0$ by at most~$\sqrt{|\zeta_0|}$, so the lower bound used in Lemma~\ref{lem:N-outgoing} still holds. The quotient~$A_-(\tau^{2/3}\zeta)/A_-(\tau^{2/3}\zeta_0)$ and its fixed derivatives grow at most polynomially since~$\zeta\le\zeta_0$. The additional powers of~$\tau$ from the amplitude of~$K$ and its derivatives are fixed at each order. We estimate the tail of the series below. The sum therefore has smooth normal derivative, and the local inverse of~$\mathcal N_+$ identifies the outgoing term with the expression for~$w_{\rm sc}$ above, after we take twice its component with time dependence~$e^{-iS\tau}$, $\tau>0$.

To prove smoothness in~$Z$ we restrict to~$|\zeta_0|\le d\inf m/2$, with~$m$ as
in~\eqref{near:eik}. Since~$x(Z)>d$, we have~$-\zeta(Z,\xi)\ge d\inf m/2$. Thus the kernel
defining~$\widehat{Kf}$ in~\eqref{near:incident} has a smooth phase and a symbol of
order~$1/6$. We differentiate this kernel up to~$k$ times in~$Z$ and obtain by duality
\begin{equation*}
 |\widehat{Kf}(\lambda)|\le C_k\tau^{k+1/6}\|f\|_{H^{-k}(\R^3)}
 \qquad(\tau\ge1)\,.
\end{equation*}
After~$j$ derivatives in time and space, the Airy quotients of
Section~\ref{sec:neumann-sch-high} and the differentiated exponentials are bounded
by~$C_j\tau^{N_j}$ for some fixed~$N_j$. For the remainder of the Neumann series we use
Lemma~\ref{lem:N-inverses} and apply Cauchy--Schwarz in~$\xi$ on the compact support of the
amplitude. This bounds the integrand in~$\tau$ by
\begin{equation*}
 C_{j,k,n}\tau^{2+k+1/6+N_j-2n/3}\|f\|_{H^{-k}(\R^3)}\,.
\end{equation*}
For~$n$ large this is integrable. The first~$n$ terms grow at most polynomially in~$\tau$.
Integrating against a smooth test function of~$S$ therefore gives continuous dependence
on~$f$ in the sense of distributions.

We fix a compact subset of the chart in~$\{x>d\}$ whose interior contains the points~$Z$ under consideration. For data supported in this compact set, the difference between the wave and its representation is smooth. Its continuity in distributions gives a closed graph from this closed subspace of~$H^{-k}$ to~$C^\infty$ on the smaller chart, with the seminorms on compact sets up to the boundary. The closed graph theorem therefore gives continuity in all these seminorms.
For~$k>j+3/2$, Fourier inversion shows
that~$Z\mapsto\delta_Z$ is~$C^j$ with values in~$H^{-k}(\R^3)$. Taking~$f=\delta_Z$ proves
joint smoothness. The time localization of Section~\ref{sch:near} then gives rapid decay.
\end{proof}

Since~$\chi$ is supported in positive frequencies, we have
\begin{equation*}
 2\chi(ih\partial_S)\cos(S\sqrt{-\Delta_N})
 =\chi(h\sqrt{-\Delta_N})e^{-iS\sqrt{-\Delta_N}}\,,
\end{equation*}
and the same identity holds for~$\widetilde\chi$. In the two factors
of~\eqref{near:composition-at-T0} we keep the variables in~$\widehat F$, namely~$\xi$ at~$Q$
and~$\xi'$ at~$Q_0$. We replace the other variables in~\eqref{neumann:coefficient} by the
differences~$u_j$ and~$u'_j$, respectively. We conjugate the factor at~$Q_0$ and integrate
in~$Z$. By Lemma~\ref{lem:N-incident} this gives the same
function~$\tau^{1/3}q(\lambda,\lambda')$ as in~\eqref{near:product}. Since~$\mathcal P$ acts
at fixed frequency, the factor~$e^{iT_0(\tau'-\tau)}$ in~$q$ and the
identity~\eqref{eq:time-factor} are unchanged. We subtract the free product with the same
cutoffs. The order of subtraction is reversed in Stone's formula, but the absolute value is
unchanged.

Before removing the fixed time cutoff we estimate the remainders in the two Neumann series.
For terms containing~$\mathcal P$ we use the bounded quotients of Section~\ref{sec:neumann-sch-high} at each point. For the leading reflected term we estimate the product
\begin{equation*}
 \tau^{-j/3} A_-^{(j)}(\tau^{2/3}\zeta(X,\xi))\,
 \frac{\Ai'(\tau^{2/3}\zeta_0)}{A_-'(\tau^{2/3}\zeta_0)}\,,\qquad j=0,1\,.
\end{equation*}
It is uniformly bounded. For~$\zeta_0\le0$ this follows from the oscillatory Airy bounds and~$|\zeta(X,\xi)|\lesssim1$. For~$\zeta_0>0$ the quotient decreases as~$O(e^{-4\tau\zeta_0^{3/2}/3})$, while~$\zeta(X,\xi)\le\zeta_0$ bounds the exponential growth of the first factor by~$e^{2\tau\zeta_0^{3/2}/3}$. The free Airy factors are bounded as well.
These bounds give~$L^2(d\lambda)$ norms at most~$Ch^{-3/2}$ since the support has
volume~$O(h^{-3})$. By~\eqref{near:q}, the integral of~$|\tau^{1/3}q|$ in either~$\lambda$
or~$\lambda'$ is at most~$Ch^{-1/3}$. Thus the operator with this kernel has
norm~$O(h^{-1/3})$ on~$L^2(d\lambda)$. Since~$d\lambda=\tau^2\,d\tau\,d\xi$, the estimate in
Lemma~\ref{lem:N-inverses} at each~$\tau$ holds on this space as well. If at least one of
the two factors contains a remainder, we obtain the bound
\begin{equation*}
 C_n h^{2n/3}(h^{-3/2})^2h^{-1/3}=C_n h^{2n/3-10/3}\,.
\end{equation*}
Since~$|g_{h,t}|\le C/h$ and the time interval is fixed, integration in~$T$
gives~$O_n(h^{2n/3-13/3})$. We can thus obtain any prescribed power of~$h$ by taking~$n$
large enough. For the finite sums, the polynomial bounds suffice to remove the time cutoff
as in Section~\ref{sch:near}.

\begin{lemma}[The Neumann kernel at short times]\label{lem:N-near}
For~$r\le a\le\rho$ and~$h^2\le t<ht_*$, the difference between the Neumann and free kernels
localized by~$\chi_1$ at frequency~$1/h$ is bounded by~$Ct^{-3/2}$. If~$t/h$ lies outside a
fixed interval of positive multiples of~$a+r+|Q-Q_0|$, this difference is bounded
by~$Ch^{-3}(h^2/t)^2$.
\end{lemma}
\begin{proof}
If~$4t/(bh)<T_\partial$, the second estimate follows from finite propagation and
Lemma~\ref{lem:sch-wave-time}. Otherwise~$Q$ and~$Q_0$ lie in the same chart and
satisfy~\eqref{eq:sch-close-scales}. We write~$\ell=|y-y_0|$ for the distance between their
projections in boundary coordinates and use the small constant~$\gamma>0$ chosen in
Section~\ref{sch:near}.

\emph{The transition region.}
At each point we replace~$\Ai/A_-$ by~$\Ai'/A_-'$ in both brackets of~\eqref{eq:profile} to
obtain the term without~$\mathcal P$. For~$\zeta_0\ge-2h^{2/3}$ we first subtract the free
product. Each remaining product contains a wave of the form~$T_{A_-}\widehat F_{\rm out}$ at
one or both points. For this wave Lemma~\ref{lem:N-shifts} gives rapid decay
in~$h^{-2/3}|\zeta_0|$, including the terms with~$\mathcal P$.

If the wave at the other point is free, the Airy expansions give the
bound~$C(1+x/h^{2/3})^{-1/4}$ for~$x\gg h^{2/3}+|\zeta_0|$. At smaller heights we obtain the
same bound times a power of~$1+h^{-2/3}|\zeta_0|$, which we absorb using the decay at the
first point. With respect to~$h^{-2/3}\,d\zeta_0$ the two bounds give
\begin{equation*}
 \tau^{1/3}h^{2/3}
 (1+r/h^{2/3})^{-1/4}(1+a/h^{2/3})^{-1/4}
 \lesssim\frac{h^{2/3}}{((h^{2/3}+r)(h^{2/3}+a))^{1/4}}\,.
\end{equation*}
We integrate in~$u_j,u'_j,\delta$ and obtain~\eqref{eq:sch-transition}. The estimate holds
after angular differentiation, after applying~$h^{2/3}\partial_{\zeta_0}$ any fixed number
of times and after up to two applications of~$D_\tau$. We can therefore use the transition
estimates of Section~\ref{sch:near} with the same phases.

\emph{The oscillatory region.}
For~$\zeta_0\le-h^{2/3}$ we write~$w_X=\tau^{2/3}\zeta(X,\xi)$ and~$w=\tau^{2/3}\zeta_0$. In
the term without~$\mathcal P$ the Airy connection formula cancels the outgoing part
of~$\Ai(w_X)$ in the first bracket. We obtain
\begin{equation*}
 e^{i\pi/3}\left[A_+(w_X)-\frac{A_+'(w)}{A_-'(w)}A_-(w_X)\right]\,.
\end{equation*}
We differentiate in~$w_X$ at fixed~$w$ to obtain the second bracket. The coefficient of the
reflected wave is the Dirichlet coefficient multiplied by~$\mathcal R(w)$ at~$Q$ and
by~$\overline{\mathcal R(w')}$ at~$Q_0$, where~$w'=(\tau')^{2/3}\zeta'_0$. Since~$w'$
depends on~$\delta$, we apply Lemma~\ref{lem:N-reflection} before integrating in~$\delta$.
In the proof of Lemma~\ref{lem:near-variation}, a derivative in~$\zeta_0$ of either factor
gives the integrable bound~$Ch|\zeta_0|^{-5/2}$. By~\eqref{near:q} we can integrate every
power of~$1+|\delta|$ against~$|q|$. We thus obtain~\eqref{eq:variation} for the coefficient
of the product after integration in~$\delta$. The phases and the free product are unchanged.

We next consider the terms containing~$\mathcal P$ at~$X$. In each quotient~$A_-/A_-'$ the
Airy phases cancel. The two factors~$1/A_-'$ outside these quotients
in~\eqref{neumann:coefficient} each contribute~$-2(-\zeta_0)^{3/2}/3$ to the phase at unit
frequency when all the~$\xi_j$ coincide. For the outgoing wave we thus have
\begin{equation*}
 \theta(X,\xi)+\tfrac23(-\zeta(X,\xi))^{3/2}-\tfrac43(-\zeta_0)^{3/2}
 =\theta(X,\xi)-\tfrac23(-\zeta_0)^{3/2}+L(X,\xi)\,,
\end{equation*}
where~$L(X,\xi)$ is the difference of the two Airy phases for Dirichlet data
in~\eqref{common:actions}. For the incoming wave we have~$-L(X,\xi)$ in place of~$L(X,\xi)$.
By Lemma~\ref{lem:N-shifts} we can evaluate the phases at the same~$(\tau,\xi)$ at both
points and include the exponentials of the differences in the amplitude. The
term~$-2(-\zeta_0)^{3/2}/3$ then cancels because we conjugate the wave at~$Q_0$.

As in Section~\ref{sch:near}, the Airy functions at~$Q$ and~$Q_0$ give the
weight~$W(\zeta_0)=((r-\zeta_0)(a-\zeta_0))^{-1/4}\le|\zeta_0|^{-1/2}$. After we factor out
the exponential, each~$1/A_-'$ contributes~$O((\tau^{2/3}|\zeta_0|)^{-1/4})$. With one
factor~$\mathcal P$ we thus obtain, after integration in~$u_j,u'_j,\delta$, an amplitude
bounded by a constant times
\begin{equation*}
 h^{2/3}(\tau^{2/3}|\zeta_0|)^{-1/2}W(\zeta_0)\lesssim h/|\zeta_0|\,.
\end{equation*}
By Lemma~\ref{lem:N-shifts} the same bound holds after any fixed number of angular
derivatives and up to two frequency derivatives. Integration from~$-\zeta_{\max}$
to~$-h^{2/3}$ gives~$O(h(1+|\log h|))$.

\emph{The case~$\ell\ge\gamma t/h$.}
In the transition region and for the terms without~$\mathcal P$, we
obtain~$Ch^{-3}(h/\ell)(h/\sqrt t)$ by the angular estimates in Section~\ref{sch:near} and
Lemma~\ref{lem:near-normal}. For the other terms it suffices to use the oscillation
in~$\eta$ at fixed~$\zeta_0$. If~$\ell\le h$ we integrate in~$\eta$ in absolute value.
Otherwise, near the two directions~$\pm(y-y_0)/\ell$, the spatial phase
satisfies~$|\partial_\eta^2\Phi|\gtrsim\ell$ and we apply~\eqref{eq:joint} in~$\eta$. Away
from these directions we have~$|\partial_\eta\Phi|\gtrsim\ell$ and integrate by parts once.
Apart from the factor~$h/\sqrt t$ in~\eqref{eq:sch-radial}, we obtain
\begin{equation*}
 Ch(1+|\log h|)\min\{1,(h/\ell)^{1/2}\}\lesssim h/\ell\lesssim h^2/t\,,
\end{equation*}
since~$\ell$ and~$\sqrt h(1+|\log h|)$ are bounded. Multiplying by~$h^{-3}h/\sqrt t$
gives~\eqref{eq:target}.

\emph{The case~$\ell<\gamma t/h$.}
In the transition region, the part with~$|\zeta_0|>h^{2/3-1/10}$ is~$O(h^\infty)$
by~\eqref{eq:sch-transition}. On the remaining support we have~$|\Phi|\le
C(\ell+a^2+a^{3/2})$, as in Lemma~\ref{lem:near-small}.  In
the oscillatory region the cancellation above gives~\eqref{eq:small-action} for every
Neumann term. The free terms with equal signs satisfy the same
bound~$|\Phi|\lesssim\ell+a^2+a\sqrt{a-\zeta_0}$, since we can subtract~$2|\zeta_0|^{3/2}/3$
at both points.

By~\eqref{eq:sch-close-scales} we have~$a\lesssim t/h$. We first choose~$\gamma$ small, then
take~$\rho$ and the chart small enough to have~$|\Phi|\le bt/(2h)$ in both regions. The
bounds for the amplitudes and their first two frequency derivatives are uniformly integrable
in~$\zeta_0$. We therefore obtain~$Ch^{-3}(h^2/t)^2$ from~\eqref{eq:radial-twice}.

For the free terms with opposite signs the phase contains the additional
term~$\pm4|\zeta_0|^{3/2}/3$. We split the integral at~$|\zeta_0|^{3/2}\sim t/h$ and
integrate by parts twice in~$\tau$ or~$\zeta_0$ as in Lemma~\ref{lem:near-small}. We then
add back the localized free products and subtract the full free kernel.
Lemma~\ref{lem:near-transverse} gives the bounds for these terms and for the transverse
waves.

If~$t/h$ is a sufficiently large multiple of~$a+r+|Q-Q_0|$, then~$\ell<\gamma t/h$ and each
vector in the transverse estimates has length at most~$|Q-Q_0|+2(a+r)$. We thus obtain the
second estimate for every term. For sufficiently small multiples, \eqref{eq:first-time}
gives~$4t/(bh)<T_\partial$, the case treated at the beginning of the proof. Finally,
$h^{-3}(h^2/t)^2=t^{-3/2}h/\sqrt t\le t^{-3/2}$ since~$t\ge h^2$.
\end{proof}

\subsection{Conclusion for Neumann}
As in Section~\ref{sect3DH}, we choose~$\rho$, then~$c_{\rm obs}(\rho)<\rho/4$ and
finally~$j_0$. For~$a\ge\rho$ the remaining frequencies satisfy~$t/h\sim1+a$. If~$r\ge
c_{\rm obs}(\rho)$ we use the estimate for two points away from the boundary
with~$c_0=c_{\rm obs}(\rho)$. Otherwise we use the estimate for~$Q$ near the boundary
with~$c_0=\rho$.

For~$a<\rho$ and~$t\ge h^2$ we distinguish two cases. If~$t<ht_*$, Lemma~\ref{lem:N-near}
gives~$Ct^{-3/2}$ for~$t/h\sim a+r+|Q-Q_0|$. If~$t/h\ge t_*$, we use the large time estimate
of Section~\ref{sch:near}. In this case we need the bound~$Ct^{-3/2}$ only for the free
kernel and only when~$t/h\sim|Q-Q_0|$.

Each of the three conditions~$t/h\sim1+a$, $t/h\sim a+r+|Q-Q_0|$ and~$t/h\sim|Q-Q_0|$ holds
for only a bounded number of dyadic indices. We sum the other contributions
by~\eqref{eq:sch-sum} and~\eqref{eq:late-sum}. In particular the second estimate of
Lemma~\ref{lem:N-near} is summable since~$\sum_{h_j\le\sqrt t}h_j/\sqrt t\lesssim1$.

We have thus bounded the sum of the absolute values of the dyadic differences by~$Ct^{-3/2}$
uniformly in~$Q,Q_0$. We add the free high frequency kernel. As in Section~\ref{sect3DH},
convergence on test functions and the spectral theorem identify the sum with the kernel
in~\eqref{eq:neumann-sch-high}. Together with~\eqref{eq:neumann-bounded-frequencies} and
conjugation for~$t<0$, this proves Theorem~\ref{thmdisp3D} for Neumann data.

\section{Failure of the classical Strichartz estimates}\label{sec:packet}

\subsection{The obstacle in Example~\ref{ex:plane}}\label{sec:plane}
We construct a strictly star-shaped obstacle whose exterior lies locally inside a circle along a short boundary arc. Strict star-shapedness gives escape of the rays, while the arc supports a packet concentrated near the boundary.

\paragraph{\textit{Construction of the arc.}}
We parametrize the boundary by arclength~$s$, starting at~$(1,0)$ with tangent~$(0,1)$. We prescribe its signed curvature~$K$ relative to the normal pointing into~$\Omega$. With this convention the unit circle centred at the origin has~$K=-1$.

We fix~$\delta>0$ sufficiently small. On~$[-\pi/2,\pi/2]$ we take a smooth even function~$\chi$ equal to one for~$|s|\le\delta$, with~$\chi'(s)<0$ for~$\delta<s<2\delta$, and zero for~$|s|\ge2\delta$. We extend it by~$\pi$-periodicity and set
\begin{equation*}
 K(s)=-c+(1+c)\chi(s)\,,\qquad
 c=\frac{\pi+\int_0^\pi\chi(s)\,ds}{\pi-\int_0^\pi\chi(s)\,ds}\,.
\end{equation*}
Then~$\int_0^\pi K(s)\,ds=-\pi$. Writing~$\beta(s)=\int_0^s K(v)\,dv$, we recover the boundary from its unit tangent,
\begin{equation*}
 \gamma(s)=(1,0)+\int_0^s(\sin\beta(v),\cos\beta(v))\,dv\,.
\end{equation*}
As~$\beta(s+\pi)=\beta(s)-\pi$, the tangent changes sign after arclength~$\pi$. Hence~$\gamma(s+\pi)+\gamma(s)=\gamma(0)+\gamma(\pi)$. The curve closes at~$2\pi$ and is symmetric about the midpoint of~$\gamma(0)$ and~$\gamma(\pi)$. Since~$c=1+O(\delta)$, we have~$\int_0^{2\pi}|K+1|\,ds=O(\delta)$. Integrating once for the angle and once for the curve shows that~$\gamma$ is~$O(\delta)$-close in~$C^1$ to~$(\cos s,\sin s)$. In particular~$\det(\gamma,\gamma')=1+O(\delta)$, so for small~$\delta$ its polar angle has positive derivative~$\det(\gamma,\gamma')/|\gamma|^2$. The straight homotopy to the unit circle avoids the origin, hence the angle winds once. Thus~$\gamma$ bounds a smooth strictly star-shaped obstacle.

\begin{figure}[htbp]
\centering
\begin{tikzpicture}[font=\small, line cap=round, line join=round]
\begin{scope}[x=1.94cm,y=1.94cm]
\path[fill=black!20,draw=black!80,line width=.65pt] plot coordinates {
(1.00000,0.00000) (1.00077,0.03926) (1.00308,0.07846) (1.00693,0.11754) (1.01231,0.15643)
(1.01921,0.19509) (1.02760,0.23345) (1.03688,0.27161) (1.04566,0.30988) (1.05267,0.34852)
(1.05753,0.38748) (1.06022,0.42665) (1.06073,0.46592) (1.05906,0.50514) (1.05521,0.54422)
(1.04920,0.58302) (1.04104,0.62143) (1.03077,0.65933) (1.01840,0.69659) (1.00398,0.73311)
(0.98756,0.76878) (0.96918,0.80348) (0.94890,0.83710) (0.92678,0.86954) (0.90290,0.90071)
(0.87732,0.93050) (0.85013,0.95883) (0.82141,0.98560) (0.79124,1.01073) (0.75972,1.03415)
(0.72696,1.05578) (0.69304,1.07556) (0.65807,1.09343) (0.62217,1.10932) (0.58544,1.12320)
(0.54799,1.13502) (0.50995,1.14473) (0.47142,1.15232) (0.43254,1.15776) (0.39341,1.16103)
(0.35416,1.16212) (0.31491,1.16103) (0.27578,1.15776) (0.23690,1.15232) (0.19837,1.14473)
(0.16033,1.13502) (0.12288,1.12320) (0.08615,1.10932) (0.05025,1.09343) (0.01528,1.07556)
(-0.01864,1.05578) (-0.05140,1.03415) (-0.08292,1.01073) (-0.11309,0.98560) (-0.14181,0.95883)
(-0.16900,0.93050) (-0.19458,0.90071) (-0.21846,0.86954) (-0.24058,0.83710) (-0.26086,0.80348)
(-0.27924,0.76878) (-0.29566,0.73311) (-0.31008,0.69659) (-0.32245,0.65933) (-0.33272,0.62143)
(-0.34088,0.58302) (-0.34689,0.54422) (-0.35074,0.50514) (-0.35241,0.46592) (-0.35190,0.42665)
(-0.34921,0.38748) (-0.34435,0.34852) (-0.33734,0.30988) (-0.32856,0.27161) (-0.31928,0.23345)
(-0.31089,0.19509) (-0.30399,0.15643) (-0.29861,0.11754) (-0.29476,0.07846) (-0.29245,0.03926)
(-0.29168,-0.00000) (-0.29245,-0.03926) (-0.29476,-0.07846) (-0.29861,-0.11754) (-0.30399,-0.15643)
(-0.31089,-0.19509) (-0.31928,-0.23345) (-0.32856,-0.27161) (-0.33734,-0.30988) (-0.34435,-0.34852)
(-0.34921,-0.38748) (-0.35190,-0.42665) (-0.35241,-0.46592) (-0.35074,-0.50514) (-0.34689,-0.54422)
(-0.34088,-0.58302) (-0.33272,-0.62143) (-0.32245,-0.65933) (-0.31008,-0.69659) (-0.29566,-0.73311)
(-0.27924,-0.76878) (-0.26086,-0.80348) (-0.24058,-0.83710) (-0.21846,-0.86954) (-0.19458,-0.90071)
(-0.16900,-0.93050) (-0.14181,-0.95883) (-0.11309,-0.98560) (-0.08292,-1.01073) (-0.05140,-1.03415)
(-0.01864,-1.05578) (0.01528,-1.07556) (0.05025,-1.09343) (0.08615,-1.10932) (0.12288,-1.12320)
(0.16033,-1.13502) (0.19837,-1.14473) (0.23690,-1.15232) (0.27578,-1.15776) (0.31491,-1.16103)
(0.35416,-1.16212) (0.39341,-1.16103) (0.43254,-1.15776) (0.47142,-1.15232) (0.50995,-1.14473)
(0.54799,-1.13502) (0.58544,-1.12320) (0.62217,-1.10932) (0.65807,-1.09343) (0.69304,-1.07556)
(0.72696,-1.05578) (0.75972,-1.03415) (0.79124,-1.01073) (0.82141,-0.98560) (0.85013,-0.95883)
(0.87732,-0.93050) (0.90290,-0.90071) (0.92678,-0.86954) (0.94890,-0.83710) (0.96918,-0.80348)
(0.98756,-0.76878) (1.00398,-0.73311) (1.01840,-0.69659) (1.03077,-0.65933) (1.04104,-0.62143)
(1.04920,-0.58302) (1.05521,-0.54422) (1.05906,-0.50514) (1.06073,-0.46592) (1.06022,-0.42665)
(1.05753,-0.38748) (1.05267,-0.34852) (1.04566,-0.30988) (1.03688,-0.27161) (1.02760,-0.23345)
(1.01921,-0.19509) (1.01231,-0.15643) (1.00693,-0.11754) (1.00308,-0.07846) (1.00077,-0.03926)
} -- cycle;
\draw[teal!65!black, line width=2pt] plot[domain=-10.31324:10.31324,samples=20] ({2-cos(\x)},{sin(\x)});
\fill (0,0) circle[radius=.025] node[below left] {$O$};
\node at (0,.58) {$\Theta$};
\node at (-1.05,1.05) {$\Omega$};
\draw[black!65,thin,dashed] (.87,-.33) rectangle (1.14,.33);
\end{scope}
\begin{scope}[shift={(4.15cm,0)},x=4.2cm,y=4.2cm]
\path[fill=black!20] plot[domain=-10.31324:10.31324,samples=35] ({1-cos(\x)},{sin(\x)})
 -- (-.25,.17903) -- (-.25,-.17903) -- cycle;
\draw[dashed,thin,black!55] plot[domain=-26:-10.31324,samples=20] ({1-cos(\x)},{sin(\x)});
\draw[dashed,thin,black!55] plot[domain=10.31324:26,samples=20] ({1-cos(\x)},{sin(\x)});
\draw[teal!65!black,line width=1.6pt]
 plot[domain=-10.31324:10.31324,samples=30] ({1-cos(\x)},{sin(\x)});
\draw[densely dotted,black!65] (.45,0) -- (1,0);
\draw[->,semithick] (0,0) -- (.45,0) node[above] {$\nu(p)$};
\fill (0,0) circle[radius=.009] node[below left,inner sep=2pt] {$p$};
\fill (1,0) circle[radius=.009] node[below,inner sep=3pt] {$(2,0)$};
\node at (-.14,.103) {$\Theta$};
\node at (.68,.23) {$\Omega$};
\end{scope}
\end{tikzpicture}
\caption{A sketch of the obstacle in Example~\ref{ex:plane}, with origin~$O$.
The highlighted arc at~$p=(1,0)$ and the opposite arc are exchanged by central symmetry.
In the enlargement on the right, the dashes continue the unit circle centred at~$(2,0)$.}
\label{fig:plane}
\end{figure}
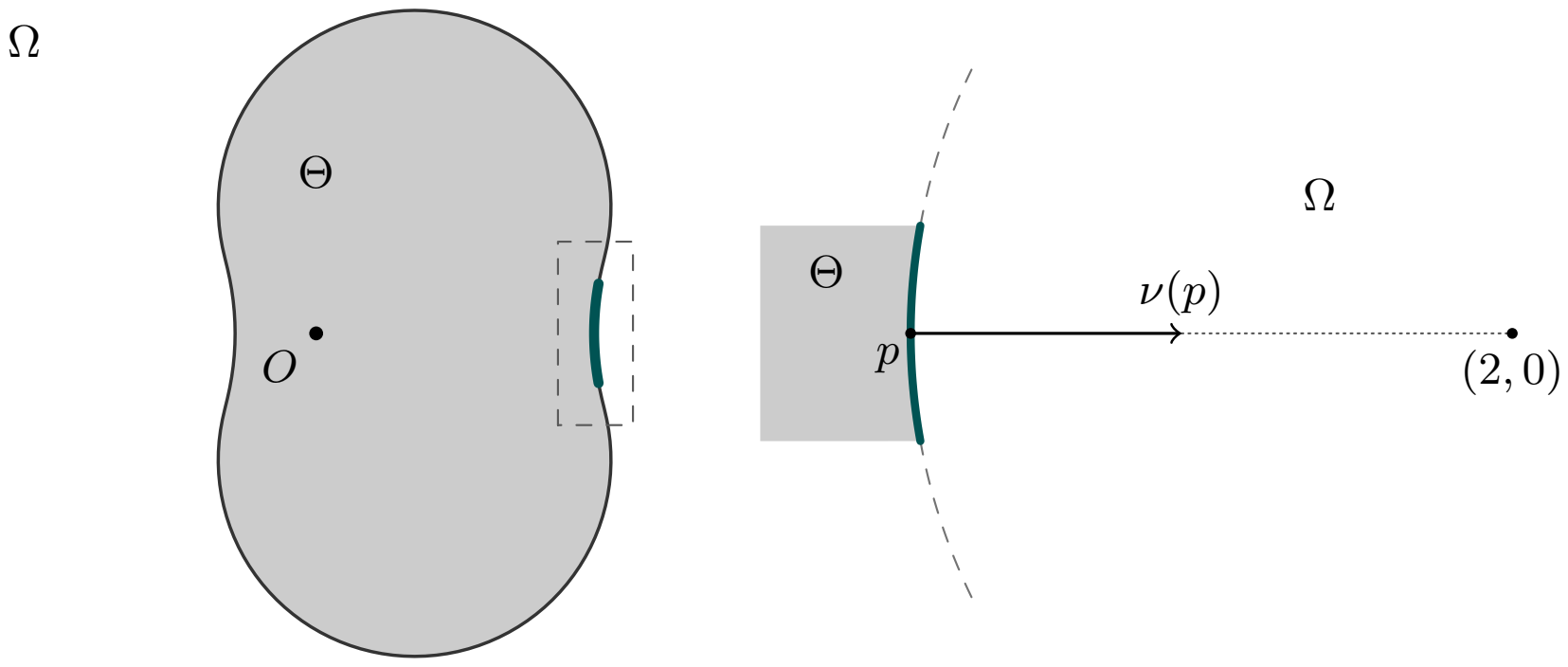

The unit normal pointing into~$\Omega$ is~$\nu=(\cos\beta,-\sin\beta)$ and~$\gamma''=K\nu$. On~$|s|\le\delta$ we have~$K=1$ and~$\gamma(s)=(2-\cos s,\sin s)$. The normal points towards the centre~$(2,0)$ of this circle. The opposite arc corresponds to~$|s-\pi|\le\delta$. Since~$K$ decreases from~$1$ to~$-c$ with~$K'<0$ on~$(\delta,2\delta)$, it has a unique simple zero~$s_*$ there. Evenness and~$\pi$-periodicity give exactly four inflection points, at~$\pm s_*$ and~$\pi\pm s_*$ modulo~$2\pi$ (Figure~\ref{fig:plane}).

\begin{lemma}[Escape of the rays]\label{lem:escape}
For the obstacle just constructed, every portion of a unit-speed ray joining two points of~$\overline{B(0,R)}$ has length at most~$2R$, including rays that follow the boundary. In particular the exterior is non-trapping.
\end{lemma}
\begin{proof}
We denote by~$Q(S)$ the position of a ray after travelling a distance $S$. We prove that~$F(S)=|Q(S)|^2-S^2$ is convex. On each straight segment~$F$ is affine. At a transverse reflection its derivative increases by $-4(Q\cdot\nu)(v^-\cdot\nu)$, where $v^-$ is the incident unit velocity. This is positive because $Q\cdot\nu>0$ by strict star-shapedness and $v^-\cdot\nu<0$. Hence~$F$ is convex along rays with transverse reflections.

To include gliding rays, we use the identity~$\nu'(s)=-K(s)\gamma'(s)$. The metric in the coordinates~$\gamma(s)+x\nu(s)$ is therefore~$dx^2+(1-xK(s))^2ds^2$. At~$x=0$ the first normal derivative of the tangential symbol on unit covectors is~$2K(s)$. In the notation of~\cite[\S3.1]{burq}, at unit energy we write~$r(x,s,\eta)=1-(1-xK(s))^{-2}\eta^2$ and~$r_j=\partial_x^j r|_{x=0}$ for~$j=0,1$. Then
\begin{equation*}
 r_0=1-\eta^2\,,\qquad r_1=-2K(s)\eta^2\,,\qquad
 H_{r_0}r_1=4K'(s)\eta^3\,.
\end{equation*}
At a tangency~$|\eta|=1$, so either~$r_1\ne0$ or~$H_{r_0}r_1\ne0$ by simplicity of the four zeros. This verifies the finite order condition at every unit glancing point. We give the convexity argument also at a limit of reflections. At a diffractive contact~$K<0$, the ray is straight on both sides, with the same tangent. It remains to consider a contact with~$K\ge0$, at time~$S_0$ and boundary point~$q=\gamma(s_0)$.

We use the definition of generalized bicharacteristics~\cite[Definition~3.2]{burq}, with Hamiltonian~$(\xi^2+(1-xK(s))^{-2}\eta^2)/2$ for the unit-speed parameter~$S$. Here~$\xi$ is the normal covector component. We have reversed the orientation of the Hamilton flow in that definition and rescaled its parameter to give speed one. The functions~$x,s,\eta$ are unchanged by~$\xi\mapsto-\xi$, as required in~\cite[(3.5)]{burq}. At a glancing point with~$K\ge0$ the derivatives of~$x,s,\eta$ are given by the Hamilton vector field since reflection changes only the sign of the normal component. In particular~$\dot x(S_0)=\dot\eta(S_0)=0$ and~$\eta(S_0)=\varepsilon=\pm1$. The equation~$\dot s=(1-xK)^{-2}\eta$ holds also at reflections by continuity of the tangential velocity. Accordingly for~$v\to0$ we have~$x(S_0+v)=o(|v|)$ and~$\dot s(S_0+v)=\varepsilon+o(|v|)$, whence~$s(S_0+v)=s_0+\varepsilon v+o(v^2)$. Since~$x\ge0$ and~$\gamma\cdot\nu>0$, we have~$|\gamma+x\nu|^2\ge|\gamma|^2$. Expanding~$\gamma$ at~$s_0$ gives
\begin{equation*}
 F(S_0+v)\ge F(S_0)+2(\varepsilon q\cdot\gamma'(s_0)-S_0)v
       +K(s_0)q\cdot\nu(s_0)v^2+o(v^2)\,.
\end{equation*}
Thus at every point the lower limit of the symmetric second difference divided by~$v^2$ is nonnegative, including at the positive derivative jumps. This implies convexity. Indeed, if~$F$ exceeded a chord, adding~$\epsilon S^2$ for small~$\epsilon>0$ would preserve that strict inequality relative to the new chord. At a positive interior maximum of the difference from the new chord the symmetric second difference would be nonpositive, contradicting the lower bound~$2\epsilon$ for the quotient.

If $|Q(S_1)|,|Q(S_2)|\le R$, the midpoint inequality gives
\begin{equation*}
 \frac{(S_2-S_1)^2}{2}
 \le |Q(S_1)|^2+|Q(S_2)|^2
       -2\big|Q((S_1+S_2)/2)\big|^2\le 2R^2\,.\qedhere
\end{equation*}
\end{proof}

\paragraph{\textit{The loss on the circular arc.}}
On the arc~$|s|\le\delta$ we have~$K=1$, so~$g^{ss}=(1-x)^{-2}$. Hence~\mbox{$\partial_xg^{ss}(0,s)=2$} and~\eqref{eq:signe} holds at~$s=0$ with covector~$ds$. Theorem~\ref{thm:general} with~$d=2$ gives the lower bound in Example~\ref{ex:plane} and the necessary condition on~$s$ for~$q<\infty$. For~$(q,r)=(\infty,2)$, unitarity and the same spectrally localized data give~$1\lesssim h^{-s}$, hence~$s\ge0$.

For~$q=r=4$ we can read the lower bound directly from the region of concentration. The solution in Lemma~\ref{lem:mass} below is concentrated along the boundary geodesic~$s=2t$ at physical time~$ht$. We shorten the interval if necessary so that~$2t_0<\delta$ and take~$h$ small enough that~$2t_0+\sqrt h<\delta$. For~$0\le t\le t_0$ a fixed fraction of the mass stays within normal distance~$O(h^{2/3})$ and tangential distance~$O(\sqrt h)$ of~$s=2t$. The area is~$O(h^{7/6})$, so H\"older's inequality gives a spatial~$L^4$ norm of at least~$ch^{-7/24}$. Integration over this interval alone gives
\begin{equation*}
 \|e^{it\Delta_B}u_{0,h}\|_{L^4(\R\times\Omega)}
 \ge \|e^{it\Delta_B}u_{0,h}\|_{L^4([0,ht_0]\times\Omega)}
 \ge c h^{1/4}h^{-7/24}=c h^{-1/24}\,.
\end{equation*}

\subsection{Proof of Theorem~\ref{thm:general}}\label{sec:gliding-proof}
We construct a wave packet travelling along a short geodesic of~$\partial\Omega$. Its normal profile is the first Airy mode for the curvature at the centre of the packet. We show that the exact solution retains a fixed fraction of its mass near this geodesic for a physical time of order~$h$. The stronger concentration in the normal direction then gives the loss in~\eqref{eq:loss}.

We write~$ht$ for physical time and set~$P_h=-h^2\Delta_B$. We work on~$0\le t\le t_0$ with~$t_0$ independent of~$h$. On the circular arc of Section~\ref{sec:plane} the curvature is constant. Along a general geodesic the normal curvature may vary. Its value at the centre of the packet determines the normal profile, while the phase depends on the curvature along the whole arc traversed up to time~$t$.

\paragraph{\textit{The boundary geodesic.}}
We denote by~$\gamma(s)$ the unit-speed geodesic of~$\partial\Omega$ issuing from~$p$ in the direction dual to~$\eta_0$ in~\eqref{eq:signe}. We denote by~$K(s)$ the signed normal curvature at arclength~$s$ along~$\gamma$. With the convention of Section~\ref{sec:plane},
\begin{equation*}
 K(s)=\langle\gamma''(s),\nu_{\gamma(s)}\rangle
     =-\langle D_{\gamma'(s)}\nu,\gamma'(s)\rangle\,.
\end{equation*}
Here~$\gamma''$ is the acceleration in~$\R^d$ and~$\nu$ points into~$\Omega$. The second equality follows by differentiating~$\langle\gamma',\nu\rangle=0$.

On~$\partial\Omega$ we choose a hypersurface through~$p$ with unit conormal~$\eta_0$ at~$p$. We take coordinates~$y'$ on this hypersurface centred at~$p$ and use~$y_1$ for the signed arclength along its normal geodesics in~$\partial\Omega$, with~$dy_1(p)=\eta_0$. Thus~$\gamma(s)$ has coordinates~$(s,0)$. In dimension two we simply take~$y_1$ to be arclength along~$\partial\Omega$. We extend~$y=(y_1,y')$ along the normals to~$\partial\Omega$ and use the distance~$x$ into~$\Omega$ as normal coordinate.

By the Gauss lemma, $g^{j1}(0,y)=\delta_{j1}$ throughout the chart. At the covector~$dy_1$ the Hamiltonian~$g^{ij}(0,y)\eta_i\eta_j$ is therefore identically one as a function of~$y$. Hamilton's equations give~$\dot\eta=0$ and~$\dot y_j=2g^{j1}(0,y)=2\delta_{j1}$. The packet follows~$\gamma$ at speed two. Its centre at time~$t$ is~$\gamma(2t)$, with coordinates~\mbox{$y(t)=(2t,0,\ldots,0)$}.

To find the coefficient of~$x$ in~$g^{11}$, we differentiate the normal coordinate map~$\gamma(s)+x\nu_{\gamma(s)}$ in~$s$. We obtain
\begin{equation*}
 g_{11}(x,s,0)=\big|\gamma'(s)+xD_{\gamma'(s)}\nu\big|^2\,,\qquad
 \partial_x g^{11}(0,s,0)=-\partial_x g_{11}(0,s,0)=2K(s)\,.
\end{equation*}
Indeed, the derivative of the inverse metric is given by~$\partial_x g^{11}=-g^{1i}(\partial_x g_{ij})g^{j1}$. Thus~\eqref{eq:signe} gives~$K(0)>0$. We fix~$0<t_*<1$ so that~$\gamma([0,2t_*])$ lies in the interior of the chart and~$K$ is bounded below by a positive constant on~$[0,2t_*]$. At the centre of the packet we have
\begin{equation*}
 \partial_xg^{11}(0,y(t))=2K(2t)\,.
\end{equation*}
We expand in~$x$ at fixed~$y$, using~$g^{11}(0,y)=1$, and then evaluate the linear coefficient at~$y(t)$. Uniformly for~$0\le t\le t_*$ this gives
\begin{align*}
 g^{11}(x,y)&=1+x\partial_xg^{11}(0,y)+O(x^2)\\
            &=1+2K(2t)x+O\big(x^2+x|y-y(t)|\big)\,.
\end{align*}
For~$x=O(h^{2/3})$ and~$|y-y(t)|=O(\sqrt h)$ the remainder is~$O(h^{4/3}+h^{7/6})$. If we replaced~$K(2t)$ by~$K(0)$, we would in general retain a term of order~$h^{2/3}$ in~$(ih\partial_t-P_h)W_h$. We need an~$O(h)$ bound in~$L^2$ to compare the approximate solution~$W_h$ constructed below with the exact solution for times independent of~$h$.

\paragraph{\textit{The normal mode.}}\label{sec:neumann-gliding}
At the tangential covector~$dy_1$ the principal symbol of~$P_h$ is~$\xi^2+g^{11}(x,y)$. The terms~$-h^2\partial_x^2$ and~$2K(2t)x$ are of the same order on the scale~$x=h^{2/3}z$.
In these variables
\begin{equation*}
 -h^2\partial_x^2+2K(2t)x
 =h^{2/3}\big(-\partial_z^2+2K(2t)z\big)\,,\qquad z=\frac{x}{h^{2/3}}\,.
\end{equation*}
For Dirichlet data we denote by~$-\omega_1$ the largest negative zero of~$\Ai$. For Neumann data we replace~$\omega_1$ throughout the proof, including in the phase, by~$a'_1$, where~$-a'_1$ is the largest negative zero of~$\Ai'$. For each~$t$ we take the normalized first mode on~$z>0$, with~$C_0>0$ chosen according to the boundary condition,
\begin{equation}\label{eq:airy}
 e(t,z)=C_0(2K(2t))^{1/6}\Ai\big((2K(2t))^{1/3}z-\omega_1\big)\,,\qquad
 C_0^{-2}=\int_0^\infty\Ai(w-\omega_1)^2\,dw\,.
\end{equation}
The change of variable~$w=(2K(2t))^{1/3}z$ gives~$\|e(t,\cdot)\|_{L^2(0,\infty)}=1$ and reduces the operator in parentheses to~$(2K(2t))^{2/3}(-\partial_w^2+w)$. The Airy equation gives
\begin{equation*}
 \big(-\partial_z^2+2K(2t)z\big)e(t,z)=\omega_1(2K(2t))^{2/3}e(t,z)\,,
\end{equation*}
with~$e(t,0)=0$ for Dirichlet data and~$\partial_z e(t,0)=0$ for Neumann data. To see that this is the first mode, we subtract the eigenvalue of~$-\partial_w^2+w$ from~$w$ in the eigenvalue equation. In the shifted variable the functions~$\Ai$ and~$\Bi$ form a basis of solutions, and square integrability excludes~$\Bi$. At~$w=0$ the shifted variable equals the negative of the eigenvalue. It must therefore be a zero of~$\Ai$ or~$\Ai'$, respectively. The largest zero gives the least eigenvalue~\cite[\S\S9.2(i), 9.7(ii), 9.9(i)]{dlmf}.

To estimate how the normal profile varies with the curvature, we differentiate~\eqref{eq:airy} at fixed~$z$. As~$s=2t$ along the trajectory, we obtain
\begin{equation*}
 \partial_t e(t,z)=\frac{K'(2t)}{3K(2t)}\big(e(t,z)+2z\partial_z e(t,z)\big)\,.
\end{equation*}
The Airy equation and the asymptotics of~$\Ai$ and~$\Ai'$ at positive infinity~\cite[\S9.7(ii)]{dlmf} give, for~$z\ge0$,
\begin{equation*}
 |e(t,z)|+|\partial_z e(t,z)|+|\partial_z^2e(t,z)|+|\partial_t e(t,z)|
 \le Ce^{-cz^{3/2}}\,.
\end{equation*}
The constants are uniform for~$0\le t\le t_*$ since~$K$ is smooth and bounded away from zero on~$[0,2t_*]$.

\paragraph{\textit{The packet.}}
The action of~$ih\partial_t$ on~$e^{i\theta_h/h}$ contributes the factor~$-\partial_t\theta_h$. To cancel both the tangential energy at the boundary and the energy of the normal mode, we require
\begin{equation*}
 -\partial_t\theta_h(t,y)=1+h^{2/3}\omega_1(2K(2t))^{2/3}\,,\qquad
 \theta_h(0,y)=y_1\,.
\end{equation*}
Since~$s=2t$ along~$\gamma$, we integrate in arclength with~$dt=ds/2$. This gives the phase in~\eqref{eq:paquet}. On the circular arc, where~$K=1$, the phase is~$y_1-t-2^{2/3}h^{2/3}\omega_1t$.

We choose~$b\in C_c^\infty(\R^{d-1})$ supported in the unit ball with~$\|b\|_{L^2(\R^{d-1})}=1$, and a smooth cutoff~$\rho(x)$ equal to one near zero and supported inside the normal coordinate chart. We set
\begin{equation}\label{eq:paquet}
 \begin{aligned}
 \theta_h(t,y)&=y_1-t-\frac{h^{2/3}\omega_1}{2}\int_0^{2t}(2K(s))^{2/3}\,ds\,,\\
 B_t(x,y)&=h^{-1/3-(d-1)/4}\rho(x)\,e\Big(t,\frac{x}{h^{2/3}}\Big)
                   b\Big(\frac{y-y(t)}{\sqrt h}\Big)\,,\\
 W_h(t,x,y)&=e^{i\theta_h(t,y)/h}B_t(x,y)\,.
 \end{aligned}
\end{equation}
For small~$h$ the packet stays inside the chart throughout~$[0,t_*]$. In the Dirichlet case~$W_h|_{x=0}=0$ by~\eqref{eq:airy}. In the Neumann case~$\partial_\nu=\partial_x$ and only the normal mode depends on~$x$ near the boundary, so~$\partial_\nu W_h=0$. Thus~$W_h(t)$, extended by zero outside the chart, belongs to the domain of~$P_h$ for either boundary condition.

We measure the mass of the packet in the region
\begin{equation}\label{eq:localvolume}
 E_h(t)=\{0<x<Rh^{2/3},\ |y-y(t)|<\sqrt h\}\,,\qquad
 |E_h(t)|\le C_Rh^{d/2+1/6}\,.
\end{equation}
Indeed, for fixed~$R>0$ the change of variables~$x=h^{2/3}z$, $y=y(t)+\sqrt h\,Y$ gives
\begin{equation*}
 dQ=h^{2/3+(d-1)/2}\sqrt{\det(g_{ij}(x,y))}\,dz\,dY\,,
\end{equation*}
where the metric factor is bounded above and below by positive constants. We write~$\|\cdot\|_2$ for the norm in~$L^2(\Omega,dQ)$.

\begin{lemma}[Mass concentration and accuracy of the approximate solution]\label{lem:approx}
For~$R$ sufficiently large there are constants~$m,M,C_*>0$ such that, for all sufficiently small~$h>0$ and all~$0\le t\le t_*$,
\begin{equation}\label{eq:initial-mass}
 m\le\|W_h(t)\|_{L^2(E_h(t))}\le\|W_h(t)\|_2\le M\,,\qquad
 \|(ih\partial_t-P_h)W_h(t)\|_2\le C_*h\,.
\end{equation}
\end{lemma}
\begin{proof}
The power of~$h$ in~$dQ$ cancels the square of the prefactor in~$B_t$. On~$E_h(t)$ we have~$\rho=1$ for small~$h$, and the integral of~$|b(Y)|^2$ over~$|Y|<1$ is one. By the uniform decay of the normal mode we can choose~$R$ so that~$\int_0^R|e(t,z)|^2\,dz\ge1/2$ for every~$t\in[0,t_*]$. This proves the lower bound. Integration over all~$z>0$ gives the upper bound.

In the same variables, each normal derivative of the profile introduces a factor~$h^{-2/3}$, each tangential derivative of~$b$ a factor~$h^{-1/2}$ and each power of~$x$ contributes~$h^{2/3}z$. All the resulting moments in~$z$ are bounded by exponential decay. Derivatives of~$\rho$ are supported a fixed positive distance from the boundary, where their contributions are~$O_{L^2}(h^N)$ for every~$N$. Hence
\begin{equation}\label{eq:moments}
 \|x^k\partial_x^j\partial_y^\alpha B_t\|_2
 \le C_{k,j,\alpha}h^{2k/3-2j/3-|\alpha|/2}
 \qquad(0\le k,j\le2,\ |\alpha|\le2)\,.
\end{equation}

We now check the cancellation of the terms of order~$h^{2/3}$. Since~$\nabla\theta_h=\nabla y_1$ and~$|\nabla y_1|^2=g^{11}$, conjugating the equation gives
\begin{align*}
 e^{-i\theta_h/h}(ih\partial_t-P_h)W_h
 ={}&\big(1+h^{2/3}\omega_1(2K(2t))^{2/3}-g^{11}\big)B_t+h^2\partial_x^2B_t\\
 &+h^2(\Delta-\partial_x^2)B_t
 +ih(\partial_t+2g^{j1}\partial_{y_j})B_t+ih(\Delta y_1)B_t\,.
\end{align*}
By the equation for the normal mode and the support of~$\rho'$,
\begin{equation*}
 h^2\partial_x^2 B_t
 =\big(2K(2t)x-h^{2/3}\omega_1(2K(2t))^{2/3}\big)B_t+O_{L^2}(h^N)
\end{equation*}
for every~$N$. The two terms containing~$\omega_1$ cancel, leaving~$(1+2K(2t)x-g^{11})B_t$ in the first line up to~$O_{L^2}(h^N)$. By the Taylor expansion above, the support of~$b$ and~\eqref{eq:moments},
\begin{equation*}
 \|(1+2K(2t)x-g^{11})B_t\|_2
 \le C\big(\|x^2B_t\|_2+\sqrt h\,\|xB_t\|_2\big)
 \le C(h^{4/3}+h^{7/6})\,.
\end{equation*}

In normal coordinates we have
\begin{equation*}
 \Delta-\partial_x^2=(\Delta x)\partial_x+g^{ij}\partial_{y_i}\partial_{y_j}
                  +(\Delta y_j)\partial_{y_j}\,.
\end{equation*}
All coefficients are bounded on the support of~$B_t$. By~\eqref{eq:moments} the contributions of these three terms to~$h^2(\Delta-\partial_x^2)B_t$ are respectively~$O(h^{4/3})$, $O(h)$ and~$O(h^{3/2})$ in~$L^2(\Omega)$.

For the transport term we use the speed of the centre once more. Since~$y(t)=(2t,0,\ldots,0)$,
\begin{equation*}
 (\partial_t+2\partial_{y_1})\,b\Big(\frac{y-y(t)}{\sqrt h}\Big)=0\,.
\end{equation*}
Consequently~$(\partial_t+2\partial_{y_1})B_t$ is given by~\eqref{eq:paquet} with~$e$ replaced by~$\partial_t e$, and its~$L^2$ norm is bounded uniformly in~$t$ and~$h$. Since~$g^{j1}(x,y)-\delta_{j1}=O(x)$, the remaining part satisfies
\begin{equation*}
 h\big\|(g^{j1}-\delta_{j1})\partial_{y_j}B_t\big\|_2
 \le Ch\sum_{j=1}^{d-1}\|x\partial_{y_j}B_t\|_2
 \le Ch^{7/6}\,.
\end{equation*}
Finally~$h\|(\Delta y_1)B_t\|_2\le Ch$. This proves~\eqref{eq:initial-mass}.
\end{proof}

We fix~$R,m,M,C_*$ as in Lemma~\ref{lem:approx}. We transfer the lower bound on the mass to the exact solution and show that it persists after spectral localization of the initial datum.

\begin{lemma}[Concentration of the exact solution]\label{lem:mass}
There exists~$0<t_0<t_*$ such that for every sufficiently small~$h>0$ there is a datum~$u_{0,h}$ of unit~$L^2$ norm and spectral support~$1/2\le P_h\le2$ satisfying
\begin{equation*}
 \|e^{iht\Delta_B}u_{0,h}\|_{L^2(E_h(t))}\ge \frac{m}{2M}
 \qquad(0\le t\le t_0)\,.
\end{equation*}
\end{lemma}
\begin{proof}
For fixed~$h$, the packet is continuously differentiable in~$L^2(\Omega)$ and continuous in the domain of~$P_h$ with its graph norm. Since~$e^{iht\Delta_B}=e^{-itP_h/h}$, Duhamel's formula, unitarity and~\eqref{eq:initial-mass} give
\begin{equation*}
 \|e^{iht\Delta_B}W_h(0)-W_h(t)\|_2
 \le \frac1h\int_0^t\|(ih\partial_{t'}-P_h)W_h(t')\|_2\,dt'
 \le C_*t\,.
\end{equation*}
We choose~$0<t_0<t_*$ with~$C_*t_0\le m/4$. The exact solution with datum~$W_h(0)$ then has~$L^2(E_h(t))$ norm at least~$3m/4$ throughout~$[0,t_0]$.

At~$t=0$ we have~$\theta_h(0,y)=y_1$. To locate the spectrum of the initial datum we compute
\begin{equation*}
 e^{-iy_1/h}(P_h-1)W_h(0)
 =(g^{11}-1)B_0-ih\big(2g^{j1}\partial_{y_j}B_0+(\Delta y_1)B_0\big)-h^2\Delta B_0\,.
\end{equation*}
Since~$g^{11}-1=O(x)$, the first term is~$O_{L^2}(h^{2/3})$ by~\eqref{eq:moments}. The first derivatives in the middle term are tangential, so this term is~$O_{L^2}(\sqrt h)$. By~\eqref{eq:moments}, all second derivatives of~$B_0$ are~$O_{L^2}(h^{-4/3})$, so~$h^2\Delta B_0=O_{L^2}(h^{2/3})$.

We choose~$\psi\in C_c^\infty((1/2,2))$ with~$0\le\psi\le1$ and~$\psi=1$ near one. As~$|1-\psi(a)|\le C|a-1|$ for~$a\ge0$, the spectral theorem yields
\begin{equation*}
 \|(1-\psi(P_h))W_h(0)\|_2\le C\|(P_h-1)W_h(0)\|_2\le C\sqrt h\,.
\end{equation*}
For sufficiently small~$h$ the last bound is at most~$m/4$. Unitarity therefore gives
\begin{equation*}
 \|e^{iht\Delta_B}\psi(P_h)W_h(0)\|_{L^2(E_h(t))}\ge m/2\,,\qquad 0\le t\le t_0\,.
\end{equation*}
We set
\begin{equation}\label{eq:projected}
 u_{0,h}=\frac{\psi(P_h)W_h(0)}{\|\psi(P_h)W_h(0)\|_2}\,.
\end{equation}
At~$t=0$ the lower bound just proved and~\eqref{eq:initial-mass} place the denominator between~$m/2$ and~$M$. The support of~$\psi$ gives the required spectral localization, and division by the denominator gives the asserted lower bound.
\end{proof}

\begin{proof}[Conclusion of the proof of Theorem~\ref{thm:general}]
For each fixed~$h$ the spectral support of~$u_{0,h}$ puts the solution in the domain of every power of~$-\Delta_B$. Elliptic regularity and Sobolev embedding give a finite~$L^r$ norm for~$2\le r\le\infty$. For~$0\le t\le t_0$, Lemma~\ref{lem:mass} and H\"older's inequality give
\begin{equation*}
 \frac{m}{2M}\le |E_h(t)|^{1/2-1/r}\|e^{iht\Delta_B}u_{0,h}\|_{L^r(\Omega)}\,.
\end{equation*}
Using~\eqref{eq:localvolume}, taking the~$L^q$ norm in~$t$ and returning to physical time by~\eqref{eq:classical-time}, we obtain
\begin{equation*}
 \|e^{it\Delta_B}u_{0,h}\|_{L^q([0,ht_0];L^r(\Omega))}
 \ge c_{q,r}\,h^{1/q-(d/2+1/6)(1/2-1/r)}\,.
\end{equation*}
With~$1/\infty=0$ we may take~$c_{q,r}=(m/(2M))C_R^{-(1/2-1/r)}t_0^{1/q}$. The datum and~$t_0$ are independent of~$q,r$. This proves~\eqref{eq:main} simultaneously for~$2\le q,r\le\infty$, with the essential supremum in time when~$q=\infty$.

For an admissible pair we have~$1/q=(d/2)(1/2-1/r)$, so the exponent of~$h$ is~$-(1/2-1/r)/6=-1/(3dq)$. For every fixed~$L>0$ we have~$[0,ht_0]\subset[0,L]$ once~$h$ is sufficiently small. The spectral measure of~$u_{0,h}$ for~$1-\Delta_B$ is supported in~$[1+1/(2h^2),1+2/h^2]$. Hence for each fixed Sobolev exponent~$s\in\R$,
\begin{equation*}
 \|(1-\Delta_B)^{s/2}u_{0,h}\|_2\sim_s h^{-s}\,.
\end{equation*}
A Strichartz estimate on~$[0,L]$ or on~$\R$ would therefore imply~$h^{-1/(3dq)}\le C h^{-s}$ as~$h\to0$, which gives~\eqref{eq:loss}.
\end{proof}

\end{document}